\documentclass[a4paper]{amsart}
\usepackage{mathtools}
\usepackage{amsmath}
\usepackage{amssymb}

\usepackage[backend=biber, style=alphabetic]{biblatex}
\usepackage[T1]{fontenc}
\usepackage{mathrsfs}

\usepackage{stmaryrd}
\title[Hensel-minimality with sections I]{Hensel-minimality with section I: dense valuations}

\author{Xavier Pigé}

\usepackage[pdflang=en, bookmarksdepth=2]{hyperref}
\usepackage{tikz-cd}

\theoremstyle{plain}
\newtheorem{fact}{Fact}[subsection]
\newtheorem{thm}[fact]{Theorem}
\newtheorem{lem}[fact]{Lemma}
\newtheorem{prop}[fact]{Proposition}
\newtheorem{cor}[fact]{Corollary}

\newtheorem{thmintro}{Theorem}

\theoremstyle{definition}
\newtheorem{rmk}[fact]{Remark} 
\newtheorem{dfn}[fact]{Definition}
\newtheorem{example}[fact]{Example}

\numberwithin{equation}{section}
\newcommand\RV{\mathrm{RV}}
\DeclareMathOperator\rv{rv}
\newcommand\Kb{\overline K}
\DeclareMathOperator\Jac{Jac}

\newcommand\omin{{\mathrm{omin}}}
\newcommand\st{{\mathrm{st}}}
\newcommand\fm{{\mathfrak{m}}}
\DeclareMathOperator\rad{rad}
\newcommand{\infz}{\mathrel{<\joinrel\llap{\raisebox{-1ex}{$\scriptstyle{0}\mkern8mu$}}}}
\newcommand\val{{\mathrm{val}}}
\newcommand\eq{{\mathrm{eq}}}
\newcommand\rg{{\mathrm{rk}}}
\newcommand\acl{{\mathrm{acl}}}
\newcommand\dcl{{\mathrm{dcl}}}
\newcommand\Th{{\mathrm{Th}}}
\newcommand\tp{{\mathrm{tp}}}

\DeclareMathOperator\Aut{{Aut}}
\DeclareMathOperator\GL{{GL}}

\newcommand\eps{{\varepsilon}}

\newcommand\bN{{\mathbf N}}
\newcommand\bQ{{\mathbf Q}}
\newcommand\Z{{\mathbf Z}}

\newcommand\cC{{\mathcal C}}
\newcommand\cF{{\mathcal F}}
\newcommand\cL{{\mathcal L}}
\newcommand\cO{{\mathcal O}}
\newcommand\cR{{\mathcal R}}
\newcommand\cT{{\mathcal T}}

\newcommand\condTell{$(T\ell)$}
\newcommand\condTtell{$(\widetilde T\ell)$}
\newcommand\condTtellm{$(\widetilde T\ell-1)$}
\newcommand\condTdeux{$(T2)$}
\newcommand\condD{$(D)$}
\newcommand\condTellD{$(T\ell,D)$}
\newcommand\condTtellD{$(\widetilde T\ell,D)$}

\definecolor{dark-red}{rgb}{0.5,0.15,0.15}
\definecolor{dark-blue}{rgb}{0.15,0.15,0.5}
\definecolor{medium-blue}{rgb}{0,0,0.5}
\hypersetup{
    colorlinks, linkcolor={dark-red},
    citecolor={dark-blue}, urlcolor={medium-blue}
}

\begin{document}

\begin{abstract}
We generalise the notion of Hensel-minimal valued fields to theories with infinite discrete definable sets, e.g. a section of the residue field or value group, under the assumption that the field is densely valued and with residue characteristic zero. To do so, we introduce what we call pyramids, which form a class of well-behaved objects for preparation. We show that this generalisation preserves the properties of Hensel-minimality originally proven by Cluckers, Halupczok, Rideau-Kikuchi and Vermeulen. In particular, having a dense value group allows us to make the proof of Taylor approximations simpler. In upcoming work, we will generalise these results to discrete valued fields and mixed characteristic.
\end{abstract}

\maketitle

\tableofcontents

\section{Introduction}
\subsection{Background}
Our goal is to show that finiteness of preparing sets is not a key feature of Hensel minimality, and that it can be removed almost harmlessly -- at least, when the value group is dense. We call this new tameness property hd-minimality. Hensel minimality is a tameness property for valued field structures, which was introduced by R. Cluckers, I. Halupczok and S. Rideau-Kikuchi in \cite{cluckers_hensel_2022} for equicharacteristic, and generalised to mixed characteristic in \cite{cluckers_hensel_2023} by the same authors and F. Vermeulen. Its purpose is to find an axiomatic setting to explain what lies behind tameness properties of Henselian valued fields with extra structure, e.g. pure Henselian valued fields, following Ax--Kochen and Ershov, Henselian valued fields with analytic structure, as studied by Lipshitz--Robinson \cite{lipshitz_uniform_2005} and Cluckers--Lipshitz \cite{cluckers_fields_2011}, or $T$-convex valued fields, see van den Dries--Lewenberg \cite{van_den_dries_t-convexity_1995} and Yin \cite{yin_generalized_2017}. To do so, in analogy with o-minimality, they require unary definable sets to be prepared by finite sets, with some subtleties on the parameters and the exact meaning of preparation which we will remind later. From these axioms, they are able to deduce in an elementary way many advanced properties, such as the Jacobian property for definable maps $K\to K$, or even its higher-order analogue the Taylor approximations. Until then, the proof of such results usually involved analytic arguments: it is remarkable that such a purely axiomatic and model-theoretic approach was able to prove this. They also obtain cell decompositions, with possibly continuous or even $1$-Lipschitz centers (up to permuting coordinates), an analogue of the Jacobian property in many variables, $t$-stratifications as defined in \cite{halupczok_non-archimedean_2014}, Cluckers--Loeser motivic integration, and resplendance, meaning that arbitrary expansions on the $\RV$ sort preserve Hensel minimality. The theory was further developed by Vermeulen \cite{vermeulen_hensel_2024}, and then also by many others, among who Bradley-Williams and Halupczok \cite{bradley-williams_spherically_2023} or Cantoral-Farfan, Nguyen, Stout and Vermeulen \cite{cantoral_farfan_pilawilkie_2024}, proving e.g. that models of a Hensel-minimal theory admit a spherical completion, or a form of Pila-Wilkie for curves.

However, Hensel minimality completely forbids infinite discrete subsets of $K$, such as the image of a section of the value group or residue field, or even $\RV$, while it is known that the theory of a Henselian valued field with such a section is well-behaved -- for instance, Mariaule \cite{mariaule_field_2017, mariaule_model_2018} proves that $\bQ_p$ with a predicate for a multiplicative subgroup such as $n^\Z$ has the NIP, and Yin \cite{yin_integration_2013} and the author \cite{pige_kontsevich-zagier_2026} study Hrushovski--Kazhdan motivic integration with section, and show that indeed one obtains very similar results to those of Hrushovski and Kazhdan \cite{ginzburg_integration_2006} or Stout and Vermeulen \cite{stout_integration_2025}, respectively. Thus, the question arose of whether Hensel minimality could be extended to encompass these situations. The main issue was to find how to replace the preparation condition: indeed, one cannot expect in any reasonable sense finite sets to prepare infinite discrete sets. In this paper, we introduce a notion of pyramids, which are (possibly) infinite subsets that behave mostly like finite sets for preparation matters; for instance, the complement of a pyramid in $K$ admits a natural partition into maximal open balls, which was the key feature of finite sets used to define Hensel-minimality. We call hd-minimality the counterpart of Hensel-minimality given by pyramids. Pyramids also admit a natural injection into $\RV$, and actually one of the main sources of inspiration for introducing them is the way finite sets are classically embedded into $\RV$.

Using these pyramids, we are able to generalise most of the material from \cite{cluckers_hensel_2022} and \cite{vermeulen_hensel_2024}, in the case of dense valued fields. Most of the time, we follow the original proof, replacing finite sets by pyramids whenever necessary; however, this naive method finds its limits. In particular, all results related to preparation of functions do use finiteness of the preparing set in \cite{cluckers_hensel_2022}. For the valuative Jacobian property and derivation, we found an alternative method, which involves choosing a point in an $\RV$-ball in such a way that the algebraic closure does not increase too much, see Lemma \ref{lem_acl_avance}. But this method, nonetheless, only works when the value group is dense, which is why we have to make this assumption. Also, the proof of Taylor approximations is much easier when the value group is dense: in \emph{loc. cit.}, the main complications appeared to deal with the discrete case, and they relied heavily on the finiteness of preparing sets.

In a sequel, we will generalise the results exposed here to the discrete value group positive residue characteristic cases, in the same way as \cite{cluckers_hensel_2023} generalises \cite{cluckers_hensel_2022}.

\subsection{Pyramids and preparation}
Let us now go more into the details of the mathematical statements. Let $K$ be a valued field, with value group denoted multiplicatively as $\Gamma_K^\times$, extended by $0$ as $\Gamma_K$, with a valuation $|\cdot |:K\to\Gamma_K$. We also let $\cO\subset K$ be the ring of integers, \emph{i.e.} points with valuation at most $1$, and $\fm\subset \cO$ its maximal ideal, \emph{i.e.} points with valuation strictly less than $1$. Recall that the residue field is given by $\Kb=\cO/\fm$ and that $\RV=K/(1+\fm)$ is a multiplicative group with $0$, fitting in the short exact sequence
\[1\to\Kb^\times\to\RV^\times\to\Gamma_K^\times\to 1\,.\]
If $\lambda\in\Gamma_K^\times$ is at most one -- we let $(\Gamma_K^\times)_{\leq 1}$ be the set of such $\lambda$ -- we denote by $B_<(1,\lambda)$ the open ball of radius $\lambda$ centered at $1$, which is a multiplicative subgroup of $K^\times$, and by $\rv_\lambda:K\to\RV_\lambda=K/B_<(1,\lambda)$ the quotient, which is a multiplicative group with $0$. Note that, when $\lambda=1$, we have $\RV_\lambda=\RV$; we let $\rv=\rv_1$. Now the definition of Hensel minimality is as follows (see \cite[Definition 2.3.3]{cluckers_hensel_2022}):

\begin{dfn}
Let $\cT$ be a theory in a language $\cL$ containing $\cL_\val$ the language of valued fields. Assume the models of $\cT$ to be equicharacteristic zero valued fields, and let $\ell$ be a natural number or $\omega$. Then we say that $\cT$ is $\ell$-h-minimal if, for every $K\models\cT, A\subset K, \lambda\in(\Gamma_K^\times)_{\leq 1}$ and $A'\subset\RV_\lambda$ with $\#A'\leq\ell$ (unrestricted if $\ell=\omega$), if $X\subset K$ is $\cL(A\cup\RV\cup A')$-definable, then there exists a finite $\cL(A)$-definable set $C\subset K$ that $\lambda$-prepares $X$, meaning that $X$ is a union of fibres of
\[\begin{array}{rcl}
K&\to&\RV_\lambda^C \\
x&\mapsto& (\rv_\lambda(x-c))_{c\in C}\,.
\end{array}\]
\end{dfn}

Let us now introduce pyramids.
\begin{dfn}\label{def_pyr}
A pyramid $P$ in a valued field $K$ is the data of subsets $P^{(0)} \subset P^{(1)}\subset\dots\subset P^{(n)}\subset K$, for some natural number $n\geq 0$, such that:
\begin{enumerate}
\item $P^{(0)}$ has exactly one element;
\item for all $1\leq i\leq n$, every open ball $B\subset K$ that does not intersect $P^{(i-1)}$ intersects $P^{(i)}$ in at most one point.
\end{enumerate}
If $A\subset K\cup\RV^\eq$ is a set of parameters, one says that $P$ is $\cL(A)$-definable if each of the sets $P^{(0)},\dots, P^{(n)}$ is.
\end{dfn}
The intuition is that we build these pyramids inductively, starting from the apex $P^{(0)}$ and attaching more and more points. We call the integer $n$ the height of the pyramid. In Lemma \ref{lem_pyr_boules}, we show that a pyramid partitions its complement set in $K$ into maximal open balls, whence going one step deeper from $P^{(n)}$ to $P^{(n+1)}$ means that, in each of these balls, we choose at most one point.

Pyramids enjoy many interesting properties: for instance, finite sets are contained in a pyramid, and more generally any finite family of pyramids is contained in a single one, defined over the same parameters -- points being just height zero pyramids. Thus we may generalise Hensel minimality by mimicking the above definition:

\begin{dfn}
Let $\cT$ be a theory in a language $\cL$ containing $\cL_\val$ the language of valued fields. Assume the models of $\cT$ to be equicharacteristic zero valued fields, and let $\ell$ be a natural number or $\omega$. Then we say that $\cT$ is $\ell$-hd-minimal if, for every $K\models\cT, A\subset K, \lambda\in(\Gamma_K^\times)_{\leq 1}$ and $A'\subset\RV_\lambda$ with $\#A'\leq\ell$ (unrestricted if $\ell=\omega$), if $X\subset K$ is $\cL(A\cup\RV\cup A')$-definable, then there exists an $\cL(A)$-definable pyramid $P\subset K$ that $\lambda$-prepares $X$, meaning that $X$ is a union of fibres of
\[\begin{array}{rcl}
K&\to&\RV_\lambda^P \\
x&\mapsto& (\rv_\lambda(x-p))_{p\in P}\,.
\end{array}\]
\end{dfn}
The parallel with Hensel minimality is obvious. There is actually another parallel with a notion of minimality, that is d-minimality. Recall from Miller \cite{krajicek_tameness_2005} that an ordered structure is d-minimal is all unary definable sets are the union of an open subset and finitely many discrete subsets, the topology being given by the order. This is actually an intrinsic and definable condition, since it is equivalent to asking that the boundary of every unary definable set should have finite Cantor-Bendixson rank. The definability actually uses uniform boundedness, that is strong d-minimality, which has recently been proven to be equivalent to d-minimality by Farris and Hieronymi, see \cite{farris_uniform_2026}. In our situation, clearly a pyramid has finite Cantor-Bendixson rank, since if $P$ is a pyramid then $P^{(i)}\setminus P^{(i-1)}$ is discrete. Thus, in a $0$-hd-minimal theory, a unary definable set can always be written as the union of an open subset and finitely many discrete subsets, for the valued field topology. The difference with the Archimedean case is that now we want stronger control on the definability.

Note that there still are some well-behaved valued fields that are not hd-minimal, such as $\bQ_p$ with a predicate for $n^\Z$, when $n$ is coprime with $p$, or valued fields with automorphisms. Indeed, in both cases (for existentially closed models, in the second one), there is a definable subset ($n^Z$, resp. the fixed field) without isolated points and which does not contain a ball.

One of the drawbacks of the above definition is that now the map $x\in K\mapsto (\rv_\lambda(x-p))_{p\in P}\in\RV_\lambda^P$ takes its values in an $\infty$-ary space. Actually, we will show in Lemma \ref{lem_pyr_boules} that computing $\rv_\lambda(x-p)$ for finitely many $p\in P$ is enough, giving back a finitary map more suitable for model-theoretic applications.

\subsection{Sketch of our main results and structure of the article}
Now that we gave the main definitions, we will quickly review the main results that we will obtain, and also explain which results from \cite{cluckers_hensel_2022} we do not manage to prove, and why. We do not intend here to give as precise statements as the ones we will actually prove, especially when talking about cell decompositions where statements can be quite technical.

The first subsections, from \ref{ssec_pyr} to \ref{ssec_complet}, are devoted to proving some general results under $0$-hd-minimality. After that, most of the time, we assume $1$-hd-minimality.

\subsubsection{Preparation of unary functions}
In \cite{cluckers_hensel_2022}, a good part of the first half of the article is spent obtaining good preparation results for definable functions $f:K\to K$ under $1$-h-minimality, from Subsection 2.8 to Section 3, culminating with Taylor preparation (Theorem 3.2.2). We are able to generalise all these results to our setting. In particular, we prove:

\begin{thmintro}
Let $\cT$ be a $1$-hd-minimal theory in the language $\cL$, $n\geq 1$ an integer, and let $K\models\cT$ be a model. Let $A\subset K$ and $f:K\to K$ be an $\cL(A\cup\RV)$-definable function. Then there exists an $\cL(A)$-definable pyramid $P$ such that, for every maximal open ball $B$ disjoint from $P$, the following hold:
\begin{enumerate}
\item (Differentiation) $f$ is of class $\cC^{n+1}$ on $B$;
\item (Image of balls) either $f$ is constant on $B$, or for every open ball $B'\subset B$ the image $f(B')$ is an open ball;
\item (Jacobian property) for all $\lambda\in(\Gamma_K^\times)_{\leq 1}$ and every ball $B'\subset B$ of radius $\lambda$ times that of $B$, the map $\rv_\lambda\circ f'$ is constant on $B'$, and moreover for all $x,y\in B'$,
\[\rv_\lambda(f(x)-f(y)) = \rv_\lambda(f'(x))\cdot \rv_\lambda(x-y)\,;\]
\item (Taylor approximation) we have order $n$ Taylor approximation on $B$, that is
\[|f(x)-\sum_{k=0}^n \frac{f^{(k)}(x_0)}{k!}\cdot (x-x_0)^k|\leq |f^{(n+1)}(x_0)\cdot (x-x_0)^{n+1}|\]
for all $x,x_0\in B$.
\end{enumerate}
\end{thmintro}
In more detail, we start with a version of the second item, in Proposition \ref{prop_jac_val_faible}, using a completely different proof from that in \cite{cluckers_hensel_2022}. Ours uses sharp bounds for the Lipschitz constant of a definable map on a ball disjoint from all pyramids. After that, using again algebraicity arguments, we prove differentiability in Theorem \ref{thm_der}. The proof here presented seems more natural than the one in \cite{cluckers_hensel_2022}, which uses some detours.

After that, Subsection \ref{ssec_Jac} is dedicated to the proof of Taylor approximations in Theorem \ref{thm_taylor}, with the Jacobian property appearing as one of its corollaries. Our proof of Taylor approximations is, in essence, the same as that of \cite{cluckers_hensel_2022}, but we made the argument much more concise, and we prove the result by a single induction instead of a joint induction on three results.

\subsubsection{Cell decomposition and higher-dimensional results}
In \cite{cluckers_hensel_2022}, two notions of cell decomposition are provided: the classical one and a stronger one, which allows for just a finite number of cells under the assumption that the algebraic and definable closures coincide -- this may be achieved for Hensel-minimal theories using resplendance, see \cite[Proposition 4.3.3 and Lemma 4.3.4]{cluckers_hensel_2022}. In our situation, since we do not prepare by finite sets but by pyramids, which are naturally indexed by $\RV$, it is irrelevant to ask for such stronger results: if one wants to prepare an infinite pyramid, it is already necessary to have infinitely many cells. However, the classical notion of cell decomposition works just as fine for our purpose -- the sole difference is that we do not get $1$-Lipschitz centers in a strong form as in \cite[Theorem 5.2.8]{cluckers_hensel_2022}, but only in a weaker, $\RV$-indexed form as in \cite[Proposition 5.4.11]{cluckers_hensel_2022}. We obtain this cell decomposition and most of its addenda in Theorem \ref{thm_dec_cell}, and $1$-Lipschitz centers in Proposition \ref{prop_dec_cell_1-lip}.

We obtain stronger results under $\ell$-hd-minimality, $\ell\geq 2$, that are adapted from \cite{vermeulen_hensel_2024}. In particular, we prove a geometric criterion of $\ell$-hd-minimality and strong sup-Jacobian property in many variables, at the same time as weak sup-Jacobian property, under $1$-hd-minimality, see Theorems \ref{thm_cond_geo} and \ref{thm_sup_jac_prop}.

\begin{rmk}
In \cite{vermeulen_hensel_2024}, the author claims that the geometric criterion there given implies a more general version of it, for arbitrary ideals (see \emph{loc. cit.}, just before Definition 5.1.1). This is actually false, and we expose a counterexample that was pointed out to us by Vermeulen. Following his suggestion, we fill in this gap by noting that the construction of the cell decomposition in the proof of the geometric criterion automatically gives this stronger property.
\end{rmk}

There are a few results from \cite{cluckers_hensel_2022} that we do not prove, among which the existence of t-stratifications and Cluckers-Loeser motivic integration. Indeed, t-stratifications probably do not exist in full generality, or at least they do not behave as well as in the Hensel-minimal setting. Good indication for that is the fact that, if we take a section of the residue field, the $\Kb$ (seen as a subset of $K$) is a $0$-dimensional set with nontrivial risometries $\Kb\to\Kb$, since any translation is a risometry. But uniqueness of risometries $C\to C$, with $C$ finite, is a key feature in \cite{halupczok_non-archimedean_2014}.

Motivic integration, on the other hand, probably works under reasonable assumptions, but this would be completely parallel to \cite{stout_integration_2025} and \cite{pige_kontsevich-zagier_2026}, so we decided not to deal with it. Moreover, the present paper is concerned only with dense valuations, so Cluckers-Loeser motivic integration does not exist in that context.

\subsubsection{Resplendance}
As in \cite{cluckers_hensel_2022} and \cite{vermeulen_hensel_2024}, we prove that $\ell$-hd-minimality is preserved under arbitrary $\RV$-expansions for $\ell\geq 2$, see Theorem \ref{thm_resp_ell}. This involves proving that, for arbitrary ideals $I$, $I$-preparation and resplendant $I$-preparation are equivalent, with the meaning of "preparation" involving pyramids instead of finite sets, see Proposition \ref{prop_prep_resp}. This part of the paper uses some syntactical arguments, as in \cite{cluckers_hensel_2022}, but our language is slightly more complex than theirs. Indeed, to properly use pyramids, we need to take into account definable $\RV^k\to K$. Apart from this, our arguments are completely parallel to the Hensel-minimal case.

After obtaining resplendance, we also prove a preparation result generalising $\ell$-hd-minimality as in \cite[Theorem 5.1.2]{vermeulen_hensel_2024}, see Theorem \ref{thm_prep_ell_avance}. From this we deduce that $\ell$-hd-minimality is preserved under coarsening of the valuation, see Corollary \ref{cor_val_gross}.

\subsubsection{Examples}
Finally, in Section \ref{sec_exemples}, we prove a general criterion (Theorem \ref{thm_critere_hd}) giving some assumptions under which adding a section $\sigma:R\subset\RV\to K$ to $\rv$ yields an $\ell$-hd-minimal theory, if one starts with an $\ell$-h-minimal theory -- or, actually, an $\ell$-hd-minimal theory. This criterion is inspired by the one used in \cite{pige_kontsevich-zagier_2026}, which was itself based on the work of Yin \cite{yin_integration_2013}.

We do not use this criterion on pure Henselian valued fields, nor on valued fields with analytic structure. Indeed, this article only covers the dense, residue characteristic zero case, while both these fields are much more general, so we defer the proof of their $\omega$-hd-minimality to a sequel.

We do, on the other hand, use it on $\cT_\omin$-valued fields to show that adding a section of the residue field does give a $1$-hd-minimal theory, if $\cT_\omin$ is o-minimal and power bounded. Actually, this is already a known theory, called the theory of tame pairs and studied by van den Dries and Lewenberg in \cite{van_den_dries_t-convexity_1995} -- considering how $\cT_\omin$-convex valued fields are defined, it is actually completely natural to add a section of the residue field. From this fact, we deduce that tame pairs are d-minimal, giving a new family of such theories -- to the knowledge of the author, the main example until now was the field of real numbers with a predicate for a discrete multiplicative subgroup, described by van den Dries in \cite{van_den_dries_field_1985}.

\subsection*{Acknowledgements}
I would like to thank Silvain Rideau-Kikuchi, Mathis Stout and Floris Vermeulen for very interesting discussions at an early stage of the project, which really helped shaping it, and for their constant interest through the elaboration of this work. I am also grateful to Raf Cluckers and Arthur Forey for their support and dedication to read my notes.

This research was partially supported by the R-CDP-24-004-C2EMPI project, funded by the University of Lille, the Initiative of Excellence of the University of Lille and the French State under the France-2030 program.

\subsection*{No-AI statement}
The author did not use any AI tool in relation to this paper.

\section{Basic results on hd-minimality}\label{sec_hd}
\subsection{Notations and conventions}\label{ssec_conv}
Our conventions closely follow \cite{cluckers_hensel_2022}. We recall some of them here.
\subsubsection{Valued fields}
In the entire paper, $K$ will denote a valued field with residue characteristic zero and dense value group. We let $\cO\subset K$ be the valuation ring, $\fm\subset\cO$ its maximal ideal, $\Gamma_K^\times=K^\times/\cO^\times$ the value group denoted multiplicatively and $\Gamma_K=\Gamma_K^\times\cup\{0\}=K/\cO^\times$. We denote by $|x|$ the valuation of an element $x\in K$. We also let $\Kb=\cO/\fm$ be the residue field, and $\RV^\times=K^\times/(1+\fm)$, or $\RV=\RV^\times\cup\{0\}=K/(1+\fm)$, which is a multiplicative group with zero. We let $\rv:K\to\RV$ be the quotient map; it is associated with the equivalence relation
\[\rv(x)=\rv(y) \iff |x-y|<|x|\,x\neq y\,,\]
and fits into a short exact sequence
\[1\to\Kb^\times\to \RV^\times\to\Gamma_K^\times\to 1\,.\]
Actually, for $\lambda\in(\Gamma_K^\times)_{\leq 1}$, we will also need the relation given, for $x,y\in K$ distinct, by
\[x\sim_\lambda y \iff |x-y|<\lambda\cdot |x|\,.\]
We let $\rv_\lambda:K\to\RV_\lambda$ be the quotient map by $\sim_\lambda$; it is actually the same as taking quotient by the open ball centered at $1$ of radius $\lambda$.

For balls, we will use the following conventions: if $a\in K, \gamma\in\Gamma_K^\times$, we let $B_<(a,\gamma), B_\leq(a,\gamma)$ respectively be the open and closed ball of radius $\gamma$ centered at $a$. If $B$ is an open (resp. closed) ball, we denote its radius in $\Gamma_K^\times$ by $\mathrm{rad}_{\mathrm{op}}(B)$ (resp. $\mathrm{rad}_{\mathrm{cl}}(B)$).

On $K^n$, we use the supremum norm: if $x=(x_1,\dots,x_n)\in K^n$, let $|x|=\max_{1\leq i\leq n}|x_i|$.

\subsubsection{Model theory}
If $\cL$ is a language, $\cT$ an $\cL$-theory and $K\models\cT$, speaking of subsets of $K$ (or $K^n$), by "definable" we mean "$\cL$-definable, with arbitrary parameters". When we want to specify the parameters, we say e.g. $A$-definable to mean $\cL(A)$-definable. In particular, when no parameters are allowed, we just say $\emptyset$-definable. The exception is when we want to specify the language -- usually because we are working with several languages at the same time, in Sections \ref{sec_resp} and \ref{sec_exemples} -- in which case we just specify the language.

In all the paper except Section \ref{ssec_resp_fixe}, we work with a one-sorted language $\cL$, containing the valued fields language $\cL_\val=\{0,1,+,-,\times,\cO\}$. Except in Sections \ref{ssec_resp_fixe} and \ref{sec_exemples}, we are not interested in syntactical results such as quantifier elimination, so the precise language is not a major issue. Despite working in a one-sorted language, we will quite often use imaginaries, in particular $\Gamma_K, \RV$, or more generally $\RV_\bullet\coloneqq \bigcup_{\lambda\in(\Gamma_K^\times)_{\leq 1}}\RV_\lambda$.

\subsection{Pyramids}\label{ssec_pyr}
In the introduction, we defined pyramids, see Definition \ref{def_pyr}. They will be ubiquitous in the article, so we prove here some of their elementary properties. Throughout this subsection, we let $K$ be a dense valued field.

Formally, it is necessary to distinguish between a pyramid $P=(P^{(0)}\subset\dots\subset P^{(n)})$ and the set $P^{(n)}$. However, in most results, we will only be interested in $P^{(n)}$ itself, so we will call this set the support of $P$ and, by abuse of notation, write $x\in P$ to mean $x\in P^{(n)}$ (and the same goes with inclusions, \emph{et caetera}). If $x\in P$, we define its depth as the smallest integer $i$ such that $x\in P^{(i)}$. We will also sometimes see the pyramid $P$ as an infinite stationary chain $(P^{(0)}\subset\dots)$, by setting $P^{(m)}=P^{(n)}$ for $m\geq n$.

Before using families of pyramids, let us just make precise that, when speaking of a definable family of pyramids parameterized by $Q$, we mean a family of sets $P^{(0)}\subset\dots \subset P^{(n)}\subset K\times Q$, for some $n\in\bN$, such that for every $q\in Q$ the family of fibres $P^{(0)}_q\subset\dots\subset P^{(n)}_q$ is a pyramid. In other words, we always assume that the heights are uniformly bounded.

The following property explains why pyramids are well-behaved for preparation:
\begin{lem}\label{lem_pyr_boules}
Let $P=(P^{(0)}\subset\dots\subset P^{(n)})$ be a pyramid. Then:
\begin{enumerate}
\item\label{item_lem_pyr_boules_1} For all $0\leq i\leq n$ and $x\in K$, the map $p\in P^{(i)}\mapsto |x-p|$ reaches its minimum. Moreover, the set of points where this map reaches its minimum has a unique element of minimal depth, which we denote by $x_i\in P^{(i)}$.
\item\label{item_lem_pyr_boules_2} With notations from above, the fibres of the map $x\mapsto(\rv(x-x_i))_{0\leq i\leq n}$ are the single points $\{x\}, x\in P$, and the maximal open balls disjoint from $P$. In particular, $K\setminus P$ is naturally partitioned into such open balls. In addition, inside such a fibre, $(x_i)_{0\leq i\leq n}$ does not depend on $x$.
\item\label{item_lem_pyr_boules_3} The above map induces an injective map $P\to\RV^n$, where we forget the last coordinate, which is always zero on $P$.
\end{enumerate}
We denote by $\iota_P$ the injective map $P\to\RV^n$ from the last item, and by $\pi_P:K\to\RV^{n+1}$ the map of the second.
\end{lem}
\begin{proof}
We reason by induction on $n$. Case $n=0$ is straightforward, as well as the fact that the first part of item \ref{item_lem_pyr_boules_2} implies the second one and item \ref{item_lem_pyr_boules_3}. So let us assume the result is known for each $i<n$. Let $x\in K$ and let $x_{n-1}\in P^{(n-1)}$ be given by the induction. If there is $p\in P^{(n)}$ such that $|x-p|<|x-x_{n-1}|$, then the ball $B_<(x,|x-x_{n-1}|)$ is an open ball disjoint from $P^{(n-1)}$, and it meets $P^{(n)}$; hence the intersection has a unique point, where $q\in P^{(n)}\mapsto |x-q|$ reaches its minimum. Else, $x_{n-1}$ clearly is the only point of minimal depth where $q\in P^{(n)}\mapsto |x-q|$ reaches its minimum. This proves item \ref{item_lem_pyr_boules_1}.

For \ref{item_lem_pyr_boules_2}, we first note that, if $B$ is a ball disjoint from $P$, then $x_i=y_i$, and also $\rv(x-x_i)=\rv(y-y_i)$, for every $x,y\in B, 0\leq i\leq n$. Now let $x\in K$ be a point and let $C$ be the fibre of $y\mapsto (\rv(y-y_i))_{0\leq i\leq n}$ containing $x$. Also let $B$ be that of $y\mapsto(\rv(y-y_i))_{0\leq i\leq n-1}$, which is a single point if $x\in P^{(n-1)}$ and else a maximal open ball disjoint from $P^{(n-1)}$, by induction. Clearly $C\subset B$, so if $x\in P^{(n-1)}$ then $C$ is a single point. So let us assume $x\notin P^{(n-1)}$, and let $\gamma >0$ be the (open) radius of $B$, so that $\gamma=|x-x_{n-1}|$. If $x_n=x_{n-1}$, then for all $p\in P^{(n)}$ we have $|x-p|\geq |x-x_{n-1}|=\gamma$, so $p\notin B$. Hence $B$ is an open ball disjoint from $P^{(n)}$, and is certainly maximal for this property. Moreover, for $y\in B$, by the previous observation we have $y_n=x_n$ and $\rv(y-y_n)=\rv(x-x_n)$, whence $B=C$. We finally assume $x_n\neq x_{n-1}$; in that situation, $|x-x_n|<|x-x_{n-1}|$, so $x_n\in B$. Since $B\cap P^{(n-1)}=\emptyset$, $x_n$ must be the only point in $B\cap P^{(n)}$. For all $y\in B$, we also find $y_n=x_n$. Let $\xi=\rv(x-x_n)$, in such a way that $C=x_n+ \rv^{-1}(\xi)$. This is indeed a maximal open ball disjoint from $P^{(n)}$ if $\xi\neq 0$, and the single point $\{x\}=\{x_n\}$ if $\xi=0$.
\end{proof}

Lemma \ref{lem_pyr_boules} gives a meaning to the notion of a ball $\lambda$-close to a pyramid:
\begin{dfn}
Let $P$ be a pyramid, and let $\lambda\in\Gamma_K^\times$. Let $B$ be an open ball disjoint from $P$, and let $x_B\in P$ be a point such that $|x-x_B|=\min_{p\in P}|x-p|$ for all $x\in B$ (such an $x_B$ exists, by item \ref{item_lem_pyr_boules_1} from Lemma \ref{lem_pyr_boules}).

If there is $\xi\in\RV_\lambda$ such that $B=x_B+\rv_\lambda^{-1}(\xi)$, we say that $B$ is a ball $\lambda$-close to $P$.
\end{dfn}
\begin{rmk}\label{rmk_boule_lambda_proche}
\begin{enumerate}
\item This does not depend on the choice of $x_B$. Indeed, let $x'_B$ be another choice. Then $|x-x_B|=|x-x'_B|$ for every $x\in B$, by assumption, so for all $x\in B, y\in K$, we have
\[|x-y|<\lambda\cdot |x-x_B|\iff y\in B\,.\]
\item Equivalently, with notations from Lemma \ref{lem_pyr_boules}, $B$ is a ball $\lambda$-close to $P$ if and only if it is a fibre of the map $\pi_{P,\lambda}:x\in K\mapsto ((\rv(x-x_i))_{0\leq i< n}, \rv_\lambda(x-x_n))\in\RV^n\times\RV_\lambda$ which is not a single point. We keep the notation $\pi_{P,\lambda}$ in what follows.
\item In the particular case $\lambda=1$, the balls $1$-close to $P$ are exactly the maximal open balls disjoint from $P$.
\end{enumerate}
\end{rmk}

We are now able to introduce the notion of $\lambda$-preparation by a pyramid, for $\lambda\in(\Gamma^\times_K)_{\leq 1}$:
\begin{dfn}[Preparation by a pyramid]\label{def_preparation}
Let $\lambda\in(\Gamma^\times_K)_{\leq 1}$, $P$ be a pyramid and $X\subset K$ be any subset. We say that $X$ is $\lambda$-prepared by $P$ if the following equivalent conditions are satisfied:
\begin{enumerate}
\item\label{item_def_preparation_1} for all $x^{(1)},x^{(2)}\in K$, if the two maps $f_i:p\in P\mapsto \rv_\lambda(x^{(i)}-p)\in\RV, i=1,2$, are equal, then $x^{(1)}\in X \iff x^{(2)}\in X$;
\item\label{item_def_preparation_2} for every ball $B$ $\lambda$-close to $P$, we have $B\subset X$ or $B\cap X=\emptyset$;
\item\label{item_def_preparation_3} if $n$ is the height of $P$ and $\pi_{P,\lambda}:K\to\RV^n\times\RV_\lambda$ is the map of Remark \ref{rmk_boule_lambda_proche}, there is $\Xi\subset\RV^{n+1}$ such that $X=\pi^{-1}(\Xi)$.
\end{enumerate}
\end{dfn}
\begin{proof}
Let us justify the equivalences, starting with \ref{item_def_preparation_3}$\implies$\ref{item_def_preparation_1}. Let $x^{(1)}, x^{(2)}\in K$ satisfy the assumptions of item \ref{item_def_preparation_1}. In particular, for all $p\in P$ there is an equality $|x^{(1)}-p|=|x^{(2)}-p|$, yielding $x^{(1)}_j=x^{(2)}_j$ for all $0\leq j\leq n$.  Thus $\pi_{P,\lambda}(x^{(1)})=\pi_{P,\lambda}(x^{(2)})$, giving the result.

Now we prove \ref{item_def_preparation_1}$\implies$\ref{item_def_preparation_2}. Let $B$ be a ball $\lambda$-close to $P$, and let $x,y\in B$ be two elements. We want to show that $x\in X\iff y\in X$, so assume $x\in X$. For every $p\in P$, we have $|x-y|<\lambda|x-p|$, thus $\rv_\lambda(x-p)=\rv_\lambda(y-p)$; by item \ref{item_def_preparation_1}, we find $y\in X$.

Finally we show \ref{item_def_preparation_2}$\implies$\ref{item_def_preparation_3}. Let $x,y\in K$ be such that $\pi_{P,\lambda}(x)=\pi_{P,\lambda}(y)$. We want to see that $x\in K\iff y\in K$. If $x\in P$, then by Lemma \ref{lem_pyr_boules} the point $x$ is the only point in its fibre of $\pi_{P,\lambda}$, so $x=y$. If not, let $\gamma=\min_{p\in P}|x-p|\in\Gamma^\times_K$, which is well defined by Lemma \ref{lem_pyr_boules}. The ball $B_<(x,\lambda\cdot \gamma)$ is then a ball $\lambda$-close to $P$, so it is enough to check that $y\in B$. But by Lemma \ref{lem_pyr_boules} we have $y_i=x_i$ for each $i$, so this comes from the equality $\rv_\lambda(x-x_n)=\rv_\lambda(y-y_n)$, using the fact that $|x-x_n|=\gamma$.
\end{proof}
\begin{rmk}\label{rmk_prep_definissable}
The statement "$P$ $\lambda$-prepares $X$" is first-order: if $(P_q)$ is a definable family of pyramids and $(X_q)$ is a definable family of subsets of $K$, there is a formula $\varphi$ such that, for every $q$ and $\lambda\in(\Gamma^\times_K)_{\leq 1}$, the pyramid $P_q$ $\lambda$-prepares $X_q$ if and only if $K\models\varphi(q,\lambda)$. Actually, each of the three equivalent conditions of the above definition can be written as a first-order formula.

Another easy property (which we can see e.g. from item \ref{item_def_preparation_2}) is that, if $P$ and $Q$ are two pyramids such that $P\subset Q$, any $X$ which is $\lambda$-prepared by $P$ is $\lambda$-prepared by $Q$ as well. In that situation, we say that $Q$ enlarges $P$.
\end{rmk}

The following lemma presents the main elementary methods for building pyramids:
\begin{lem}\label{lem_constr_pyr}
Let $A\subset K\cup\RV^\eq$ be some set of parameters.
\begin{enumerate}
\item\label{item_lem_constr_pyr_1} Let $p_0\in K$ be some point. Then $\{p_0\}$ is a pyramid, $A$-definable if $p_0$ is.
\item\label{item_lem_constr_pyr_2} If $P=(P^{(0)}\subset\dots\subset P^{(n)})$ is an ($A$-definable) pyramid and $0\leq i\leq n$, then $(P^{(0)}\subset\dots\subset P^{(i)})$ is again an ($A$-definable) pyramid.
\item\label{item_lem_constr_pyr_6} Let $P=(P^{(0)}\subset\dots\subset P^{(n)})$ be a pyramid and $f:X\to Y$ be a map such that $P\subset X$. If $f$ is an isometry, or more generally if there is $\gamma\in\Gamma_K^\times$ such that $|f(x_1)-f(x_2)|=\gamma\cdot|x_1-x_2|$ for all $x_1,x_2\in X$, then $f(P)\coloneqq (f(P^{(0)})\subset\dots f(P^{(n)}))$ is a pyramid.
\item\label{item_lem_constr_pyr_7} Let $P$ be an $A$-definable pyramid, and let $(P_B)_B$ be an $A$-definable family of pyramids indexed by a subset of the set of balls $1$-close to $P$. Assume that $P_B\subset B$ for every $B$, and let $n$ be the height of $P$. For $i\geq 0$ we let
\[Q^{(i)}\coloneqq \begin{cases} P^{(i)} & \text{ if }i\leq n \\ P^{(n)}\cup\bigcup_B P_B^{(i-n-1)} & \text{ if }i>n\,. \end{cases}\]
Then $Q$ is an $A$-definable pyramid.
\item\label{item_lem_constr_pyr_3} Any nonempty finite ($A$-definable) set is contained in the support of an ($A$-definable) pyramid. Moreover, if the finite set $S$ is contained in a ball $B$, we may choose the pyramid so that its support is contained in $B$.
\item\label{item_lem_constr_pyr_4} If $P=(P^{(0)}\subset\dots\subset P^{(n)})$ is an ($A$-definable) pyramid and $B\subset K$ an ($A$-definable) open or closed ball such that $P\cap B\neq\emptyset$, let $i$ be the smallest integer with $P^{(i)}\cap B\neq\emptyset$. Then $P\cap B\coloneqq (P^{(i)}\cap B \subset \dots \subset P^{(n)}\cap B)$ is also an ($A$-definable) pyramid, with support the intersection of the support of $P$ with $B$.
\item\label{item_lem_constr_pyr_5} If $(P_s)_{s\in S}$ is a family of pyramids indexed by a finite set $S$, there is a pyramid $Q$ such that $\bigcup_{s\in S}P_s\subset Q$, or equivalently such that $Q$ enlarges each $P_s, s\in S$. In addition, if the family $(P_s)_{s\in S}$ was $A$-definable, then we may take $Q$ such that it is $A$-definable.
\end{enumerate}
\end{lem}
\begin{proof}
\begin{enumerate}
\item Just take $n=0, P^{(0)}=\{p_0\}$.

\item Clear from the definition.

\item Of course $f(P^{(0)})$ is a single point. The second condition is written only in terms of balls and intersections, which are clearly preserved by the map $f$. So $f(P)$ is a pyramid.

\item First, $(Q^{(i)})$ is stationary because the height of $(P_B)_B$ is uniformly bounded by compactness. We just have to check the condition for $i\geq n+1$. So let $B'\subset K\setminus Q^{(i-1)}$ be some ball. Since $i\geq n+1$, the ball $B'$ does not intersect $P$, hence there is a unique ball $B_0$ $1$-close to $P$ such that $B'\subset B_0$. In particular, $B'\cap Q^{(i)} = B'\cap P^{(i-n-1)}_B$, which contains at most one point.

\item Let $S$ be a finite set, possibly $A$-definable. We reason by induction on $\#S$. If $\#S=1$, this is just item \ref{item_lem_constr_pyr_1}. So let us assume the result is known for every finite set with strictly less than $\#S$ elements, and let $p_0=|\frac{1}{\#S}\sum_{x\in S}x$ be the barycenter of $S$, which is definable with the same parameters as $S$. The fibres of the map $x\in S\mapsto \rv(x-p_0)$ give a partition $S=\bigcup_{r\in R}S_r$, which is definable over the same parameters as $S$, with $R\subset \RV$ and $S_r = S\cap p_0+\rv^{-1}(r)$ for each $r\in R$. This partition is nontrivial by choice of $p_0$. By induction, for every $r\in R$, we find a pyramid $P_r$ such that $S_r\subset P_r\subset x_0+\rv^{-1}(r)$, which moreover is $Ar$-definable if $S$ is $A$-definable. Actually, we may even assume the family $(P_r)_{r\in R}$ to be $A$-definable. Then we let $P^{(0)}=\{p_0\}$ and $P^{(i)} = \{P_0\}\cup\bigcup_{r\in R}P_r^{(i-1)}$ for every $i$, which is an $A$-definable pyramid  by item \ref{item_lem_constr_pyr_7}.

\item The intersection $P^{(i)}\cap B$ is a single point, since it is nonempty by hypothesis and contains at most one point by definition of a pyramid,since $P^{(i-1)}\cap B=\emptyset$. Let $i+1\leq j\leq n$ be some integer, and let $B'\subset K$ be a ball such that $(P^{(j-1)}\cap B)\cap B'=\emptyset$. We want to show that the intersection $(P^{(j)}\cap B)\cap B'$ contains at most one point. If $B\cap B'=\emptyset$, this is clear. If not, we necessarily have $B\subset B'$ or $B'\subset B$. But the first case is absurd, since $P^{(i)}\cap B\subset P^{(j-1)}\cap B = (P^{(j-1)}\cap B)\cap B'$ and this first intersection is nonempty by our choice of $i$. So $B'\subset B$, meaning that $P^{(j-1)}\cap B'=\emptyset$, which in turn implies that $P^{(j-1)}\cap B'$ contains at most one point.

\item Let $n$ be the maximum height of the $P_s, s\in S$. We reason by induction on $n$. If $n=0$, this is a direct consequence of item \ref{item_lem_constr_pyr_3}. Then, assume the result is known up to rank $n-1$. Let $(\widetilde P_s)_{s\in S}$ be the family of pyramids we obtain from item \ref{item_lem_constr_pyr_2} with $i=n-1$, and let $Q_0$ be a pyramid ($A$-definable if the family $(P_s)_{s\in S}$ is) whose support contains $\bigcup_{s\in S}\widetilde P_s$. Denote by $N$ the height of $Q_0$. For any maximal open ball $B$ disjoint from $Q_0$, each of the sets $P_s\cap B$ contains at most one point, so by item \ref{item_lem_constr_pyr_3} when $B\cap \bigcup_{s\in S} P_s$ is nonempty we find a pyramid $Q_B$ such that $B\cap\bigcup_{s\in S}P_s\subset Q_B\subset B$. Then let $P^{(i)} = P_0^{(i)}$ if $i\leq N$, and $P^{(i)} = P_0\cup\bigcup_B P_B^{(i-N-1)}$ if $i>N$, where the union is over the set of balls $1$-close to $P_0$ for which $B\cap \bigcup_{s\in S} P_s\neq\emptyset$. This is a pyramid by item \ref{item_lem_constr_pyr_7}, and by Lemma \ref{lem_pyr_boules} it does satisfy $\bigcup_{s\in S}P_s\subset Q$.

Definability is not an issue: by Lemma \ref{lem_pyr_boules}, the family of balls over which we are taking the union is $A$-definable.
\end{enumerate}
\end{proof}

\begin{rmk}
\begin{enumerate}
\item We will further extend, under $0$-hd-minimality, items \ref{item_lem_constr_pyr_3} and \ref{item_lem_constr_pyr_5} to $\RV$-indexed families.
\item The construction in the proof of item \ref{item_lem_constr_pyr_3} echoes the one that proves, in $0$-h-minimal theories, that any finite set definably maps into $\RV$, \emph{cf.} \cite[Lemma 2.5.3]{cluckers_hensel_2022}.
\end{enumerate}
\end{rmk}

One of the main properties of pyramids is that they cannot intersect "too many" balls:
\begin{lem}\label{lem_intersection_boule}
Let $B$ be an open ball of radius $\alpha$, and let $\beta < \alpha$. Let $P$ be any pyramid. Then there exists an open ball $B'\subset B$ of radius $\beta$ such that $P\cap B' = \emptyset$.
\end{lem}
\begin{proof}
Assume by contradiction no such $B'$ exists. Let $n$ be the height of $P$, and let  $\alpha\geq \gamma_0>\dots>\gamma_{n+1}\geq\beta$, which exist since the value group is dense. We prove by induction that, for every $0\leq i\leq n+1$, there is a point $p_i\in P$ of depth at least $i$, giving a contradiction.

Let $B_0$ be an open ball of radius $\gamma_0$ contained in $B$. The intersection $P\cap B_0$ is nonempty, so we may interpret $P\cap B_0$ as a pyramid, by Lemma \ref{lem_constr_pyr}, and this pyramid clearly has height at most $n$. Let $p_0$ be the apex of this pyramid; then $p_0$ is a point of $P$.

Let $i\geq 0$ and suppose we have built $B_i\subset B_{i-1}\subset\dots\subset B_0$ a chain of open balls with respective radii $\gamma_i,\dots,\gamma_0$, such that, for each $j$, the intersection $P\cap B_j$ is a pyramid with apex $p_j\notin B_{j+1}$, with $p_j$ of depth at least $j$ in $P$. Then let $B_{i+1}\subset B_i$ be an open ball of radius $\gamma_{i+1}$ not containing $p_i$, the intersection $P\cap B_{i+1}$ is nonempty so it is a pyramid, whose apex we denote by $p_{i+1}$. Clearly $p_{i+1}\neq p_i$, so $p_{i+1}$ has depth at least $1$ in $P\cap B_i$, thus depth at least $i+1$ in $P$. This proves the induction.
\end{proof}

Finally we show one last result, connecting the algebraic and definable closures to the support of pyramids:
\begin{lem}\label{lem_acl_dcl}
Let $A\subset K$ be some set of parameters. Then $\acl_K(A\cup\RV)=\dcl_K(A\cup\RV)$, and this set is the set of $x\in K$ for which there exists an $A\cup\RV$-definable pyramid $P$ such that $x\in P$.
\end{lem}
\begin{proof}
Let $P$ be an $A\cup\RV$-definable pyramid, and let $x\in P$. By Lemma \ref{lem_pyr_boules}, there is an $A\cup\RV$-definable injective map $\iota_P:P\to\RV^n$, for some $n\geq 0$, hence $x\in\dcl_K(A\cup\RV)$. Then, clearly $\dcl_K(A\cup\RV)\subset\acl_K(A\cup\RV)$. Let finally $x\in\acl_K(A\cup\RV)$ be an algebraic point, and let $X\subset K$ be a finite $A\cup\RV$-definable set containing $x$. By Lemma \ref{lem_constr_pyr}, there is an $A\cup\RV$-definable pyramid $P$ such that $X\subset P$, in particular $x\in P$.
\end{proof}

\subsection{Axioms of hd-minimality}\label{ssec_axiomes}
Let $\cL$ be a language containing $\cL_{val}$ the language of valued fields, and let $\cT$ be an $\cL$-theory of valued fields, whose models have residue characteristic zero and dense value group. We introduce the axiom of $\ell$-hd-minimality:

\begin{dfn}[$\ell$-hd-minimality]\label{def_hd_min}
Let $\ell\geq 0$ be an integer or $\omega$. The theory $\cT$ is $\ell$-hd-minimal if, for every model $K\models\cT$, every $\lambda\in(\Gamma^\times_K)_{\leq 1}$, every set of parameters $A\subset K$ and $A'\subset\RV_\lambda$ such that $\#A'\leq \ell$ (unrestricted if $\ell=\omega$), every $(A\cup\RV\cup A')$-definable subset $X\subset K$, there exists an $A$-definable pyramid $P$ that $\lambda$-prepares $X$.
\end{dfn}

\begin{example}
Let $\ell\in\bN\cup\{\omega\}$, and let $\cT$ be a theory of valued fields with residue characteristic zero and dense value groups. Assume that $\cT$ is $\ell$-h-minimal, in the sense of \cite{cluckers_hensel_2022}. Then $\cT$ is $\ell$-hd-minimal, by Lemma \ref{lem_constr_pyr}.
\end{example}

First we make sure that hd-minimality enjoys some basic properties for a model-theoretic notion. Let us start by the expansion by constants:

\begin{lem}\label{lem_ajout_cst}[Adding constants]
Let $\ell\geq 0$ be an integer or $\omega$. Assume $\Th(K)$ to be $\ell$-hd-minimal, and let $C\subset K\cup\RV^\eq$ be some set. Then $\Th_{\cL(C)}(K)$ is also $\ell$-hd-minimal.
\end{lem}
\begin{proof}
Let $K'\models\Th_{\cL(C)}(K)$ be another model, and let $\lambda\in(\Gamma^\times_{K'})_{\leq 1}, A\subset K', A'\subset\RV_{K',\lambda}$ be as in the definition \ref{def_hd_min}, in particular $\#A'\leq \ell$. Let also $X\subset K'$ be an $(C\cup A\cup\RV_{K'}\cup A')$-definable subset. Let $C_0=C\cap K$, and notice that any element of $C\cap\RV^\eq$ is $(C_0\cup\RV_{K'})$-definable. In particular, $X$ is $(A\cup C_0\cup\RV_{K'}\cup A')$-definable. By $\ell$-hd-minimality of $\Th_\cL(K)=\Th_\cL(K')$, there exists an $(A\cup C_0)$-definable pyramid $P$ in $K'$ that $\lambda$-prepares $X$. In particular, $P$ is $(A\cup C)$-definable, as we wanted.
\end{proof}

Now we show that, to prove $\ell$-hd-minimality, it suffices to check it in a sufficiently saturated model:
\begin{lem}\label{lem_hdmin_sat}
Let $\ell\geq 0$ be an integer or $\omega$, and assume $K$ to be $\aleph_0$-saturated. Then $\Th(K)$ is $\ell$-hd-minimal if and only if the valued field $K$ (instead of the full theory $\Th(K)$) satisfies the conditions from definition \ref{def_hd_min}.
\end{lem}
\begin{proof}
Suppose that $K$ satisfies the $\ell$-hd-minimality condition, and let $K'\models\Th(K)$ be another model. Assume by contradiction that $K'$ does not satisfy this condition, and let $n\in\bN, a\in (K')^n, \lambda\in(\Gamma^\times_{K'})_{\leq 1}, a'\in\RV_{K', \lambda}^\ell$ and $\zeta\in\RV_{K'}^m$ for some $m\in\bN$, as well as $X\subset K'$ be an $(a,\zeta,a')$-definable subset which is $\lambda$-prepared by no pyramid. The negation of the $\ell$-hd-minimality condition can be expressed as an infinite conjunction of $\cL(a,\zeta,a')$-formulas, running over all the formulas that could define a pyramid that $\lambda$-prepares $X$. This infinite conjunction corresponds to a partial $\cL$-type in finitely many variables, realised in $K'$ by $(a,\zeta,a')$; by $\aleph_0$-saturation, this type is realised in $K$ as well, contradiction.
\end{proof}

Finally, we can express $0$-hd-minimality in terms of types:
\begin{lem}\label{lem_type_0hd}
Assume $K$ is $\aleph_0$-saturated. The theory $\Th(K)$ is $0$-hd-minimal if and only if, for every set of parameters $A\subset K$ and every ball $B\subset K\setminus\acl_K(A\cup\RV)$, for all $x,y\in B$, the points $x$ and $y$ have the same type over $A\cup\RV$.
\end{lem}
\begin{proof}
Suppose that $\Th(K)$ is $0$-hd-minimal. Let $A\subset K$ be a set of parameters, $B\subset K\setminus\acl_K(A\cup\RV)$ be a ball. Let $x,y\in B$, we want to see that, for every $A\cup\RV$-definable set $X\subset K$, we have $x,y\in X$ or $x,y\notin X$. So let $X\subset K$ be such a set, and let $P$ be an $A$-definable pyramid that $1$-prepares $X$. By Lemma \ref{lem_acl_dcl}, we have $P\subset\acl(A\cup\RV)$, so $P\cap B=\emptyset$. By definition of preparation, this implies $x,y\in X$ or $x,y\notin X$.

Conversely, let $A\subset K$ be some set of parameters and $X\subset K$ be an $A\cup\RV$-definable subset. We assume that no pyramid $1$-prepares $X$, meaning that, for every $A$-definable pyramid $P$, there is an open ball $B$ such that $B$ is disjoint from $P$ and $B\cap X\neq\emptyset, B$. By putting all these conditions together for every $A$-definable pyramid $P$, we obtain a partial type on the (imaginary) sort of open balls. This type is finitely satisfiable by Lemma \ref{lem_constr_pyr}, item \ref{item_lem_constr_pyr_5}. So let $B$ be an open ball realising it, which must exist by $\aleph_0$-saturation. Then $B$ intersects no pyramid, so $B\cap\acl_K(A\cup\RV)=\emptyset$, but the intersection $B\cap X$ is neither $\emptyset$ nor $B$.
\end{proof}

\subsection{Preparing families}\label{ssec_prep_fam}
\begin{dfn}[Preparing families]
Let $\lambda\in(\Gamma_K^\times)_{\leq 1}$ and $P$ be a pyramid.
\begin{enumerate}
\item Let $X\subset K\times Q$ be any subset, where $Q$ is a Cartesian product of sorts (possibly imaginary). For $q\in Q$, we let $X_q = \{x\in K|(x,q)\in X\}$ be the fibre of $X$ at $q$. We say that $P$ $\lambda$-prepares $X$ if, for every $q\in Q$, the pyramid $P$ $\lambda$-prepares $X_q$.

Equivalently, we also say that $P$ $\lambda$-prepares the family $(X_q)_{q\in Q}$.

\item If $f$ is a function whose graph lives in such a Cartesian product $K\times Q$, we say that $P$ $\lambda$-prepares $f$ if it $\lambda$-prepares the graph of $f$.

\item We say that $P$ prepares $X\subset K\times\RV^m\times\RV_\bullet^n$ uniformly in $\lambda$ if, for every $\lambda\in(\Gamma^\times_K)_{\leq 1}$, the pyramid $P$ $\lambda$-prepares the fibre $X_\lambda\subset K\times\RV^m\times\RV_\lambda^n$.
\end{enumerate}
\end{dfn}

\begin{prop}\label{prop_prepa_unif}
Assume that $\Th(K)$ is $\ell$-hd-minimal, and let $A\subset K$ be some set of parameters. Let $m\geq 0$ be an integer and $X\subset K\times\RV^m\times\RV_\bullet^\ell$ be an $(A\cup\RV)$-definable subset.

Then there exists an $A$-definable pyramid $P$ preparing $X$ uniformly in $\lambda$.
\end{prop}
\begin{proof}
For every $\lambda\in(\Gamma_K^\times)_{\leq 1}$ and every $(\xi,\zeta)\in\RV^m\times\RV_\lambda^\ell$, there is an $A$-definable pyramid $P_{\lambda,\xi,\zeta}$ $\lambda$-preparing $X_{\lambda,(\xi,\zeta)}$. By compactness, there is a finite number of $A$-definable pyramids $P_1,\dots, P_n$ such that, for every $\lambda, (\xi,\zeta)$, there is an $i$ for which $P_i$ $\lambda$-prepares $X_{\lambda,(\xi,\zeta)}$. Let $P$ be an $A$-definable pyramid enlarging all $P_i's$, which exists by Lemma \ref{lem_constr_pyr}. Then $P$ prepares $X$ uniformly in $\lambda$.
\end{proof}
\begin{rmk}
The proposition remains true if we replace $\RV^m$ by any Cartesian product of sorts in $\RV^\eq$.
\end{rmk}

We state separately the particular case $\ell=0$:
\begin{cor}\label{cor_prepa_unif_0}
Assume that $\Th(K)$ is $0$-hd-minimal, and let $A\subset K$ be some set of parameters. Then, for every $(A\cup\RV)$-definable subset $X\subset K\times\RV^m$, there is an $A$-definable pyramid $P$ that $1$-prepares $X$.
\end{cor}

From that, we deduce the following corollaries:
\begin{cor}\label{cor_union_RV_0}
Assume that $\Th(K)$ is $0$-hd-minimal, and let $A\subset K$ be a set of parameters. Let $S$ be a Cartesian product of sorts in $\RV^\eq$.
\begin{enumerate}
\item If $(C_s)_{s\in S}$ is an $A\cup\RV$-definable family of finite subsets of $K$, there is an $A$-definable pyramid $P$ such that $\bigcup_{s\in S}C_s\subset P$.
\item If $(P_s)_{s\in S}$ is an $A\cup\RV$-definable family of pyramids, there exists $P$ an $A$-definable pyramid such that $\bigcup_{s\in S}P_s\subset P$; in other words, $P$ enlarges every $P_s,s\in S$.
\end{enumerate}
\end{cor}
\begin{proof}
In both cases, let $P$ be an $A$-definable pyramid that $1$-prepares the set under consideration, \emph{i.e.} $\{(c,s)\in K\times S|c\in C_s\}$ in the first case and $\{(p,s)\in K\times S|p\in P_s\}$ in the second. Since, for every $s\in S$, neither $C_s$ nor $P_s$ contains a ball, we deduce from Lemma \ref{lem_pyr_boules} that $P$ is as desired.
\end{proof}
In the above corollary, we used the fact that a pyramid $\lambda$-prepares a finite set or the support of a pyramid exactly when it contains it inside its own support, this being true for any $\lambda\in(\Gamma_K^\times)_{\leq 1}$. Once we have a notion of dimension, such a statement will more generally hold for all $0$-dimensional subsets of $K$.

More generally, in the $\ell$-hd-minimal case, the same arguments give:
\begin{cor}\label{cor_union_RV_1}
Assume that $\Th(K)$ is $\ell$-hd-minimal, for some $\ell\in\bN$, and let $A\subset K$. Let $S$ be a Cartesian product of sorts in $\RV^\eq$.
\begin{enumerate}
\item If $(C_s)_{s\in S\times\RV_\bullet^\ell}$ is an $(A\cup\RV)$-definable family of finite sets, there is $P$ an $A$-definable pyramid such that $\bigcup_{s\in S\times\RV_\bullet^\ell}C_s\subset P$.
\item If $(P_s)_{s\in S\times\RV_\bullet^\ell}$ is an $(A\cup\RV)$-definable family of pyramids, there is an $A$-definable pyramid $P$ such that $\bigcup_{s\in S\times\RV_\bullet^\ell}P_s\subset P$.
\end{enumerate}
\end{cor}

\begin{cor}\label{cor_image_RV}
Assume that $\Th(K)$ is $\ell$-hd-minimal, for some $\ell\in\bN$, and let $A\subset K$ be some set of parameters. Then the image of any $(A\cup\RV)$-definable map $f:\RV_\bullet^\ell\to K$ is contained in the support of an $A$-definable pyramid.
\end{cor}
\begin{proof}
Apply Corollary \ref{cor_union_RV_1} to the graph of $f$.
\end{proof}

We also prove a strong stable-embeddedness result (see \cite{chatzidakis_definable_1992} for more on this notion):
\begin{prop}
Assume that $\Th(K)$ is $0$-hd-minimal. Then $\RV$ is stably embedded in $K$, in the following strong sense: for every $A\subset K$, each $A$-definable set $X\subset\RV^m$ is already $\dcl_\RV(A)$-definable.
\end{prop}
\begin{proof}
We may assume $A$ to be finite and reason by induction on its cardinality. Write $A=\widehat A\cup\{a\}$, with $a\notin\widehat A$. Then there is an $\widehat A$-definable set $Y\subset K\times\RV^m$ such that $X=Y_a$. By Corollary \ref{cor_prepa_unif_0}, there is an $\widehat A$-definable pyramid $P$ that $1$-prepares $Y$. Then, according to Lemma \ref{lem_pyr_boules}, the fibre of $\pi_P:K\to\RV^{n+1}$ that contains $a$ is disjoint from $P$, or is a single point in $P$ (with $n$ being the height of $P$). Denote this fibre by $B$. Clearly it is $\widehat A\cup\{\pi_P(a)\}$-definable; moreover, for $a'\in B$, by preparation we find $Y_{a'}=Y_a=X$. So $X$ is $\widehat A\cup\{\pi_P(a)\}$-definable. In particular, we may write $X=Z_{\pi_P(a)}$ for some $\widehat A$-definable set $Z\subset\RV^m\times\RV^{n+1}$. By induction, $Z$ is actually $\dcl_\RV(\widehat A)$-definable, thus $X$ is $\dcl_\RV(A)$-definable.
\end{proof}

\begin{cor}\label{cor_acl_RV_boule}
Assume that $\Th(K)$ is $0$-hd-minimal. Also assume that there is a cardinal $\kappa\geq\aleph_0$ such that $K$ is $\kappa$-saturated, and let $A\subset K$ be such that $|A|<\kappa$. Then the set $\acl_K(A\cup\RV)$ contains no ball from $K$. More precisely, for any ball $B\subset K$, there is a ball $B'\subset B$ disjoint from $\acl_K(A\cup\RV)$.

In addition, $\acl_K(A\cup\RV)$ is topologically closed.
\end{cor}
\begin{proof}
Let $B\subset K$ be a ball, which we assume to be $A$-definable up to adding finitely many parameters. For any $A$-definable map $f:\RV^m\to K$, there is $B'_f\subset B$ a ball contained in $B$ that does not meet the image of $f$, by Corollary \ref{cor_image_RV}. By running over all these maps $f$, the conjunction of these conditions gives a finitely satisfiable type on the sort of open balls, with parameters in $A$. Let $B'$ be a ball realising this type, then $B'\subset B$ and $B'\cap\dcl_K(A\cup\RV)=B'\cap\acl_K(A\cup\RV)=\emptyset$ by Lemma \ref{lem_acl_dcl}.

Let $x\in K\setminus\acl_K(A\cup\RV)$ be any nonalgebraic point. For every $A$-definable map $f:\RV^m\to K$, there is $\gamma\in\Gamma^\times_K$ such that $B_<(x,\gamma)\cap f(\RV^m)=\emptyset$. By running over all those maps $f$, the conjunction of all these assertions gives a finitely satisfiable type on $\Gamma_K^\times$ with parameters in $A$. Let $\gamma$ be a realisation of this type, then $B_<(x,\gamma)$ is an open neighbourhood of $x$ contained in $K\setminus\acl_K(A\cup\RV)$.
\end{proof}

\subsection{Completeness and Henselianity}\label{ssec_complet}
Although it would be completely unreasonable to expect hd-minimal valued fields to be complete in the topological sense, they do satisfy the closest model-theoretic notion, that is being definably spherically complete:
\begin{lem}\label{lem_sph_complet}
Suppose that $\Th(K)$ is $0$-hd-minimal, and  let $Q$ be any definable sort (possibly imaginary). Let $(B_q)_{q\in Q}$ be a (parametrically) definable chain of balls in $K$, that is for every $q,q'\in Q$, we have $B_q\cap B_{q'}\neq\emptyset$  -- or, equivalently, one of the inclusions $B_q\subset B_{q'}$ or $B_{q'}\subset B_q$ --, the set $Q$ being any Cartesian product of possibly imaginary sorts of $K$.

Then the intersection $\cap_{q\in Q}B_q$ is nonempty.
\end{lem}
\begin{proof}
First assume that $Q\subset\Gamma_K^\times$ and, for each $\gamma\in Q$, the ball $B_\gamma$ is an open or closed ball with radius $\gamma$. By Corollary \ref{cor_prepa_unif_0}, there is a definable pyramid $P$ $1$-preparing $(B_\gamma)_{\gamma\in Q}$. For every $\gamma\in Q$, let $P_\gamma = P\cap B_\gamma$, which is a pyramid whenever the intersection is nonempty by Lemma \ref{lem_constr_pyr}, and let $n_\gamma$ be its height. If none of the intersections $P\cap B_\gamma$ is empty, then clearly $(n_\gamma)_{\gamma\in Q}$ is an increasing family of natural numbers, so it is stationary for $\gamma$ small enough in $Q$. As a consequence, for $\gamma$ small enough, all these pyramids share the same apex, giving a point in the intersection. So let us assume that one of these intersections is empty, say $P\cap B_\gamma=\emptyset$. Then $\gamma$ is the smallest element of $Q$, since if $\delta<\gamma$ there is no ball of radius $\delta$ contained in $B_\gamma$ and $1$-prepared by $P$. So the result is clear in that case too.

Now we reduce to the above situation: to do so, for $q\in Q$, let $\gamma_q\in\Gamma_K^\times$ be the radius of $B_q$. For every $\gamma\in\Gamma_K^\times$, the set $\{B_q:q\in Q,\gamma_q=\gamma\}$ contains at most two elements, an open and a closed ball. We define $B_\gamma$ as the smallest of these balls, as well as $Q'$ as the set of $\{\gamma_q:q\in Q\}$. Then $\bigcap_{q\in Q} B_q = \bigcap_{\gamma\in Q'}B_\gamma$, and $(B_\gamma)_{\gamma\in Q'}$ has the desired properties.
\end{proof}

This implies Banach fixed point theorem for definable maps:
\begin{prop}\label{prop_Banach}
Assume that $\Th(K)$ is $0$-hd-minimal. Let $B\subset K^n$ be a ball, and let $f:B\to B$ be a (parametrically) definable map. Suppose that $f$ is contracting, in the sense that, for every distinct $x_1,x_2\in B$, we have $|f(x_1)-f(x_2)|<|x_1-x_2|$.

Then $f$ has a unique fixed point in $B$.
\end{prop}
\begin{proof}
Uniqueness is clear. For $x\in B$, let $B_x$ be the smallest closed ball containing both $x$ and $f(x)$. Let $x,y\in B$ be two distinct points. Then $|f(x)-f(y)|<|x-y|$, so the inequality $|x-y|\leq \max(|x-f(x)|, |f(x)-f(y)|, |f(y)-y|)$ yields $|x-y|\leq \max(|x-f(x)|, |y-f(y)|)$. Hence $x\in B_y$ or $y\in B_x$, and in any case $B_x\cap B_y\neq\emptyset$.

By Lemma \ref{lem_sph_complet}, there is a point $x_0\in\bigcap_{x\in B}B_x$. In particular, $x_0\in B_{f(x_0)}$, \emph{i.e.} $|x_0-f(x_0)|\leq |f(x_0)-f(f(x_0))|$. So $x_0=f(x_0)$.
\end{proof}

Then we can deduce that $K$ is Henselian:

\begin{thm}[hd-minimal fields are Henselian]
Let $K$ be a valued field with residue characteristic zero and dense value group whose theory (in some language $\cL\supset\cL_{val}$) is $0$-hd-minimal. Then $K$ is Henselian.
\end{thm}
\begin{proof}
Let $P\in\cO[X]$ be a polynomial such that $P(0)\in\fm$ and $P'(0)\in\cO^\times$; we want to show that $P$ has a root in $\fm$. Let $f:\fm\to\fm$ be given by the Newton approximation $f(x) = x-P(x)P'(x)^{-1}$. Note that indeed $f$ is well defined by our assumptions. Moreover, for $x,y\in\fm$, we have
\[|P(y) - P(x) - (y-x)P'(x)|\leq |x-y|^2\]
by Taylor expansion at $x$. By inverting $P'(x)$, this gives
\[|P(y)P'(x)^{-1}-y+f(x)|\leq |x-y|^2\,,\]
or
\[|f(x)-f(y)+P(y)(P'(x)^{-1}-P'(y)^{-1})|\leq |x-y|^2\,.\]
Let $a = P'(x)^{-1}-P'(y)^{-1}\in\fm$. By combining this with the symmetric inequality for $y$, we find that
\[|2(f(x)-f(y)) + a(P(y)-P(x))|\leq |x-y|^2\,.\]
But $|P(y)-P(x)|\leq |x-y|$, and since $|a|<1$ we have $|a(P(y)-P(x))|<|x-y|$, as well as $|x-y|^2<|x-y|$. So $|f(x)-f(y)|<|x-y|$, and $f$ is contracting.

By Proposition \ref{prop_Banach}, $f$ has a fixed point $x_0\in\mathfrak m_K$. Then $P(x_0)=0$.
\end{proof}

\subsection{Preparing functions}\label{ssec_fonctions}
Throughout this section, we assume that $K$ is a valued field such that $\Th(K)$ is $1$-hd-minimal.

\begin{lem}\label{lem_fibres_dim_1}
Let $f:K\to K$ be a definable map. Then the set of $y\in K$ such that $f^{-1}(y)$ contains an open ball is contained in the support of a definable pyramid.
\end{lem}
\begin{proof}
Up to adding parameters that would allow defining $f$, we might assume that $f$ is $\empty$-definable. Let $X\subset K$ be the set of all points where $f$ is locally constant. We want to prove that $f(X)$ is contained in the support of a definable pyramid.

Let $W=\{(x,\gamma)|f\text{ est constante sur }B_<(x, \gamma)\}\subset K\times\Gamma_K^\times$. It is an $\emptyset$-definable set, and the projection $W\to K$ has image $X$. Let $P$ be an $\emptyset$-definable pyramid that $1$-prepares $W$. Then $P$ also $1$-prepares $X$.

Let $B_0\subset X$ be an open ball $1$-close to $P$, which is $\RV$-definable by Lemma \ref{lem_pyr_boules}, say by a parameter $\xi$. Over $B_0$, the fibre $W_x$ does not depend on $x$. Let $\gamma_0\in W_x$ be a point in this fibre for some $x\in B_0$. Then $f$ is constant on each of the balls $B_<(x,\gamma_0), x\in B_0$. Let $\gamma_1$ be the radius of $B_0$ and let $\lambda = \gamma_0\gamma_1^{-1}$. Up to reducing $\gamma_0$, we assume $\lambda\leq 1$. Then the family of balls of radius $\gamma_0$ contained in $B_0$ is $\xi$-definably parameterized by a subset of $\RV_\lambda$. By Corollary \ref{cor_union_RV_1}, the image by $f$ of this family of balls is contained in the support of an $\emptyset$-definable pyramid.

By applying compactness to the $\RV$-parameterized family of balls $1$-close to $P$ and single points $\{p\}$, one finds that the image $f(X)$ is contained in a definable pyramid.
\end{proof}

From that we deduce that a definable map is locally constant or injective, as in \cite[Lemma 2.8.2]{cluckers_hensel_2022}:
\begin{lem}\label{lem_const_inj}
Let $f:K\to K$ be an $\emptyset$-definable map. There is an $\emptyset$-definable pyramid $P$ such that, for every open ball $B$ which is $1$-close to $P$, the map $f$ is either constant or injective on $B$.
\end{lem}
\begin{proof}
Let $Y_1\subset K$ be the set of all $y\in K$ such that $f^{-1}(y)$ contains an open ball. By Lemma \ref{lem_fibres_dim_1}, this is contained in a definable pyramid $Q$. Since $Y_1$ is $\emptyset$-definable, we can actually assume that $Q$ is as well, by taking any $\emptyset$-definable pyramid that $1$-prepares $Y_1$. Then there is an $\emptyset$-definable pyramid $P$ that $1$-prepares every fibre $f^{-1}(y), y\in Y_1$: indeed, let $P_y$ be a $y$-definable that $1$-prepares $f^{-1}(y)$, for every $y\in Y_1$. Then let $P$ be an $\emptyset$-definable pyramid that enlarges every $P_y,y\in Y_1$. Such a $P$ exists by Corollary \ref{cor_union_RV_0}, thanks to the fact that the union on $Y_1$ can be seen as a union on $\RV$ via the injection of Lemma \ref{lem_pyr_boules}.

For $y\in Y_0\coloneqq K\setminus Y_1$, let $P_y$ be a $y$-definable that $1$-prepares the set $f^{-1}(y)$. By hypothesis, we must have $f^{-1}(y)\subset P_y$. From the injections $\iota_{P_y}:P_y\to \RV^{n_y}$ (for some natural number $n_y$) defined in Lemma \ref{lem_pyr_boules}, we deduce by gluing and compactness an $\emptyset$-definable injective map $\iota:f^{-1}(Y_0)\to K\times\RV^n$ whose first coordinate is the map $f$. Up to enlarging $P$, we may assume that $P$ $1$-prepares $\mathrm{pr_2}\circ\iota$, where $\mathrm{pr}_2:K\times\RV^n\to\RV^n$ is the projection.

Now we show that $P$ is as required. Let $B\subset K$ be a ball $1$-close to $P$. If $B\cap f^{-1}(Y_0)\neq\emptyset$, then since $P$ $1$-prepares the graph of $\mathrm{pr}_2\circ\iota$ (and in particular its domain) we have $B\subset f^{-1}(Y_0)$. Let us show that $f$ is injective on $B$. Let $x_1,x_2\in B$ be two distinct points, and write $\iota(x_i)=(f(x_i), \iota'(x_i))$. We know that $\iota(x_1)\neq\iota(x_2)$ by injectivity, but on the other hand $\iota'(x_1)=\iota'(x_2)$ by preparation. So we must have $f(x_1)\neq f(x_2)$.

Finally we assume that $B\cap f^{-1}(Y_0) = \emptyset$, \emph{i.e.} $B\subset f^{-1}(Y_1)$. We show that $f$ is constant on $B$. Let $x\in B$ be some point, and set $y=f(x)$. Then $P$ $1$-prepares $f^{-1}(y)$; since $x\in f^{-1}(y)\cap B$, we have $B\subset f^{-1}(y)$.
\end{proof}

Next we show the valuative Jacobian property:

\begin{prop}\label{prop_jac_val_faible}
Assume that $\Th(K)$ is $1$-hd-minimal. Let $f:K\to K$ be an $\emptyset$-definable map. There is an $\emptyset$-definable pyramid $P$ such that for every ball $B$ $1$-close to $P$, we have the following alternative: either $f$ is constant on $B$, or there exists $\nu_B\in\Gamma_K^\times$ such that, for every $x,y\in B$, we have
\[|f(x)-f(y)| = \nu_B\cdot |x-y|\,.\]
Moreover, we may choose $P$ such that, for every open ball $B'\subset B$ with $B$ as above, the image $f(B)$ is a single point (if $f$ is constant on $B$) or an open ball with radius $\nu_B\cdot\mathrm{rad}_{\mathrm{op}}(B')$.
\end{prop}

To prove the proposition, we start with a lemma:

\begin{lem}\label{lem_constante_lip}
Let $Q$ be an $\emptyset$-definable pyramid. Then there is an $\emptyset$-definable pyramid $P$ such that $f$ is Lipschitz on every ball $1$-close to $P$, with the following explicit Lipschitz constant: if $B$ is a ball $1$-close to $P$, with radius $\gamma$, then either $f$ is constant on $B$ or $f$ maps into a single ball $1$-close to $Q$, which we denote by $B'$, with radius $\delta$. In that case, $f$ is $\gamma^{-1}\cdot\delta$-Lipschitz on $B$, meaning that for every $x,y\in B$, we have $|f(x)-f(y)|\leq\gamma^{-1}\cdot\delta\cdot|x-y|$.
\end{lem}
\begin{proof}
Let $n$ be the height of $Q$. For $\lambda\leq 1$, let $\pi_{Q,\lambda}:K\to\RV^n\times\RV_\lambda$ be the map defined in Remark \ref{rmk_boule_lambda_proche}, whose fibres are the balls $\lambda$-close to $Q$ and the single points $\{q\},q\in Q$. Let $f_\lambda = \pi_{Q,\lambda}\circ f: K\to\RV^n\times\RV_\lambda$, this is a $\lambda$-definable map. By Proposition \ref{prop_prepa_unif}, there is an $\emptyset$-definable pyramid $P$ that prepares the $f_\lambda,\lambda\leq 1$, uniformly in $\lambda$. Let $B$ be a ball $1$-close to $P$, and denote by $\gamma$ its radius\,; the case $\lambda=1$ shows that $B$ consists of a single fibre of $f_1$, or equivalently that $f(B)$ maps into a single point $\{q\},q\in Q$ -- in which case there is nothing to do --, or into a ball $1$-close to $Q$, which we denote by $B'$. We also let $\delta$ be the radius of $B'$, and $z\in Q$ be such that $B'$ is $1$-close to $z$.

Let $x,y\in B$ be two points, and let $\epsilon\in ]|x-y|, \gamma]$. Let $B''\subset B$ be the open ball of radius $\epsilon$ that contains both $x$ and $y$. Let $\lambda = \epsilon\cdot\gamma^{-1}\leq 1$, so that $B''$ is $\lambda$-close to $P$. By preparation, the map $f_\lambda$ is constant on $B''$, meaning that $\rv_\lambda(f(x)-z) = \rv_\lambda(f(y)-z)$. Since $|f(x)-z|=|f(y)-z|=\delta$, this means that $|f(x)-f(y)|<\lambda\cdot\delta = \epsilon\cdot \delta\cdot\gamma^{-1}$. By taking the infimum on all $\epsilon>|x-y|$, we do find
\[|f(x)-f(y)|\leq \delta\cdot\gamma^{-1}\cdot |x-y|\,.\]
\end{proof}

\begin{proof}[Proof of the proposition]
For $x\in K$ and $\gamma\in\Gamma_K$, let $W_{x,\gamma}$ be the set of $\eps\in\Gamma_K$ such that $f$ is $\eps$-Lipschitz on $B_<(x,\gamma)$. Also let $\widetilde W_{x,\gamma}$ be the set of $\eps\in\Gamma_K$ such that, for every $y,z\in B_<(x,\gamma)$, we have $|f(y)-f(z)|\geq \eps\cdot |y-z|$. Then let $P_0$ be an $\emptyset$-definable pyramid that $1$-prepares $(W_{x,\gamma})_{x\in K,\gamma\in\Gamma_K}$ and $(\widetilde W_{x,\gamma})_{x\in K,\gamma\in\Gamma_K}$, \emph{i.e.} for every ball $B$ $1$-close to $P_0$ and every $x,y\in B, \gamma\in\Gamma_K$, we have $W_{x,\gamma}=W_{y,\gamma}, \widetilde W_{x,\gamma} = \widetilde W_{y,\gamma}$. Up to enlarging $P_0$, we also assume that $P_0$ $1$-prepares $f$ in the sense of Lemma \ref{lem_const_inj}, and that $0\in P_0$. Take $B$ any ball $1$-close to $P_0$. If $f$ is constant on $B$, there is nothing to do, so we assume that $f$ is injective on $B$, and let $\gamma$ be the radius of $B$.

Then we apply Lemma \ref{lem_constante_lip} to $f^{-1}$. More precisely, let $g:K\to K$ be defined by $g(f(x))=x$ for $x\in B$, and $g(y)=0$ for $y\notin f(B)$. This is an $\RV$-definable map (because $B$ is), and Lemma \ref{lem_constante_lip} applied to $g$ with $P_0$ on the range gives an $\RV$-definable pyramid $Q$. Actually, we may even assume $Q$ to be $\emptyset$-definable: by $0$-hd-minimality, any $\RV$-definable pyramid can be enlarged to an $\RV$-definable one. Then we apply Lemma \ref{lem_constante_lip} once more, this time to the function $f$ with $Q$ on the range, which gives an $\emptyset$-definable pyramid $P_1$; we may assume that $P_1$ enlarges $P_0$.

Recall that $\Gamma_K^\times$ is dense. Let $\lambda<1$, by Lemma \ref{lem_intersection_boule} and density of $\Gamma_K^\times$ there exists $\lambda'\geq\lambda$ and an open ball $B'\subset B$ which is simultaneously $1$-close to $P_1$ and $\lambda'$-close to $P_0$. In particular, $B'$ has radius $\lambda'\cdot\gamma$. Let $\delta$ be the radius of $B''$ the ball $1$-close to $Q$ into which maps $B'$. Then Lemma \ref{lem_constante_lip} shows that $f$ is $\lambda'^{-1}\cdot \gamma^{-1}\cdot\delta$-Lipschitz on $B'$ while $g$ is $\delta^{-1}\cdot\gamma$-Lipschitz on $B''$. In other words, $\lambda'^{-1}\cdot\gamma^{-1}\cdot\delta\in W_{x,\lambda'\cdot\gamma}$ and $\gamma^{-1}\cdot\delta\in\widetilde W_{x,\lambda'\cdot\gamma}$ for some $x\in B'$ and thus, by our choice of $P_0$, for every $x\in B$. Now let $y_1,y_2,z_1,z_2\in B, y_i\neq z_i, i=1,2$ be points in $B$, and let $\nu_i=|\frac{f(y_i)-f(z_i)}{y_i-z_i}|$; we want to prove that $\nu_1=\nu_2$, and we assume $\nu_1\leq\nu_2$. It is enough to see that, for every $\lambda<1$, we have $\nu_1\geq\lambda\cdot\nu_2$. Up to choosing $\lambda$ big enough, we may assume $|y_i-z_i|<\lambda\cdot\gamma,i=1,2$. In particular,
\[\nu_1\leq\lambda^{-1}\cdot\gamma^{-1}\cdot\delta\,,\quad\nu_2\geq\gamma^{-1}\cdot\delta\,\]
with notations from above, which gives the desired conclusion.

Note that we only dealt with a single ball $B$. Nevertheless, since the pyramids $P_0,Q, P_1$ we got for a given $B$ are $\emptyset$-definable, by compactness and Lemma \ref{lem_constr_pyr} we may assume that they do not depend on $B$.

To show the last statement, let us denote by $P_1$ the pyramid we got from the proof of the first part of the proposition. Let $Q$ be an $\emptyset$-definable pyramid that $1$-prepares each of the images $f(B)$ for $B\subset K$ a ball $1$-close to $P$; such a pyramid exists because this is an $\RV$-parameterized family. Finally, let $P$ be an $\emptyset$-definable pyramid enlarging $P_1$ and $1$-preparing the converse images $f^{-1}(\widetilde B)$, where $\widetilde B$ runs over all balls $1$-close to $Q$. We show that $P$ has the desired properties. The first part of the statement is clear, since it already holds for $P_1$. So let $B'\subset B$ be two open balls, with $B$ $1$-close to $P$, and let $B_0$ be the ball $1$-close to $P_1$ containing $B$, as well as $\widetilde B$ the ball $1$-close to $Q$ containing $f(B)$, which exists by our choice of $P$. We let $\gamma$ be the radius of $B'$. By our choice of $Q$, we have $\widetilde B\subset f(B_0)$. Take some point $x$ in $B'$; clearly $f(B')\subset B_<(f(x), \nu_B\cdot\gamma)$, and moreover $f(B')$ is not contained in any strictly smaller ball, so $B_<(f(x),\nu_B\cdot\gamma)\subset \widetilde B$. Let $y\in B_<(f(x), \nu_B\cdot\gamma)$. There exists $z\in B_0$ such that $f(z)=y$; then $|z-x| = \nu_B^{-1}\cdot |y-f(x)| < \gamma$, hence $z\in B'$. So $f(B')=B_<(f(x),\nu_B\cdot\gamma)$, as we claimed.
\end{proof}

Proposition \ref{prop_jac_val_faible} will play a major role in the rest of the paper, and will be strengthened in many ways. First we start with the following lemma:
\begin{lem}\label{lem_acl_avance}
Assume that $\Th(K)$ is $1$-hd-minimal and that $K$ is $\aleph_0$-saturated. Let $B$ be an open ball disjoint from $\acl_K(\RV)$, with radius $\gamma$, and let $\lambda\leq 1,\mu<1$. Let $B'\subset B$ be an open ball with radius $\mu\cdot \lambda\cdot\gamma$ and let $\xi\in\RV_\lambda$. Then there is $a\in\rv_\lambda^{-1}(\xi)$ such that all points in $B'$ have the same type over $\{a\}\cup\RV$. In other words, $B'$ is disjoint from $\acl_K(\{a\}\cup\RV)$.


\end{lem}
\begin{proof}
Let $\widetilde B$ be the open ball of radius $\lambda\cdot\gamma$ containing $B'$, and take $a_0\in \rv_\lambda^{-1}(\xi)$. By Lemmas \ref{lem_intersection_boule} and \ref{lem_acl_dcl}, and using the fact that $K$ is sufficiently saturated, there is $B_0\subset \widetilde B$ an open ball of radius $\mu\cdot\lambda\cdot\gamma$ such that $B_0\cap\acl_K(\{a_0\}\cup\RV) = \emptyset$. Let $b_0\in B_0$ and $b\in B'$. Then $p(x)\coloneqq\tp(b/\RV\cup\{\xi\}) = \tp(b_0/\RV\cup\{\xi\})$, analogously to Lemma \ref{lem_type_0hd}. Indeed, any $(\RV\cup\{\xi\})$-definable subset of $K$ can be $\lambda$-prepared by an $\emptyset$-definable pyramid, and the support of such a pyramid must be disoint from $B$. Since $b,b_0\in\widetilde B$, they lie in the same ball $\lambda$-close to this pyramid, as required.

But, for every $\cL$-formula $\varphi(x,y)$ (with $x,y$ unary variables in $K$, $x$ being the variable and $y$ the parameter) that defines the support of a family of pyramids, the type $p$ contains the formula
\[(\exists y)[(\rv_\lambda(y) = \xi) \wedge (\forall x')(|x-x'|<\mu\cdot\lambda\cdot\gamma \rightarrow \neg\varphi(x',y))]\,,\]
since for $b_0$ point $a_0$ works. By saturation, we find $a\in\rv_\lambda^{-1}(\xi)$ such that ball $B'$ is disjoint from $\acl_K(\{a\}\cup\RV)$. By Lemma \ref{lem_type_0hd}, $a$ is as required.

\end{proof}

\begin{prop}\label{prop_rv_jac_faible}
Assume that $\Th(K)$ is $1$-hd-minimal. Let $f:K\to K$ be an $\emptyset$-definable map. Then there exists an $\emptyset$-definable pyramid $P$ such that, for every ball $B$ $1$-close to $P$, we have the following alternative: either $f$ is constant on $B$, or there is $\xi_B\in\RV$ such that, for every $x,y\in B$,
\[\rv(f(x)-f(y)) = \xi_B\cdot\rv(x-y)\,.\]
\end{prop}
\begin{proof}
We may assume that $K$ is $\aleph_0$-saturated. By compactness, it suffices to show that, for every $\mu<1$ and every ball $B$ $\mu$-close to $P$, we have the desired alternative; so fix such a $\mu$. For $a\in K$, we let $f_a(x) = f(x)-ax$. For $x,y\in K$ two distinct points, we also denote by $q_f(x,y) = \frac{f(x)-f(y)}{x-y}$ the variation rate of $f$ between $x$ and $y$. Then the variation rate of $f_a$ between $x$ and $y$ is $q_f(x,y)-a$.

Now we apply Proposition \ref{prop_jac_val_faible} to each of the maps $f_a, a\in K$, giving everytime an $a$-definable pyramid $P_a$. By compactness, we may assume that $(P_a)_{a_in K}$ is $\emptyset$-definable.

Let $\widetilde B$ be an open ball that is disjoint from $\acl_K(\RV)$, whose radius we denote by $\gamma$, and let $B\subset\widetilde B$ have radius $\mu\cdot\gamma$. By compactness, it is enough to prove the result on $B$. If $f$ is constant on $B$, there is nothing to do. Else, by Proposition \ref{prop_jac_val_faible}, there is $\nu_B\in\Gamma_K^\times$ such that, for every $x,y\in B$, we have $|q_f(x,y)|=\nu_B$. For $\xi\in\RV$, by Lemma \ref{lem_acl_avance} there is $a_\xi\in\rv^{-1}(\xi)$ such that $B\cap\acl_K(\{a_\xi\}\cup\RV)=\emptyset$. By applying Proposition \ref{prop_jac_val_faible} to $f_{a_\xi}$, we find $\nu_B^\xi$ such that, for every $x,y\in B$, we have $|q_f(x,y)-a_\xi|=\nu_B^\xi$.

Let $x_0,y_0\in B$ be two distinct points, and let $\xi = \rv(q_f(x_0,y_0))$, so that $|q_f(x_0,y_0)-a_\xi|<|q_f(x_0,y_0)|=\nu_B$, hence $\nu_B^\xi<\nu_B$. For $x,y\in B$ two distinct points, we have
\[|q_f(x,y)-a_\xi|=\nu_B^\xi<\nu_B = |q_f(x,y)|\,,\]
\emph{i.e.} $\rv(q_f(x,y)) = \rv(a_\xi)=\xi$, which does not depend on $x,y$.
\end{proof}

Finally we can deduce derivability (almost everywhere) of definable maps, in a strengthened sense (see \cite[Definition 3.1.2]{cluckers_hensel_2022}):

\begin{dfn}
A map $f:K\to K$ has a \emph{strict derivative} at a point $x\in K$ if the limit
\[\lim_{y,z\to x, y\neq z}\frac{f(y)-f(z)}{y-z}\]
exists. Then it is equal to the derivative $f'(x)$ of $f$ at $x$.
\end{dfn}

\begin{thm}\label{thm_der}
Assume that $\Th(K)$ is $1$-hd-minimal. Let $f:K\to K$ be an $\emptyset$-definable map. Then there is an $\emptyset$-definable pyramid $P$ such that $f$ has strict derivatives at every $x\in K\setminus P$.
\end{thm}
\begin{proof}
For $a\in K$, let $f_a:x\in K\mapsto f(x)-ax$, so that $(f_a)_{a\in K}$ is an $\emptyset$-definable family of maps $K\to K$. For $x,y\in K$ two distinct points, also let $q_f(x,y)=\frac{f(x)-f(y)}{x-y}$ be the variation rate of $f$ between $x$ and $y$.

We might assume that $K$ is $\aleph_0$-saturated. Let $x_0\in K\setminus\acl_K(\RV)$; by Lemma \ref{lem_acl_dcl} and compactness, it suffices to check that $f$ has a strict derivative at $x_0$. By Corollary \ref{cor_acl_RV_boule}, there is an open ball $B\subset K\setminus\acl_K(\RV)$ containing $x_0$, whose radius we denote by $\gamma$. Let $\mu<1$, and for $\lambda < 1$ let $B_\lambda\coloneqq B_<(x_0, \lambda\cdot\gamma\cdot\mu)$.

Let $\lambda\in\Gamma_K^\times, \xi\in\RV_\lambda$. By Lemma \ref{lem_acl_avance}, there exists $a_\xi\in\rv_\lambda^{-1}(K)$ such that $\acl_K(\{a_\xi\}\cup\RV)\cap B_\lambda = \emptyset$. By Proposition \ref{prop_rv_jac_faible} applied to $f_{a_\xi}$, there is $\zeta_\xi\in\RV$ such that, for every two distinct points $x,y\in B_\lambda$, we have $q_f(x,y)\in a_\xi + \rv^{-1}(\zeta_\xi)$.

Let $\nu_B$ be the valuation of $q_f(x,y)$ on $B_1$ (which, by Proposition \ref{prop_rv_jac_faible}, does not depend on the choice of $x,y\in B_1$ two distinct points). Then $\RV_\lambda$ parameterizes the balls with radius $\lambda\cdot\nu_B$ at distance $\nu_B$ from $0$. Let $y_0\in B_\lambda$ be distinct from $x_0$, $\xi=\rv_\lambda(q_f(x_0,y_0))$. Then $q_f(x_0,y_0)\in a_\xi+\rv^{-1}(\zeta_\xi)$, but $|q_f(x_0,y_0)-a_\xi|<\lambda\cdot\nu_B$, so the radius of the ball $\rv^{-1}(\zeta_\xi)$ is strictly lower than $\lambda\cdot\nu_B$.

So, for every $\lambda\leq 1$, the set $\{q_f(x,y):x,y\in B_\lambda, x\neq y\}$ is contained in an open ball $C_\lambda$ with radius $\lambda\cdot\nu_B$. Clearly the family $(C_\lambda)_{\lambda\leq 1}$ is $\{x_0\}\cup\RV$-definable, and $C_\lambda \subset C_{\lambda'}$ whenever $\lambda \leq \lambda'$. By Lemma \ref{lem_sph_complet}, the intersection $\bigcap_{\lambda\leq 1}C_\lambda$ is nonempty. On the other hand, it is contained in balls with arbitrarily small radius, so it consists of a single point. This shows that $f$ has a strict derivative at $x_0$, equal to the unique point in the intersection.
\end{proof}

Now we can use Theorem \ref{thm_der} to rephrase the $\RV$-Jacobian property:

\begin{cor}\label{cor_prop_jac_rv}
Assume that $\Th(K)$ is $1$-hd-minimal. For every $\emptyset$-definable map $f:K\to K$, there is an $\emptyset$-definable pyramid $P$ such that, for every ball $B\subset K$ $1$-close to $P$, we have the following properties:
\begin{enumerate}
\item $f$ has a derivative on $B$;
\item the map $\rv(f')$ is constant on $B$;
\item for every $x_1,x_2\in B$, we have $\rv(f(x_1)-f(x_2)) = \rv(f')\cdot \rv(x_1-x_2)$;
\item if $f'\neq 0$, then for every open ball $B'\subset B$ with radius $\gamma$, the image $f(B')$ is an open ball with radius $|f'|\cdot\gamma$.
\end{enumerate}
\end{cor}
\begin{proof}
By taking $P$ to satisfy the conditions of Propositions \ref{prop_jac_val_faible} and \ref{prop_rv_jac_faible} and such that $P$ contains all the points where $f$ has no derivative, by Theorem \ref{thm_der}, it suffices to check that the constant $\xi_B$ from Proposition \ref{prop_rv_jac_faible} is equal to $\rv(f')$. But this just follows from the fact that $\rv(\frac{f(y_1)-f(y_2)}{y_1-y_2})=\xi_B$ for every distinct $y_1,y_2\in B$.
\end{proof}

\subsection{Compatible domain and range preparation}\label{ssec_comp_prep}
We may state a result on compatible domain and range preparation for a function:

\begin{prop}[Compatible domain and range preparation]\label{prop_prep_dom_im}
We assume that $\Th(K)$ is $1$-hd-minimal. For any $\emptyset$-definable map $f:K\to K$ and any $\emptyset$-definable pyramid $P_0$, there exist two $\emptyset$-definable pyramids $P$ and $Q$ such that:
\begin{enumerate}
\item $P_0\subset P$;
\item $f(P)\subset Q$;
\item for every $\lambda\in(\Gamma_K^\times)_{\leq 1}$, every ball $B$ $\lambda$-close to $P$, the image $f(B)$ is either a single point $\{q\},q\in Q$, or a ball $\lambda$-close to $Q$.
\end{enumerate}
\end{prop}
\begin{proof}
First we use Proposition \ref{prop_jac_val_faible} to enlarge $P_0$ to a pyramid $P_1$ satisfying the conclusions of this lemma. Let $Q$ be a pyramid containing $f(P_1)$ and $1$-preparing the family $(f(B_\xi))_\xi$, where $(B_\xi)_\xi$ is the $\RV^k$-parameterized family of balls $1$-close to $P_1$, for some $k\geq 1$. Let $X\subset K$ be the locus of points where $f$ is not locally constant. By assumption, $P_1$ $1$-prepares $X$. Then we claim that there exist $P$ an $\emptyset$-definable pyramid such that $P$ enlarges $P_1$, $f(P)\subset Q$ and $f^{-1}(Q)\cap X \subset P$.

Indeed, for every ball $B_\xi$ which is $1$-close to $P_1$ and contained in $X$, the map $f^{-1}:f(B_\xi)\to B_\xi$ satisfies the assumption of item \ref{item_lem_constr_pyr_6} from Lemma \ref{lem_constr_pyr}, thus $B_\xi\cap f^{-1}(Q)$ is empty or a pyramid. By item \ref{item_lem_constr_pyr_7} from the same lemma, we define a pyramid $P$ by gluing together the pyramids $B_\xi\cap f^{-1}(Q)$ for $B_\xi\subset X$ along $P_1$. Clearly $(P,Q)$ is as claimed. Now we want to show that $P$ and $Q$ have the required properties.

The first two points follow immediately from the construction, so only the third one remains to prove. Let us start by the case $\lambda=1$. Let $B\subset K$ be a ball $1$-close to $P$, and let $B_1$ be the ball $1$-close to $P_1$ containing $B$. If $f(B_1)$ is a single point, there is nothing to do, so let us assume that $B_1\subset X$ and $f(B_1)$  is an open ball. In that case, if $f(B_1)\cap Q=\emptyset$, then since $Q$ $1$-prepares $f(B_1)$ we must have that $f(B_1)$ is a ball $1$-close to $Q$; on the other hand, $B_1\cap P=f^{-1}(Q)\cap B_1=\emptyset$, so $B_1$ is $1$-close to $P$, which means that $B=B_1$, so we have the desired property. If $f(B_1)\cap Q\neq\emptyset$, the intersection $B_1\cap P$ is nonempty, so there exists $p\in B_1\cap P$ such that $B$ is $1$-close to $p$. Then $f(B)$ is a ball $1$-close to $f(p)$ by the valuative Jacobian property (Proposition \ref{prop_jac_val_faible}), hence a ball $1$-close to $Q$, since $f(B)\cap Q=\emptyset$.

Finally, let $\lambda\in(\Gamma_K^\times)_{<1}$, and let $B$ be a ball $\lambda$-close to $P$. Let $B'$ be the ball $1$-close to $P$ containing $B$. We know that $f(B)$ is a ball, the valuative Jacobian property gives $\mathrm{rad}_{\mathrm{op}}(f(B)) = \lambda\cdot\mathrm{rad}_{\mathrm{op}}(f(B'))$, which together with the first point implies that $f(B)$ is a ball $\lambda$-close to $Q$.
\end{proof}

\subsection{Dimension theory and b-minimality}\label{ssec_dim}
On several occasions, we saw occurrences of the condition "$X\subset K$ is contained in a pyramid", which plays here the same role as condition "$X\subset K$ is finite" for h-minimality. In a $1$-h-minimal theory, we have a dimension theory \cite[§5.3]{cluckers_hensel_2022}, so that this condition is equivalent to having dimension $0$. This also holds in a $1$-hd-minimal theory, and we develop now the $1$-hd-minimal dimension theory.

Throughout the entire section, we assume that $K$ is a valued field with residue characteristic zero and dense value group such that $\Th(K)$ is $1$-hd-minimal.

A first approach consists in just noticing that any $1$-hd-minimal theory actually is b-minimal \cite{cluckers_b-minimality_2007}:
\begin{prop}\label{prop_b-min}
Let us assume that $\Th(K)$ is $1$-hd-minimal. Then the two-sorted structure $(K,\RV)$, obtained by adding to $K$ the auxiliary sort $\RV$ endowed with $\rv:K\to\RV$, is b-minimal.

More precisely, it is b-minimal with center $B=\{(a,b,x)\in K^\times\times K^2:|x-b|=|a|\}$ and preservation of all balls, in the sense of \cite[Definitions 2.1, 5.1 \& 6.2]{cluckers_b-minimality_2007}.
\end{prop}
\begin{proof}
Let $A\subset K\cup\RV$ be a set of parameters. Let $X\subset K, F:X\to K$ be $A$-definable, and let $P$ be an $A$-definable pyramid $1$-preparing $X$. Then Lemma \ref{lem_pyr_boules} provides us with an $A$-definable map $\pi_P:X\to \RV^k$ for some integer $k$ whose fibres are single points or open balls, as required by Axiom (b1). Axiom (b3) is exactly given by Lemma \ref{lem_const_inj}. As for Axiom (b2), it follows from Corollary \ref{cor_union_RV_0}.

Preservation of all balls comes from Proposition \ref{prop_jac_val_faible}. If $X\subset K$ is $A$-definable and $P$ is an $A$-definable pyramid that $1$-prepares $X$, and if we let $\pi_P:X\to \RV^k$, the map $x\in X\mapsto x_n\in P$ factorises through $\pi_P$ into a map $c:R\subset\RV^k\to K$ by Lemma \ref{lem_pyr_boules}, giving the center we were looking for.
\end{proof}

This would allow us to get a notion of dimension, via the general machinery of b-minimality \cite{cluckers_b-minimality_2007}. However, we will rather give alternative definitions and proofs, relying on the algebraic closure, which can also be of independent interest. In the following, we assume that $\Th(K)$ is $1$-hd-minimal.

\begin{dfn}\label{def_dim}
Let $X\subset K^n\times\RV^m$ be a definable set. We define $\dim X$ as the maximal integer $d$ such that there exists a coordinate projection $K^n\times\RV^m\to K^d$ such that the image of $X$ contains an open ball.
\end{dfn}

First, this notion of dimension coincides with the b-minimal one:
\begin{lem}
For every definable set $X\subset K^n\times\RV^m$, the integer $\dim X$ is the dimension of $X$ in the sense of \cite[Definition 4.1]{cluckers_b-minimality_2007}.
\end{lem}
\begin{proof}
Let $X'$ be the image of $X$ under the projection $K^n\times\RV^m\to K^n$; obviously $\dim X'=\dim X$, and the two sets $X, X'$ share the same b-minimal dimension by definition. So we may as well assume $m=0$ and $X=X'$. Let $Y\subset X$ be a cell (in the b-minimal sense) of type $(i_1,\dots, i_n)$. We let $d=i_1+\dots+i_n$ and define $\pi:K^n\to K^d$ as the projection along coordinates $x_j$ such that $i_j=1$. By induction, and by definition of a cell, $\pi(Y)$ contains an open ball, so $d\leq \dim X$. Hence the b-minimal dimension is at most $\dim X$.

Conversely, let $\pi:K^n\to K^d$ be any coordinate projection. There exists a cell decomposition (in the b-minimal sense) of $X$ which, after projection by $\pi$, becomes a cell decomposition of $\pi(X)$. For every cell in the decomposition, would its dimension be strictly less than $d$, it could contains no ball (by Axiom (b2)). This remains true after a finite union, so if all the cells have dimension strictly less than $d$, then $\pi(X)$ cannot contain an
open ball. This gives the converse inequality.
\end{proof}

Now we introduce a third point of view on dimension, using the algebraic closure. However, unlike what happened in $1$-h-minimal theories \cite[Lemma 5.3.5]{cluckers_hensel_2022}, we cannot restrict ourselves to the absolute algebraic closure: indeed, a dimension coming from an algebraic closure always has the property that $0$-dimensional sets are finite nonempty sets, while a pyramid should be $0$-dimensional but could very well be infinite. To solve this problem, we take the algebraic closure relative to $\RV$:

\begin{lem}\label{lem_acl_echange}
The algebraic closure in $K$ has the exchange property relative to $\RV$: if $a,b\in K$ and $c\in K^m$ are such that $b\in\acl(ac\cup\RV)\setminus\acl(c\cup\RV)$, then $a\in\acl(bc\cup\RV)$.
\end{lem}
\begin{proof}
Assume that $b\in\acl(ac\cup\RV)\setminus\acl(c\cup\RV)$, then by Lemma \ref{lem_acl_dcl} there is a $(\{c\}cup\RV)$-definable map $f:K\to K$ such that $f(a)=b$. Let $P$ be a $c$-definable pyramid such that, for every open ball $B$ which is $1$-close to $P$, the map $f$ is constant or injective on $B$ (Lemma \ref{lem_const_inj}). Let $\pi_P:K\to \RV^n$ be the $c$-definable from Lemma \ref{lem_pyr_boules}, and denote by $B$ the fibre of $\pi_P$ containing $a$. If $f$ is constant on $B$, then since $B$ is $(\{c\}\cup\RV)$-definable, being a fibre of $\pi_P$, the value $b$ of $f$ on $B$ is $(\{c\}\cup\RV)$-definable as well, which is a contradiction. So $f$ is injective on $B$, hence $(f_{|B})^{-1}$ is a $(\{c\}\cup\RV)$-definable map sending qui envoie $b$ sur $a$, so that $a\in\dcl(bc\cup\RV)$, whence the result.
\end{proof}

Using this lemma, we are able to imitate the classical definitions and introduce an $\acl$-dimension:
\begin{dfn}
Let $A\subset K$.
\begin{enumerate}
\item Let $c\in K^m, m\geq 0$. We say that $c$ is algebraically independent on $A$ if, for every $1\leq i\leq m$, we have $c_i\notin\acl((c_j)_{j<i}\cup A\cup \RV)$.
\item Let $c\in K^m, m\geq 0$. The rank of $c$ on $A$, denoted by $\rg^{\acl}_A(c)$, is the largest integer $d$ such that there exist $1\leq i_1<\dots <i_d\leq m$ such that $(c_{i_j})_{1\leq j\leq d}$ is algebraically independent on $A$.
\item Let $X\subset K^m\times\RV^n, m,n\geq 0$ an $A$-definable set. The $\acl$-dimension of $X$, denoted by $\dim^{\acl} X$, is the largest integer $d$ such that, in some elementary extension $K'$ of $K$, there exists $(c,\xi)\in X$ such that $\rg^{\acl}_A(c) = d$.
\end{enumerate}
\end{dfn}

Let us justify a few elementary properties of rank and $\acl$-dimension.

\begin{lem}\label{lem_acl_rg}
Let $A\subset K$.
\begin{enumerate}
\item Let $c\in K^m$ and $K'$ be an elementary extension of $K$. Then $c$ is algebraically independent on $A$ in the sense of $K$ if and only if it is also in the sense of $K'$.
\item Let $c\in K^m$ and let $\sigma\in\mathfrak S_m$. We denote by $c^\sigma$ the $m$-tuple obtained from $c$ by permuting coordinates. Then $\rg^{\acl}_A(c) = \rg^{\acl}_A(c^\sigma)$.
\item Let $K'$ be an elementary extension of $K$ and $A\subset A'\subset K'$. Let $X\subset K^m\times\RV^n$ be an $A$-definable set. Then the $\acl$-dimension of $X$, seen as an $A$-definable subset of $K$, coincides with the $\acl$-dimension of $X$, seen as an $A'$-definable subset of $K'$.
\end{enumerate}
\end{lem}
\begin{proof}
\begin{enumerate}
\item Assume that $c$ is not algebraically independent on $A$ in the sense of $K'$. Let $1\leq i\leq m$ be such that $c_i\in\acl((c_j)_{j<i}\cup A\cup\RV)$. Then there is a $(c_j)_{j<i}\cup A$-definable map $f:\RV_{K'}^n\to K'$ and a point $\xi\in\RV_{K'}^n$ such that $f(\xi)=c_i$. But the statement $(\exists\xi)f(\xi)=c_i$ is an $\cL(K)$-formula. Being true in $K'$, it must also hold in $K$, so $c$ is not algebraically independent on $A$ in the sense of $K$.
\item This is a consequence of the exchange property, and the proof goes as in a pre-geometric theory by just checking the case of simple transpositions $(i,i+1)$.
\item First, it is clear from the first point that going from $K$ to $K'$ does not change the $\acl$-dimension, so in the following we assume that $K=K'$ is a $|A'|^+$-saturated model. Let $(c,\xi)\in X$ be a point, we show that there exists $(c',\xi)\in X$ such that, for every $1\leq i\leq n$, we have $c_i\in\acl((c_j)_{j<i}\cup A\cup\RV)$ if and only if $c'_i\in\acl((c'_j)_{j<i}\cup A'\cup\RV)$. In particular, $\rg^{\acl}_A(c)=\rg^{\acl}_{A'}(c')$, giving the result. Actually, we construct $c'$ in such a way that $\tp(c'/A\cup\RV) = \tp(c/A\cup\RV)$.

Let $1\leq i\leq m$ and assume we have found $(c'_j)_{j<i}$ such that $\tp((c'_j)_{j<i}/A\cup\RV)=\tp((c_j)_{j<i}/A\cup\RV)$. If $c_i\in\acl((c_j)_{j<i}\cup A\cup\RV)$, let $f:K^{i-1}\to K$ be an $A\cup\RV$-definable map such that $f(c_1,\dots, c_{i-1})=c_i$. Then we let $c'_i=f(c'_1,\dots, c'_{i-1})$. If not, let $p(x_1,\dots, x_i)=\tp(c_j)_{j\leq i}/A\cup\RV)$ as well as $q(x_i)=p(c'_1,\dots, c'_{i-1},x_i)$. So we want to find $c'_i\models q$ such that $c'_i\notin\acl_K((c'_j)_{j<i}\cup A'\cup\RV)$. To do so, let $d$ realise $q$. In particular, we have $d\in K\setminus\acl_K((c'_j)_{j<i}\cup A\cup\RV)$. This set is topologically open, so there is $B$ an open ball in it such that $d\in B\subset K\setminus\acl_K((c'_j)_{j<i}\cup  A\cup \RV)$ by Corollary \ref{cor_acl_RV_boule}, and Lemma \ref{lem_type_0hd} shows that every $d'\in B$ realises $q$. By Corollary \ref{cor_acl_RV_boule} again, there is a ball $B'\subset B$ disjoint from $\acl_K((c'_j)_{j<i}\cup A'\cup\RV)$. Then any $c'_i\in B'$ has the required properties.
\end{enumerate}
\end{proof}

The following lemma will allow us to show that $\dim^{\acl}$ coincides with the dimension $\dim$ from above:
\begin{lem}\label{lem_point_interieur}
Let $\kappa$ be an infinite cardinal. We assume that $K$ is $\kappa$-saturated. Let $A\subset K$ be a small set of parameters, meaning that $|A|<\kappa$. An $A$-definable subset $X\subset K^m$ has nonempty interior if and only if $\dim^{\acl} X=m$.

More precisely, if $x\in X$ is algebraically independent on $A$, then it is interior to $X$.
\end{lem}
\begin{proof}
Suppose that $X$ has nonempty interior; without loss, assume $X$ is a ball. We reason by induction on $m$. Let $Y$ be the projection of $X$ to the $m-1$ first coordinates, and let $y\in Y$ be algebraically independent on $A$. Write $X=Y\times Z$. By Corollary \ref{cor_acl_RV_boule}, there exists $z\in Z$ such that $z\notin\acl(y\cup A\cup\RV)$. So $(y,z)\in X$ is algebraically independent on $A$.

Now we show the converse. Let $x\in X$ be algebraically independent on $A$. Again, we reason by induction and write $x=(y,z), y\in K^{m-1}, z\in K$. Since $z\notin\acl_K(y\cup A\cup\RV)$, by Corollary \ref{cor_acl_RV_boule} there is a ball $B\subset K$ containing $z$ such that $B\subset K\setminus\acl_K(y\cup A\cup\RV)$. On the other hand, by induction, since $y$ is algebraically independent on $\{z\}\cup A$ by Lemma \ref{lem_acl_echange}, it is interior to the fibre $X_z$. Let $B'\subset K^{m-1}$ be such that $y\in B'\subset X_z$. Then all $z'\in B$ have the same type over $y\cup A\cup\RV$ by Lemma \ref{lem_type_0hd}, so $B'\subset X_{z'}$ for every $z'\in B$. Finally, $x\in B'\times B\subset X$.
\end{proof}

\begin{lem}\label{lem_dim_egales}
Let $X\subset K^m\times\RV^n$ be a definable set. We have an equality
\[\dim X = \dim^{\acl} X\,.\]
\end{lem}
\begin{proof}
Clearly $\dim X$ is invariant under elementary extensions, so we may assume that $K$ is $\aleph_0$-saturated, and fix $A\subset K$ a finite set of parameters such that $X$ is $A$-definable. We can also reduce to $n=0$, since, if $Y$ is the projection of $X$ to $K^m$, certainly $\dim X=\dim Y, \dim^{\acl} X = \dim^{\acl} Y$.

First, we note that case $\dim X=m$ was dealt with in Lemma \ref{lem_point_interieur}, since $\dim X=m$ is equivalent to $X$ having nonempty interior. Now let $\pi:X\to K^d$ be a coordinate projection whose image contains a ball. Let $y\in \pi(X)$ be algebraically independent on $A$, which exists as we just mentioned, and let $x\in X$ be such that $\pi(x)=y$. By Lemma \ref{lem_acl_rg}, we have $\rg^{\acl}_A(x)\geq d$, so $\dim^{\acl} X\geq\dim X$.

Let $x\in X$ be such that $\rg^{\acl}_A(x)=\dim^{\acl}X$, and let $d$ be this dimension. Let $1\leq i_1<\dots<i_d\leq m$ be such that $(x_{i_j})_{1\leq j\leq d}$ are algebraically independent on $A$, and let $\pi:K^m\to K^d$ be the projection along coordinates $i_1<\dots <i_d$. By Lemma \ref{lem_point_interieur}, $\pi(x)$ is interior to $\pi(X)$; in particular, $\pi(X)$ has nonempty interior, so $\dim X\geq \dim^{\acl}X$.
\end{proof}

Now we can prove the theorem that summarises the main properties of dimension, concluding this section dedicated to the basic properties of hd-minimality:

\begin{thm}\label{thm_dim}
We assume that $\Th(K)$ is $1$-hd-minimal. Let $X,Y\subset K^m\times\RV^p$ and $Z\subset K^n\times\RV^q$ be (parametrically) definable sets, which we assume to be nonempty, and let $f:X\to Z$ be a definable map. Then:
\begin{enumerate}
\item\label{item_thm_dim1} For every $d\leq m$, we have $\dim X\geq d$ if and only if there is a definable map $\pi:K^m\times\RV^p\to K^d$ such that $\pi(X)$ has nonempty interior.

Moreover, if $\pi:K^m\times\RV^p\to K^m$ is the projection, then $\dim X=\dim\pi(X)$.
\item\label{item_thm_dim2} $\dim(X\cup Y) = \max(\dim X,\dim Y)$.
\item\label{item_thm_dim3} For every $d\leq m$, the set $\{z\in Z:\dim f^{-1}(z)=d\}$ is definable over the same parameters as $f$.
\item\label{item_thm_dim4} If all fibres of $f$ have the same dimension $d$, then $\dim X=d+\dim Z$.
\item\label{item_thm_dim5} There is $x\in X$ such that the dimension of $X$ equals the dimension of $X$ at $x$: in other words, for every $\gamma\in\Gamma_K^\times, \dim (X\cap B_<(x,\gamma)) = \dim X$.
\item\label{item_thm_dim6} If $\dim X=m$, we have $\dim(\overline X\setminus X)<\dim X$, where $\overline X$ is the closure of $X$ in the valuation topology, with the discrete topology on $\RV$.
\end{enumerate}
\end{thm}
\begin{proof}
Again, we may go to an elementary extension and assume that $K$ is $\aleph_0$-saturated, except for item \ref{item_thm_dim5}.
\begin{enumerate}
\item The second half of the statement is clear and we already mentioned it. As for the first, certainly there exists $\pi:K^m\times\RV^p\to K^{\dim X}$ a map such that $\pi(X)$ has nonempty interior, since we could take a coordinate projection. Conversely, let $\pi$ be such a map, and let $A$ be a set of parameters over which everything is definable. Let $y\in\pi(X)$, and let $x\in X$ be such that $y=\pi(x)$. Then $\rg^{\acl}_A(y)\leq\rg^{\acl}_A(x,y) = \rg^{\acl}_A(x)$, where we used Lemma \ref{lem_acl_rg} is the inequality for permuting the coordinates, so $\dim\pi(X)\leq\dim X$ thanks to Lemma \ref{lem_dim_egales}. But if $\pi(X)$ has nonempty interior, we have $\dim\pi(X)=d$. So $\dim X\geq d$.
\item Clear, e.g. by using the $\acl$-dimension.
\item This follows from Definition \ref{def_dim}, which easily allows writing first-order formulas for dimension.
\item Let $A$ be a finite set of parameters such that $f$ is $A$-definable. Find $z\in Z$ with $\rg^{\acl}_A(z) = \dim Z$, and let $x\in f^{-1}(z)$ be such that $\rg^{\acl}_{z\cup A}(x)=d$. Then $\rg^{\acl}_A(x) = \rg^{\acl}_A(x,z) = \rg^{\acl}_A(z) + \rg^{\acl}_{z\cup A}(x)=\dim Z+d$, so $\dim X\geq d+\dim Z$. Conversely, if we take $x\in X$ such that $\rg^{\acl}_A(x)=\dim X$, let $z=f(x)$. Then $\rg^{\acl}_A(z)\leq\dim Z$ and $\rg^{\acl}_{z\cup A}(x)\leq \dim f^{-1}(z)=d$, so the same computation gives the converse inequality.
\item This will follow from cell decomposition with continuous centers (Theorem \ref{thm_dec_cell}).
\item The set $\overline X\setminus X$ has empty interior, hence dimension strictly less than $m$ by item \ref{item_thm_dim1}.
\end{enumerate}
\end{proof}

\section{Taylor approximations and cell decompositions}\label{sec_Taylor}
We assume in all this section that $K$ is a valued field with residue characteristic zero and dense value group, such that $\Th(K)$ is $1$-hd-minimal. We prove the Jacobian property, together with the Taylor approximation results that are its higher order analogue. Then we will show results about functions in several  variables: cell decomposition, continuity almost everywhere, differentiation almost everywhere.

\subsection{Jacobian property and Taylor approximations}\label{ssec_Jac}
We show the Jacobian property (at order $1$), and more generally (at higher orders) the Taylor approximations.

\begin{dfn}\label{def_poly_taylor}
Let $f:X\subset K\to K$ be a function which is of class $\cC^r$ near a point $x_0\in K$ (interior to $X$) for some $r\in\bN$. The degree $r$ Taylor polynomial of $f$ at $x_0$ is
\[T^{<r+1}_{f,x_0}(x) = T^{\leq r}_{f, x_0}(x) \coloneqq \sum_{i=0}^r \frac{f^{(i)}(x_0)}{i!}(x-x_0)^i\,,\]
where $f^{(i)}$ is the $i$-th derivative of $f$.
\end{dfn}
\begin{rmk}
Strictly speaking, these Taylor polynomials are not of degree $r$ but rather of degree at most $r$.
\end{rmk}

We can state Taylor approximation theorem:
\begin{thm}[see {\cite[Theorem 3.2.2]{cluckers_hensel_2022}}]\label{thm_taylor}
Let $f:K\to K$ be an $\emptyset$-definable map, and let $r\in\bN$. There is an $\emptyset$-definable pyramid $P$ such that, on every ball $B$ which is $1$-close to $P$, the map $f$ has order $r+1$ derivatives, the valuation $|f^{(r+1)}|$ is constant on $B$ and moreover, for every $x,x_0\in B$:
\[|f(x)-T^{\leq r}_{f,x_0}(x)| \leq |f^{(r+1)}(x_0)\cdot (x-x_0)^{r+1}|\,.\] 
\end{thm}
\begin{proof}
We reason by induction on $r$, the case $r=0$ being given by Corollary \ref{cor_prop_jac_rv}. In other words, knowing that $|f-T^{\leq r-1}_{f,x_0}|\leq |f^{(r)}\cdot (x-x_0)^r|$, we want $|f-T^{\leq r}_{f,x_0}|\leq|f^{(r+1)}\cdot (x-x_0)^{r+1}|$.

Let $B_0$ be an open ball disjoint from $\acl_K(\RV)$, whose radius we denote by $\delta_0$. Let $x_0,x_1\in B_0$. By compactness and saturation, it suffices to show that
\[|f(x_1)-T^{\leq r}_{f,x_0}(x_1)|\leq|f^{(r+1)}\cdot (x_1-x_0)^{r+1}|\,.\]
To do so, it is enough to check that, for every $\mu<1$, we have
\[|f(x_1)-T^{\leq r}_{f,x_0}(x_1)|\leq\mu^{-1}\cdot |f^{(r+1)}\cdot (x_1-x_0)^{r+1}|\,.\] 
So take such a $\mu$; without loss, assume $|x_0-x_1|<\mu\cdot\delta_0$. Let also $P$ be an $\emptyset$-definable pyramid preparing $f^{(r)}$ in the sense of Corollary \ref{cor_prop_jac_rv}; we denote by $B_1$ the ball $1$-close to $P$ containing $B_0$ and by $\delta_1$ its radius. Let $\eps=\delta_0\cdot\delta_1^{-1}\leq 1$; up to enlarging the ball $B_0$ and the pyramid $P$, we might assume that there is $\eta<1$ such that $\eps\cdot\eta>\mu$.

The image $f^{(r)}(B_1)$ is a single point or an open ball of radius $|f^{(r+1)}|\cdot\delta_1$, definable with parameters from $\RV$; by $1$-hd-minimality, there exists $a\in\acl_K(\RV)$ such that $f^{(r)}(B_1)$ is a ball $1$-close to $a$ or is equal to $\{a\}$.

For every $\lambda\leq 1$, the set $f^{(r)}(B_<(x_0,\lambda\cdot\delta_1))$ is an open ball $\lambda$-close to $a$, or $\{a\}$ itself. Let $\lambda\leq 1$ be such that $\lambda\cdot\delta_0\cdot\eta>|x_1-x_0|$. By Lemma \ref{lem_acl_avance}, there is $b\in f^{(r)}(B_<(x_0,\lambda\cdot\delta_1))$ such that $\acl_K(\{b\}\cup\RV)\cap B_\leq(x_0,|x_1-x_0|)=\emptyset$. So let $g(x) = f(x) - \frac{b}{r!}x^r$, so that
\[|g^{(r)}(x_0)| = |f^{(r)}(x_0)-b| < |f^{(r+1)}(x_0)|\cdot \lambda\cdot\delta_1\,.\]
Then if we take $\lambda = \mu^{-1}\cdot \delta_1^{-1}\cdot |x_1-x_0|$, which satisfies the required inequalities $\lambda\leq 1, \lambda\cdot\delta_0\cdot\eta>|x_1-x_0|$, we have $|g^{(r)}(x_0)| < \mu^{-1}\cdot |f^{(r+1)}|\cdot |x_1-x_0|$. By induction, we apply Theorem \ref{thm_taylor} for $r-1$ to $g$, which gives
\[|g(x_1)-T^{\leq r-1}_{g,x_0}(x_1)|\leq |g^{(r)}(x_0)\cdot (x_1-x_0)^r|\,.\]
Since $f$ and $g$ differ by a polynomial of degree at most $r$, we have $f(x_1)-T^{\leq r}_{f,x_0}(x_1) = g(x_1)-T^{\leq r}_{g,x_0}(x_1)$. So
\[\begin{array}{rcl}
|f(x_1)-T^{\leq r}_{f,x_0}(x_1)| &=& |g(x_1) - T^{\leq r}_{g,x_0}(x_1)| \\
&=& |g(x_1) - T^{\leq r-1}_{g,x_0}(x_1) - \frac{g^{(r)}(x_0)}{r!}\cdot (x_1-x_0)^r| \\
&\leq& \max (|g(x_1) - T^{\leq r-1}_{g,x_0}(x_1)|, |\frac{g^{(r)}(x_0)}{r!}\cdot (x_1-x_0)^r|) \\
&=& |g^{(r)}(x_0)\cdot (x_1-x_0)^r| \\
&<& |f^{(r+1)}(x_0)\cdot (x_1-x_0)^{r+1}|\cdot\mu^{-1}\,,
\end{array}\]
proving the induction.
\end{proof}

\begin{cor}\label{cor_taylor1}
Let $f:K\to K$ be an $\emptyset$-definable map, and let $r\in\bN$. There is an $\emptyset$-definable pyramid $P$ such that, on every open ball $B$ which is $1$-close to $P$, the map $f$ has order $r$ derivatives, the valuation $|f^{(r)}|$ is constant and, for every $x,x_0\in B$,
\begin{equation}\label{eqn_cor_taylor1}|f(x)-T^{\leq r}_{f,x_0}(x)|\leq |f^{(r)}(x_0)\cdot (x-x_0)^{r+1}|\cdot \gamma^{-1}\,,\end{equation}
where $\gamma$ is the radius of $B$.
\end{cor}
\begin{proof}
Apply Theorem \ref{thm_taylor} to $f$ to get a pyramid $P_0$, as well as Corollary \ref{cor_prop_jac_rv} to the map $f^{(r)}$ to get another pyramid $P_1$, and finally Corollary \ref{cor_prepa_unif_0} to $\rv\circ f^{(r)}$, which provides us with one last pyramid $P_2$. By Lemma \ref{lem_constr_pyr} there is a pyramid $P$ enlarging $P_0,P_1$ and $P_2$. Now, for $B$ a ball $1$-close to $P$, with radius $\gamma$, and $x,x_0\in B$, we have $|f^{(r+1)}(x_0)|\cdot\gamma = \mathrm{rad}_{\mathrm{op}}(f^{(r)}(B))$ (using $P_1$) and $\mathrm{rad}_{\mathrm{op}}(f^{(r)}(B))\leq |f^{(r)}(x_0)|$.
\end{proof}

\begin{cor}\label{cor_taylor2}
Let $f:K\to K$ be an $\emptyset$-definable map, and let $r\in\bN$. There is an $\emptyset$-definable pyramid $P$ such that, on every open ball $B$ which is $1$-close to $P$, the map $f$ has order $r$ derivatives, the valuation $|f^{(r)}|$ is constant on $B$ and either 
\[|f(x)-T^{\leq r}_{f,x_0}(x)|<|f^{(r)}(x_0)\cdot(x-x_0)^r|\text{ for all } x,x_0\in B\,,\]
or $f(x)=T^{\leq r}_{f,x_0}(x)$ for every $x,x_0\in B$ (if $|f^{(r)}|=0$).
\end{cor}
\begin{proof}
This is a straightforward consequence of Corollary \ref{cor_taylor1}, using the inequality $|x-x_0|<\gamma$.
\end{proof}

We are also able to state the Jacobian property:
\begin{cor}\label{cor_jac}
Let $f:K\to K$ be an $\emptyset$-definable map. There exists an $\emptyset$-definable pyramid $P$ such that, for every $\lambda\in(\Gamma_K^\times)_{\leq 1}$, on every ball $B$ which is $\lambda$-close to $P$, for every two distinct points $x,x_0\in B$ we have:
\begin{enumerate}
\item the map $f$ has a derivative on $B$ and moreover $\rv_\lambda\circ f'$ is constant on $B$;
\item $\rv_\lambda\left(\frac{f(x)-f(x_0)}{x-x_0}\right) = \rv_\lambda(f')$;
\item for every open ball $B'\subset B$, the image $f(B')$ is an open ball or a single point.
\end{enumerate}
\end{cor}
\begin{proof}
Let $P_0$ be an $\emptyset$-definable pyramid given by Corollary \ref{cor_taylor1}, applied to $f$ and $r=1$. Then let $P_1$ be an $\emptyset$-definable pyramid enlarging $P_0$ with the additional property that it prepares the family $(\rv_\lambda\circ f')_{\lambda\in(\Gamma_K^\times)_{\leq 1}}$ uniformly in $\lambda$ (Proposition \ref{prop_prepa_unif}). Finally, let $P$ be an $\emptyset$-definable pyramid that enlarges $P_1$ and satisfies the assumptions of Corollary \ref{cor_prop_jac_rv}.

The first and third items are clear, so we prove the second one. Fix $\lambda\leq 1$, as well as $B$ an open ball which is $\lambda$-close to $P$. Let $x,x_0\in B$ be two points and $B'$ be the ball $1$-close to $P$ containing $B$, and denote by $\gamma$ the radius of $B'$, so that $|x-x_0|<\lambda\cdot\gamma$. Then
\[|f(x) - f(x_0) - f'(x_0)(x-x_0)|\leq |f'(x_0)\cdot (x-x_0)^2|\cdot\gamma^{-1} < \lambda\cdot |f'(x_0)\cdot (x-x_0)|\,,\]
hence
\[|\frac{f(x)-f(x_0)}{x-x_0}-f'(x_0)|<\lambda |f'|\,.\]
\end{proof}

\subsection{Cell decomposition}\label{ssec_dec_cell}
\begin{dfn}
Let $n,k\in\bN$ be two integers, $X\subset K^n$ an $\emptyset$-definable set and $\sigma:X\to \RV^k$ an $\emptyset$-definable map.

We say that $(X,\sigma)$ is an $\emptyset$-definable cell decomposition, parameterized by $\sigma$, if for every $\xi$ in the image of $\sigma$ there exists integers $j_1,\dots,j_n\in\{0,1\}$ together with maps $c_i^\xi:\pi_{<i}(\sigma^{-1}(\xi))\to K$ ($1\leq i\leq n$) and $\zeta\in\prod_{i=1}^n j_i\cdot\RV^\times$, where $0\cdot\RV^\times=\{0\}$ and $1\cdot\RV^\times = \RV^\times$, such that
\[\sigma^{-1}(\xi) = \{x\in K^n:\rv^{-1}(x_i-c_i^\xi(\pi_{<i}(x))) = \zeta_i, 1\leq i\leq n\}\,.\]
Moreover, we ask for the family $(c_i^\xi)_{\xi\in\RV^k}$ to be $\emptyset$-definable for every $1\leq i\leq n$. In fact, one should really consider the $(c_i)$'s as being part of the data that defines the cell decomposition, although it is usual to omit them to make notations simpler. Note that $\xi\mapsto\zeta$ is automatically $\emptyset$-definable.

For $\zeta\in\RV^n$, we write $\rtimes (c^\xi,\zeta) = \{x\in K:\rv(x_i-c_i^\xi(\pi_{<i}(x))) = \zeta_i, 1\leq i\leq n\}$. Such sets are called twisted boxes, and the fibres of $\sigma$ are called the twisted boxes of $\sigma$. The $n$-tuple $(j_1,\dots,j_n)$ is called the type of the twisted box, and its dimension is $j_1+\dots+j_n$. If we want, we may take a finite partition of $\RV^k$ according to the type of twisted boxes, whence a finite partition of $X$ and a cell decomposition of each component with twisted boxes of constant type. Sometimes we call such a decomposition a cell.
\end{dfn}
\begin{rmk}
The formula for $\dim X$ is an easy consequence of Theorem \ref{thm_dim}.
\end{rmk}

\begin{thm}\label{thm_dec_cell}
Let $n,k\geq 0$ be integers. We assume that $\Th(K)$ is $0$-hd-minimal. Let $X\subset K^n, Y\subset X\times \RV^k$ be $\emptyset$-definable sets. We see $Y$ as the function mapping a point $x\in X$ to the fibre $Y_x=\{\xi\in \RV^k:(x,\xi)\in Y\}\subset \RV^k$. Then there is an $\emptyset$-definable cell decomposition $(X,\sigma)$ of $X$ such that the function $Y$ is constant on every twisted box of $\sigma$.

Moreover, if $\Th(K)$ is $1$-hd-minimal, we may ask for the cell decomposition to have the following properties:
\begin{enumerate}
\item assume that finitely many $\emptyset$-definable maps $f_j:X\to K$ are given. Then each $f_j$ is continuous on every twisted box of $\sigma$;
\item if we let $(c_i)_{1\leq i\leq n}$ be the center of $\sigma$, then for every $\xi$ in the image of $\sigma$ all the maps $c_i:\pi_{<i}(\sigma_i^{-1}(\xi))\to K$ are continuous.
\end{enumerate}
\end{thm}
\begin{proof}
We show the result by induction, the case $n=0$ being empty. When $n=1$, let $P$ be an $\emptyset$-definable pyramid that $1$-prepares $X$ and $Y$. Let $\pi_P:K\to\RV^h$ be the map defined in Lemma \ref{lem_pyr_boules}, and let $c:K\to P$ mapping a point $x$ to the point of $P$ with minimal depth realising $\min_{p\in P} |x-p|$. The map $c$ descends to a map $c_1:\sigma(K)\to K$, and this gives our cell decomposition.

Now assume that $n>1$ and the result is known for $n-1$. For $a\in K^{n-1}$, we apply the case $n=1$ to the fibres $X_a=\{b\in K:(a,b)\in X\}, Y_a=\{(b,\xi)\in K\times \RV^k:(a,b,\xi)\in Y\}$. By compactness, we might assume the cell decompositions we obtain to be uniformly definable in $a$; let $(X_a,\sigma_a)_{a\in K^{n-1}}$ be these cell decompositions, with $\sigma_a:X_a\to \RV^h$. Then apply the induction hypothesis to a set $Y'$ that describes the fibres of $Y$ over $X_a$: for every $a\in K^{n-1}$ and $\xi\in\sigma_a(X_a)$, define $Y'_{\xi,a} = Y_{(a,b)}$, where $b\in K$ is any point in $\sigma_a^{-1}(\xi)$, which eventually gives an $\emptyset$-definable set $Y'\subset K^{n-1}\times \RV^h \times \RV^k$. Now, apply induction to $(\pi_{<n}(X),Y')$. We find a cell decomposition of $\pi_{<n}(X)$, which we denote by $(\pi_{<n}(X),\tau)$, and we let $\sigma(a,b) = (\tau(a),\sigma_a(b))$. Clearly this is a suitable cell decomposition.

We show the additional properties, again by induction. When $n=0$, everything is trivial. So for induction, we suppose the results to be true at rank $n-1$, then we deduce the second item, then Theorem \ref{thm_cont} and the first item at rank $n$.

To prove the second item at rank $n$, note that centers are maps defined on subsets of $K^{n-1}$; as a consequence, we may take any cell decomposition and then refine it to make the centers continuous using the induction.

Before establishing the first item, we show the following theorem:

\begin{thm}\label{thm_cont}
For any definable map $f:X\subset K^n\to K$, the set of $u\in K^n$ such that $f$ is continuous at $u$ is dense in $X$.
\end{thm}
To do so, we first prove two lemmas:
\begin{lem}\label{lem_cont}
Let $k,n$ be two natural numbers, and assume that $\Th(K)$ is $1$-hd-minimal. If $B\subset K^n$ is a product of balls such that all elements in $B$ have the same type in $\RV$ and if $f:B\to K$ is an $\emptyset$-definable map (more precisely, if $f$ is the restriction to $B$ of an $\emptyset$-definable map), then $f$ is Lipschitz on $B$.
\end{lem}
\begin{proof}
Let us write $B = \widehat B\times B'$, with $\widehat B\subset K^{n-1}$ and $B'\subset K$. By Proposition \ref{prop_jac_val_faible}, the maps $g_{\widehat a}:a'\in B'\mapsto f(\widehat a, a')$ are Lipschitz for $\widehat a\in \widehat B$; since all the points of $\widehat B$ have the same type over $\RV$, the Lipschitz constant is uniform. This holds for all the coordinates from $1$ to $n$, so we deduce that $f$ itself is Lipschitz. 
\end{proof}

\begin{lem}\label{lem_type_boule}
Assume that $K$ is $\aleph_0$-saturated. Let $k,n\geq 0$ be two natural numbers. Then if $X\subset K^n$ has nonempty interior it contains a ball $B$ whose elements all have the same type over $\RV$.
\end{lem}
\begin{proof}
We may assume that $X=\widehat B\times B'$, with $\widehat B\subset K^{n-1}$ and $B'\subset K$ balls; by induction, saturation and compactness, we may also assume that all the points in $\widehat B$ have the same type over $\RV$.

Let $Y\subset K^n$ be an $\RV$-definable set. For each $\widehat a\in\widehat B$, let $Y_{\widehat a}=\{a'\in K:(\widehat a, a')\in Y\}$ be the fibre. By compactness and $0$-hd-minimality, there exists $(P_{\widehat a})_{\widehat a\in K^{n-1}}$ an $\emptyset$-definable family of pyramids such that, for every $\widehat a\in K^{n-1}$, the pyramid $P_{\widehat a}$ $1$-prepares $Y_{\widehat a}$. Let $N_{\widehat a}$ be the height of $P_{\widehat a}$; since all the points in $\widehat B$ have the same type over $\RV$, $N=N_{\widehat a}$ does not depend on $\widehat a\in\widehat B$.

We show by induction on $N$ that, up to reducing $\widehat B$ and $B'$, we may assume that, if $\pi_{\widehat a}:K\to\RV^{N+1}$ from Lemma \ref{lem_pyr_boules}, then there exists $\zeta\in\RV^{N+1}$ such that, for every $\widehat a\in \widehat B, a'\in B'$, we have $\pi_{\widehat a}(a')=\zeta$.

When $N=0$, the family of pyramids actually corresponds to an $\emptyset$-definable map $f_0:K^{n-1}\to K$. By Lemma \ref{lem_cont}, the map $f_0$ is Lipschitz, so up to reducing $\widehat B$ and $B'$ we get the result. Now assume the result to be known for $N-1$, so suppose that we reduced $\widehat B, B'$ so that they satisfy the result for $(P^{(N-1)}_{\widehat a})_{\widehat a\in\widehat B}$. Take some $\widehat a_0\in\widehat B$; up to reducing $B'$ again, we may assume that $B'$ is disjoint from $P_{\widehat a_0}$. Let $\xi = \pi_{\widehat a_0}(B')\in\RV^{N+1}$. Also let $f_N(\widehat a_0)$ (resp. $f_{N-1}(\widehat a_0)$) be the point in $P^{(N)}_{\widehat a_0}$ (resp. in $P^{(N-1)}_{\widehat a_0}$) with minimal depth that realises the minimal distance to $B'$; let $\xi_N=\pi_{\widehat a_0}(f_N(\widehat a_0)), \xi_{N-1}=\pi_{\widehat a_0}(f_{N-1}(\widehat a_0))$. Finally, for $\widehat a\in\widehat B$, let $f_N(\widehat a)=\pi_{\widehat a}^{-1}(\xi_N)$ and $f_{N-1}(\widehat a)=\pi_{\widehat a}^{-1}(\xi_{N-1})$. By induction, $\rv(B'-f_{N-1}(\widehat a))$ is constant on $\widehat B$. In particular, this implies that $B'$ is contained in a ball $1$-close to $P^{(N-1)}_{\widehat a}$ for every $\widehat a\in \widehat B$, and that $f_{N-1}(\widehat a)$ is the point with minimal depth that realises the minimal distance to $B'$ in this pyramid. By Lemma \ref{lem_cont}, the map $f_{N-1}$ is $\lambda$-Lipschitz for a $\lambda$. Write $\gamma_{N-1} = |B'-f_{N-1}(\widehat a_0)|, \gamma_N = |B'-f_N(\widehat a_0)|$, as well as $B'_{N-1}$ the ball $1$-close to $f_{N-1}(\widehat a_0)$ containing $B'$. If $\gamma_N=\gamma_{N-1}$, then $f_N=f_{N-1}$ and this shows the induction; if not, $B'_{N-1}$ is an open ball with radius $\gamma_{N-1}$ containing $f_N(\widehat a_0)$. If $f_{N-1}(\widehat B)$ is contained in an open ball with radius $\gamma_N$, then $f_N(\widehat a)\in B'_{N-1}$ for every $\widehat a\in\widehat B$; up to reducing $\widehat B$, we just need to deal with this case. Up to reducing again $\widehat B$ and using that $f_N$ is Lipschitz, we now may assume that $\rv(b-f_N(\widehat a))$ is constant for every $b\in B', \widehat a\in\widehat B$. This proves the induction.

In particular, by preparation, there exists $Z\subset K^{n-1}\times\RV^{N+1}$ an $\emptyset$-definable set such that, for every $(\widehat a,a')\in K^{n-1}\times K$, we have
\[(\widehat a, a')\in Y \iff (\widehat a, \pi_{\widehat a}(a'))\in Z\,.\]
Since $Z$ is $\emptyset$-definable and all the points in $\widehat B$ have the same type over $\zeta$ for every $\zeta\in\RV^{N+1}$, the restriction of $Z$ to $\widehat B$ can be written as $\widehat B\times Z'$ for a set $Z'\subset\RV^{N+1}$. Then clearly $Y\cap (\widehat B\times B')\in\{\emptyset, \widehat B\times B'\}$. Moreover, this restriction of $B$ can be done simultaneously for every $\emptyset$-definable family of pyramids, by saturation, which gives exactly what we claimed.
\end{proof}

\begin{proof}[Proof of Theorem \ref{thm_cont}]
Suppose that we proved Theorem \ref{thm_dec_cell} with its second addendum up to dimension $n$ as well as Theorem \ref{thm_cont} at rank $n-1$. Let $U$ be the locus of continuity of $f$ in $X$; this is an open subset of $X$. By the previous lemmas, $X\setminus U$ has empty interior in $K^n$: indeed, if it were not the case then by Lemma \ref{lem_type_boule} there would exist a ball $B\subset X\setminus U$ whose points all have the same type over $\RV$; by Lemma \ref{lem_cont}, $f$ is continuous on $B$, which is a contradiction.

So up to replacing $X$ by $X\setminus U$, we may assume that $X$ has empty interior in $K^n$. Take a cell decomposition of $X$ with continuous centers, which is possible by induction. No cell has type $(1,\dots, 1)$, and as a consequence every cell projects bijectively to a subset of $K^{n-1}$ along certain coordinates; moreover, by continuity of the centers, these projections are homeomorphisms, as in \cite[Remark 5.2.3]{cluckers_hensel_2022}. The continuity locus of the pushforward of $f$ following all these projections is dense by induction, giving the conclusion. Note that this can easily be generalised to finitely many $\emptyset$-definable maps.
\end{proof}

Actually, the same argument give the first addendum of Theorem \ref{thm_dec_cell} at rank $n$. Indeed, assume we know this fact at rank $n-1$, then we find cell decompositions of each of the pushfowards of $f$ as above so that the pushfoward is continuous on every cell. Pulling back to $X$, we obtain a partition of $X$ indexed by $\RV$ such that the restriction of $f$ to each fibre is continuous. Now just take any cell decomposition refining this partition.
\end{proof}

\begin{cor}\label{cor_Ck}
Suppose that $\Th(K)$ is $1$-hd-minimal. Let $n,k\in\bN$ be two integers and let $X$ be a definable open subset of $K^n$. Let $f:X\to K$ be a definable map. Then there is a dense open subset $U\subset X$ on which $f$ is of class $\cC^k$.
\end{cor}
\begin{proof}
The case $k=0$ corresponds to theorem \ref{thm_cont} -- note that $X$ is open, so we are in the case in which the proof does not involve cell decompositions. By this same theorem and induction, we just need to see that there is a dense open subset $U\subset X$ such that $f$ has a derivative at every $x\in U$, and we might assume $f$ to be continuous. Using the same strategy as in the proof of theorem \ref{thm_cont}, and using once more Lemma \ref{lem_type_boule}, it suffices to show that, if $B\subset K^n$ is a ball (or rather a product of balls) whose points all have the same type over $\RV$, then $f_{|B}$ has a derivative.

We know that $f$ has partial derivatives with respect to every coordinate, by Theorem \ref{thm_der}, and that this is true at arbitrary orders. Moreover, each of these partial derivatives has constant valuation on $B$. Let $\lambda$ be such that, for every $1\leq i,j\leq n$, we have $|\partial_i\partial_j f|\leq\lambda$. Then, applying Theorem \ref{thm_taylor} for $r=1$ to the map $x\mapsto f(a_1,\dots,a_{i-1},x,a_{i+1},\dots,a_n)$ (where $a=(a_1,\dots,a_n)\in B$ is fixed), we find for every $x,y\in B$ that only differ in coordinate $i$:
\[|f(x)-f(y)-\partial_i f(x)\cdot (x-y)| \leq \lambda\cdot |x-y|^2\,.\]
Similarly, applying Theorem \ref{thm_taylor} to $\partial_i f$ for $r=0$:
\[|\partial_i f(x)-\partial_i f(y)| \leq \lambda\cdot |x-y|\,.\]
We show by induction on the number of coordinates that differ that, for every $x,y\in B$, we have
\[|f(x)-f(y)-\nabla f(x)\cdot (x-y)|\leq \lambda\cdot |x-y|^2\,,\]
where $\nabla f$ is the vector of partial derivatives of $f$. The case where $x$ and $y$ differ in at most one coordinate has already been dealt with. So assume that the case where $x$ and $y$ differ in at most $k$ coordinates has been dealt with, and let $x,y\in B$ differ in at most $k+1$ coordinates. Let $z$ be such that $x$ and $z$ differ in at most one coordinate, while $z$ and $y$ differ in at most $k$, with moreover $|x-z|,|z-y|\leq |x-y|$. Then:
\[\begin{array}{rl}
\delta \coloneqq &|f(x)-f(y)-\nabla f(x)\cdot (x-y)| \\
 \leq& \max(|f(x)-f(z)-\nabla f(x)\cdot (x-z)|,|f(z)-f(y)-\nabla f(x)\cdot (z-y)|) \\
\leq & \max(\lambda\cdot |x-z|^2,|f(z)-f(y)-\nabla f(z)\cdot (z-y)|,|\nabla f(x)-\nabla f(z)|\cdot |z-y|) \\
\leq & \max(\lambda\cdot |x-z|^2, \lambda\cdot |z-y|^2, \lambda\cdot |x-z|\cdot |z-y|) \\
\leq&\lambda\cdot |x-y|^2\,,
\end{array}\]
as we were asking for.
\end{proof}

\section{Further study of \texorpdfstring{$\ell$}{l}-hd-minimality}\label{sec_ell-hd}

\subsection{Geometric conditions of \texorpdfstring{$\ell$}{l}-hd-minimality}\label{ssec_cond_geo}
In the spirit of Vermeulen's work \cite{vermeulen_hensel_2024}, we try here to prove geometric conditions of $\ell$-hd-minimality for every $\ell\geq 1$.

\subsubsection{More general twisted boxes}
Let us introduce a few additional definitions about cell decompositions and balls. Let $\chi:K^n\to \RV^m$ be a cell decomposition, and let $F$ be a twisted box of $\chi$. If we let $c=(c_i)_{1\leq i\leq n}$ be the $n$-tuple of the centers of $F$, there exists $\xi\in\RV^n$ such that $F=\rtimes(c,\xi)=\{x\in K^n:\rv(x_i-c_i(\pi_{<i}(x))=\xi_i, 1\leq i\leq n\}$. Let $\lambda\in(\Gamma_K^\times)_{\leq 1}$. Then a $\lambda$-twisted box of $\chi$ contained in $F$ is a set of the form
\[\rtimes(c,\rho) = \{x\in K^n:\rv_\lambda(x_i-c_i(\pi_{<i}(x)))=\rho_i,1\leq i\leq n\}\,,\]
with $\rho\in\RV_\lambda^n$ lifting $\xi$.

Let $K$ be any valued field with dense value group.

\begin{dfn}[Balls]
A (general) ball is a subset $B\subset K$ such that:
\begin{enumerate}
\item $B$ is infinite;
\item $B\neq K$;
\item for every $x,y\in B$ and $z\in K$, if $|x-z|\leq |x-y|$, then $z\in B$.
\end{enumerate}
The radius of $B$ is the set $\rad B\coloneqq\{|x-y|:x,y\in B\}\subset\Gamma_K$. It is a cut of $\Gamma_K$.

Given two cuts $\lambda,\mu$ of $\Gamma_K$, we write $\lambda\leq\mu$ when $\lambda\subset\mu$, which is coherent with the natural interpretation.
\end{dfn}

\begin{dfn}[$I$-close ball]
Let $I$ be a proper nontrivial ideal of $\cO$. We let $\rv_I:K\to\RV_I=K/(1+I)$. Note that $I$ is a ball; moreover $\rad I=|I|\coloneqq\{|x|:x\in I\}$. A ball $I$-close to $0$ is a fibre of $\rv_I$, other than $\{0\}$. If $P$ is a pyramid, we say that two points $x,y\in K$ are in the same ball $I$-close to $P$ if $x=y\in P$ or if, for every $p\in P$, we have $x\neq p$ and $|\frac{x-y}{x-p}|\in |I|$.

Similarly, if $F=\rtimes(c,\xi)\subset K^n$ is a twisted box ($c$ being its center, and $\xi\in\RV^n$), an $I$-twisted box contained in $F$ is a set of the form
\[F'=\rtimes(c,\zeta)\coloneqq\{x\in K^n:\rv_I(x_i- c_i(\pi_{<i}(x)))=\zeta_i,1\leq i\leq n\}\,\]
for $\zeta\in\RV_I^n$ lifting $\xi$.

If $I=B_<(0,\lambda)$ for some $\lambda\in(\Gamma_K^\times)_{\leq 1}$, we just call these $\lambda$-twisted boxes.
\end{dfn}

\subsubsection{Statement}
\begin{dfn}\label{dfn_cond_geo}
Let $\cT$ be a theory of valued fields with residue characteristic zero and dense value group, and let $\ell\geq 1$ be a natural number. We say that $\cT$ satisfies \condTellD\, if the two following properties hold for every model $K\models\cT$ and every $A_0\subset K, \xi\in \RV^k$, by letting $A=A_0\cup\{\xi\}$\,:
\begin{enumerate}
\item[\condTell]\label{cond_geo_Tl} For any $A$-definable maps $f:K^\ell\to K, \psi:K^\ell\to \RV^{k'}$ (for some integer $k'$), there is an $A$-definable cell decomposition $\chi:K^\ell\to \RV^m$, for some $m\geq 0$, such that:
\begin{enumerate}
\item\label{item_dfn_cond_geo_1} $\psi$ is constant on the twisted boxes of $\chi$;
\item\label{item_dfn_cond_geo_2} for every twisted box $F$ of $\chi$, the image $f(F)$ is an open ball or a single point;
\item\label{item_dfn_cond_geo_3} for each $\lambda\in (\Gamma_K^\times)_{\leq 1}$ and every $\lambda$-twisted box $G$ of $\chi$ contained in a twisted box $F$ of $\chi$, the image $f(G)$ is either a single point (if $F$ is) or an open ball with radius $\lambda\cdot\mathrm{rad}_{\mathrm{op}}(f(F))$.
\end{enumerate}
If conditions (b) and (c) are satisfied, we say that $f$ has \condTell\, relative to $\chi$.
\item[\condD]\label{cond_geo_D} For every $A$-definable map $f:K\to K$, there is an $A$-definable pyramid $Q$ whose support contains the set of $y\in K$ such that $f^{-1}(y)$ contains a ball.
\end{enumerate}

Moreover, we say that $\cT$ has \condTtellD\, if, in condition \condTell, we may take $\chi$ satisfying the following condition:
\begin{enumerate}
\item[\condTtell]
\begin{enumerate}
\setcounter{enumii}{2}
\item\label{item_dfn_cond_geo_3_bis} for every proper nontrivial ideal $I\subset(\Gamma_K^\times)_{\leq 1}$ and every $I$-twisted box $G$ of $\chi$ contained in a twisted box $F$ of $\chi$, the image $f(G)$ is either a single point (if $f(F)$ is) or a ball with radius $\mathrm{rad}_{\mathrm{op}}(f(F))\cdot |I|$. 
\end{enumerate}
\end{enumerate}
\end{dfn}
\begin{rmk}
In \cite{vermeulen_hensel_2024}, only condition \condTell\, was present, and the author claims it to be equivalent to \condTtell. However, while this is clear when $I$ is $\Gamma_K$-open \cite[Definition 4.2.1]{cluckers_hensel_2022}, it is false when $I$ is a closed ball. We give below a counterexample, which has been indicated to us by Vermeulen. Nevertheless, the way cell decompositions with property \condTell\, are constructed in \cite[Lemma 2.5.1]{vermeulen_hensel_2024} actually gives property \condTtell, which was suggested to us by Vermeulen. We explain this in Lemma \ref{lem_cond_geo_direct}.

Note that, in \condTtell, we do not impose any definability condition on the ideal $I$. However, since the case of $\Gamma_K$-open ideals follows from that of open ball ideals, it is enough to require that the condition is satisfied just for open and closed ball ideals, and this is clearly a definable condition. This shows that \condTtell\, is a definable condition.
\end{rmk}
\begin{example}
Here we give a counterexample, proposed by Floris Vermeulen, showing that \condTell $\not\implies$ \condTtell.

Let $\ell=2$, and take $X=\mathfrak m^2$, as well as $\lambda<1$. Let $B=B_\leq(0,\lambda)^2, B'=B_<(0,\lambda)\times B_\leq(0,\lambda)$. Take some $u\in K$ with valuation $\lambda$, and let
\[\begin{array}{rrcl}
f:&X&\to&  K\\
&(x,y)&\mapsto&\begin{cases}
x &\text{ if }(x,y)\notin B' \\
x+u&\text{ else.}
\end{cases}
\end{array}\]

One easily checks that $f$ has property \condTdeux\, on $X$ (seen as a twisted box with center $(1,1)$). On the other hand, $f(B)$ is the ring centered at $0$ and with radius $\lambda$, and in particular this is not a ball.
\end{example}

Now we show the following geometric criterion:

\begin{thm}\label{thm_cond_geo}
Let $\cT$ be a theory of valued fields with residue characteristic zero and dense value group, and let $\ell\geq 1$ be a natural number. The following conditions are equivalent:
\begin{enumerate}
\item $\cT$ is $\ell$-hd-minimal;
\item $\cT$ satisfies \condTellD;
\item $\cT$ satisfies \condTtellD.
\end{enumerate}
\end{thm}
\begin{rmk}
Of course \condTtellD\, implies \condTellD.
\end{rmk}

\subsubsection{Direct sense}
First we show $(1)\implies (3)$ in Theorem \ref{thm_cond_geo}. The following lemma, taken from \cite[Lemma 2.4.1]{vermeulen_hensel_2024}, and which already appears implicitly in \cite{cluckers_hensel_2022}, will be quite useful:

\begin{lem}\label{lem_cond_geo_fam}
Let $Q$ be an arbitrary $\emptyset$-definable set, possibly imaginary, and $(P_q)_{q\in Q}$ an $\emptyset$-definable family of pyramids of uniformly bounded height. Then there is an $\emptyset$-definable family of sets $Y_\eta\subset Q$, parameterized by $\eta\in\RV^k$ for some integer $k$, as well as an $\emptyset$-definable family of functions $g_\eta:Y_\eta\to K$ such that
\[\bigcup_{q\in Q}\{q\}\times P_q = \bigcup_{\eta\in\RV^k}\{(y,g_\eta(y)):y\in Y_\eta\}\,.\]
\end{lem}
\begin{proof}
Let $k$ be a bound on the height of the pyramids $P_q,q\in Q$, and let for every $q\in Q$ $\iota_q:P_q\to\RV^k$ be the injection introduced in Lemma \ref{lem_pyr_boules}. The family $(\iota_q)_{q\in Q}$ is $\emptyset$-definable. For $\eta\in\RV^k$, let $Y_\eta=\{q\in Q:\eta\in\iota_q(P_q\}$, and let $g_\eta(q)$ be the point $x$ in $P_q$ such that $\iota_q(x)=\eta$. Clearly this is as desired.
\end{proof}

\begin{lem}\label{lem_cond_geo_direct}
Assume that $\cT$ is $\ell$-hd-minimal. Let $K\models\cT$, and let $(f_\theta)_{\theta\in \RV^s}$ be an $\emptyset$-definable family of maps $K^\ell\to K$. Then there exists an $\emptyset$-definable cell decomposition $\chi:K^\ell\to \RV^m$ such that, for every $\theta\in \RV^s$, the map $f_\theta$ has \condTtell\, relative to $\chi$.

In particular, $\cT$ satisfies \condTtellD.
\end{lem}
\begin{proof}
The proof is long and technical, but very close from that of \cite[Lemma 2.5.1]{vermeulen_hensel_2024} -- the only difference being the fact that finite sets are replaced by pyramids, and that we prove \condTtell\, instead of \condTell. We reason by induction on $\ell$. In case $\ell=1$, for every $\theta\in \RV^s$, Proposition \ref{prop_jac_val_faible} gives a $\theta$-definable pyramid $P_\theta$ such that $f_\theta$ has property \condTtell\, on balls $1$-close to $P_\theta$ -- the statement of the proposition only gives it for $I$ an open ball ideal, but the same arguments actually work for arbitrary balls. By compactness and $0$-hd-minimality, we may assume that $P_\theta=P$ is $\emptyset$-definable and independent of $\theta$. Then the cell decomposition induced by taking balls $1$-close to $P$ is as desired.

So now let us assume that $\ell>1$. For $\theta\in \RV^s$ and $x\in K$, let $f_{\theta,x}:y\in K^{\ell-1}\mapsto f(x,y)\in K$. By induction and compactness, there exists $(\omega_x)_{x\in K}$ an $\emptyset$-definable family of cell decompositions $K^{\ell-1}\to \RV^m$ such that for every $x\in K$ and all $\theta\in \RV^s$ the map $f_{\theta, x}$ has \condTtellm\, relative to $\omega_x$. For $x\in K, \eta\in \RV^m$, let $c_{x,\eta}$ be the center of the box $\omega_x^{-1}(\eta)$. The family $(c_{x,\eta})_{x\in K, \eta\in \RV^m}$ is $\emptyset$-definable. By $0$-hd-minimality, there exists an $\emptyset$-definable family of pyramids $(P_x)_{x\in K}$ such that, for every $x\in K, \theta\in \RV^s, \eta\in \RV^m$, $P_x$ $1$-prepares the set $f_{\theta,x}(\omega_x^{-1}(\eta))\subset K$. Then use Lemma \ref{lem_cond_geo_fam} to replace this family of pyramids by a family of functions; more precisely, this lemma gives an $\emptyset$-definable family $(g_\xi:Y_\xi\to K)_{\xi\in\RV^k}$ with $Y_\xi\subset K$ and
\[\bigcup_{x\in K}\{x\}\times P_x = \bigcup_{\xi\in\RV^k}\{(y,g_\xi(y)):y\in Y_\xi\}\,.\]

Now, we use $\ell$-hd-minimality to find $Q$ an $\emptyset$-definable pyramid such that:
\begin{enumerate}
\item $Q$ $1$-prepares all the $Y_\eta, \eta\in\RV^k$;
\item the maps $g_\eta, \eta\in\RV^k$, satisfy the Jacobian property (Corollary \ref{cor_jac}) on balls $1$-close to $Q$;
\item $Q$ $1$-prepares the $\emptyset$-definable set
\[G_2=\{(x,\eta,\zeta)\in K\times \RV^m\times \RV^{\ell-1}: \omega_x^{-1}(\eta) = \rtimes (c_{x,\eta},\zeta)\}\,;\]
\item $Q$ $1$-prepares the $\emptyset$-definable set
\[G_3 \subset K\times \RV^s\times \RV^m\times \RV^{\ell-1}\times \RV^k\]
consisting of the $(x,\theta,\eta,\zeta,\xi)$ such that $x\in Y_\xi, \omega_x^{-1}(\eta) = \rtimes (c_{x,\eta},\zeta)$ and $f_{\theta,x}(\omega_x^{-1}(\eta))$ is $1$-prepared by $g_\xi(x)$;
\item $Q$ prepares uniformly in $\lambda$ the $\emptyset$-definable set
\[G_4 \subset K\times \RV^s \times \RV^m \times \RV^k \times \RV^{\ell-1}_\bullet \times \RV_\bullet\]
consisting for every $\lambda\in(\Gamma_K^\times)_{\leq 1}$ of the $(x,\theta,\eta,\xi,\alpha,\beta)$ with $\alpha\in \RV^{\ell-1}_\lambda,\beta\in\RV_\lambda$ such that $x\in Y_\xi$ and
\[g_\xi(x) + \rv_\lambda^{-1}(\beta) \subset f_{\theta,x}(\rtimes (c_{x,\eta},\alpha))\,.\]
This last condition is the only one which uses $\ell$-hd-minimality, the other ones only require $0$-hd-minimality or $1$-hd-minimality. It will play a key role in the remaining of the proof.
\end{enumerate}

Let $\pi_Q:K\to\RV^{k'}$ be the $\emptyset$-definable cell decomposition of Lemma \ref{lem_pyr_boules}, whose fibres are single points in $Q$ and balls $1$-close to $Q$. Then let
\[\begin{array}{rrcl}
\chi:& K\times K^{\ell-1} &\to &\RV^{k'}\times \RV^m \\
&(x,y) &\mapsto & (\pi_Q(x),\omega_x(y))\,. 
\end{array}\]
We claim that this is the desired cell decomposition.

Let $F$ be a twisted box of this decomposition, and let $\theta\in \RV^s$. The projection on the first coordinate $\pi_1(F)$ is a point of $Q$ or an open ball $B$ contained in a ball $1$-close to $Q$. If it is a point $x$ in $Q$, then the restriction of $f_\theta$ to $F$ is the restriction of $f_{\theta,x}$ to a fibre of $\omega_x$, so it satisfies the required conditions.

So now we assume that $\pi_1(F)=B$ is an open ball. The twisted box $F$ is equal to
\[F= \bigcup_{x\in B}\{x\}\times\omega_x^{-1}(\eta)\]
for some $\eta\in \RV^m$. By preparation of $G_2$, there is $\zeta\in \RV^{\ell-1}$ such that $\omega_x^{-1}(\eta) = \rtimes (c_{x,\eta},\zeta)$ for every $x\in B$. Moreover, by preparation of $G_3$, there exists $\xi\in\RV^k$ such that, for every $x\in B$, the image $f_{\theta,x}(\rtimes(c_{x,\eta},\zeta))$ is $1$-prepared by $g_\xi(x)$. Finally, by preparation of $G_4$ with $\lambda=1$, the set of the $\beta\in\RV$ such that $g_\eta(x)+\rv^{-1}(\beta) \subset f_{\theta,x}(\rtimes (c_{x,\eta},\zeta))$ does not depend on $x\in B$, we denote it by $V$. Then
\[\begin{array}{rcl}
f_\theta(F) &=& \bigcup_{x\in B} f_{\theta,x}(\omega_x^{-1}(\eta)) \\
&=& \bigcup_{x\in B} f_{\theta,x}(\rtimes (c_{x,\eta},\zeta)) \\
&=& \bigcup_{x\in B}\bigcup_{\beta\in V} g_\xi(x) + \rv^{-1}(\beta) \\
&=& g_\xi(B) + \rv^{-1}(V)\,.
\end{array}\]
The set $g_\xi(B)$ is an open ball or a single point by choice of $Q$, whereas \[\bigcup_{\beta\in V}\rv^{-1}(\beta)=\rtimes (c_{x,\eta},\zeta) - g_\xi(x)\] is also an open ball or a single point. So their sum $f_\theta(F)$ is an open ball or a single point as well.

Finally, let $I\subset\cO$ be a proper nontrivial ideal, and let $F'\subset F$ be an $I$-twisted box. In that case, we may reason in the same way as above: the image $\pi_1(F')$ is either a single point (if $\pi_1(F)$ is), in which case we already explained that we had the desired properties, or a ball $B'\subset B$ such that $\rad B'=\mathrm{rad}_{\mathrm{op}}(B)\cdot |I|$; in particular $B'$ is contained in a ball $I$-close to $Q$. Let $\lambda\in |I|$. Then there is, by applying the same arguments as for $F$, a point $\xi\in\RV^k$ and a set $V'\subset\RV_\lambda$ such that, for every $x\in \pi_1(F')$, we have $f_{\theta,x}(F'_x) = g_\xi(x)+\rv_\lambda^{-1}(V')$, where $F'_x=\{y\in K^{\ell-1}:(x,y)\in F'\}$, so
\[f_\theta(F') = g_\xi(B') + \rv_\lambda^{-1}(V')\,.\]
Indeed, for fixed $x$, the existence of $V'$ comes from the fact that $F'_x$ is a union of $\lambda$-twisted boxes of $\omega_x$, while the fact that $V'$ does not depend on $x$ follows from preparation of $G_4$.

By the Jacobian property for $g_\xi$, the image $g_\xi(B')$ is a single point (if $g_\xi(B)$ is) or an ball with radius $\mathrm{rad}_{\mathrm{op}}(g_\eta(B))\cdot |I|$. To deal with the second term, take $x\in B'$. The set $\rv_\lambda^{-1}(V')$ is a translate (by $g_\xi(x)$ of $f_{\theta,x}(F'_x)$, and $F'_x$ is an $I$-twisted box of $\omega_x$. By property $(\widetilde T(\ell-1))$ for $f_{\theta,x}$ relative to $\omega_x$, the set $\rv_\lambda^{-1}(V')$ is a ball of radius $|I|$ times that of $\rv^{-1}(V)$. By taking the sum of the two balls, we get condition \condTtell.
\end{proof}

\subsubsection{Converse sense}
Now we prove that $(2)\implies (1)$ in Theorem \ref{thm_cond_geo}. We assume that $\cT$ satisfies \condTellD.

\begin{lem}[see {\cite[Lemma 2.9.4]{cluckers_hensel_2022}}]\label{lem_cond_geo1_RV}
Let $K\models\cT, A\subset K\cup\RV$ be some set of parameters and $k\geq 1$ a natural number.
\begin{enumerate}
\item\label{item1_lem_cond_geo1_RV} Let $f:\RV^k\to K$ be an $A$-definable map. Then its image is contained in the support of an $A$-definable pyramid.
\item\label{item2_lem_cond_geo1_RV} Let $(P_\xi)_{\xi\in\RV^k}$ be an $A$-dfinable family of pyramids. Then $\bigcup_{\xi\in\RV^k}P_\xi$ is contained in the support of an $A$-definable pyramid. 
\end{enumerate}
\end{lem}
\begin{proof}
We start with $k=1$. For item \ref{item1_lem_cond_geo1_RV}, the composition $f\circ\rv:K\to K$ is $A$-definable and locally constant everywhere except at $0$, so by condition \condD its image must be contained in the support of an $A$-definable pyramid. For item \ref{item2_lem_cond_geo1_RV}, let $N$ be a uniform bound for the height of the pyramids $P^\xi$. We reason by induction on $N$. When $N=0$, each of the pyramids $P_\xi$ has only one point in its support, that it is apex, so the datum of $(P_\xi)$ is equivalent to that of an $A$-definable map $f:\RV\to K$, which has already been dealt with. Let us assume that we have solved the case of pyramids of height strictly less than $N$, and let $Q$ be an $A$-definable pyramid which contains the set $\bigcup_{\xi\in\RV}P_\xi^{(N-1)}$ in its support. Let $\pi_Q:K\to\RV^n$ be the $A$-definable map from Lemma \ref{lem_pyr_boules}. For $\zeta\in\pi_Q(K)$, if $\pi_Q^{-1}(\zeta)$ is a ball, then each intersection $P_\xi\cap\pi_Q^{-1}(\zeta), \xi\in\RV$, is empty of reduced to a single point. So from item \ref{item1_lem_cond_geo1_RV} we get that $\pi_Q^{-1}(\zeta)\cap\bigcup_{\xi\in\RV}P_\xi$ is contained in the support of an $A\cup\zeta$-definable pyramid $R_\zeta$. Then Lemma \ref{lem_constr_pyr} provides us with the desired $A$-definable pyramid, by gluing the pyramids $R_\zeta$ to $Q$.

Then we prove item \ref{item2_lem_cond_geo1_RV} by induction on $k$: if $k>1$, then for every $\xi\in\RV$ there is by induction an $A\cup\{\xi\}$-definable pyramid $Q_\xi$ whose support contains $\bigcup_{\zeta\in\RV^{k-1}}P_{(\xi,\zeta)}$. Apply case $k=1$ to the family $(Q_\xi)_{\xi\in\RV}$, which we can assume to be $A$-definable by compactness. Finally, item \ref{item1_lem_cond_geo1_RV} corresponds to the case of pyramids of height $0$.
\end{proof}

\begin{lem}\label{lem_cond_geo1_0}
For every $A\cup\RV$-definable pyramid $P$, with $A\subset K$, there exists an $A$-definable pyramid $Q$ enlarging $P$.

In particular, $\Th(K)$ is $0$-hd-minimal.
\end{lem}
\begin{proof}
Let us start with the first part of the lemma. To do so, we see $P$ as being part of an $A$-definable family $(P_\xi)_{\xi\in\RV^k}$ of pyramids. Then apply Lemma \ref{lem_cond_geo1_RV}.

Let $X\subset K$ be an $A\cup\RV$-definable set, and let $Y=X\times K^{\ell-1}$. Let $\chi$ be a cell decomposition of $K^\ell$ relative to which the characteristic function of $Y$ has property \condTell. The restriction of $Y$ to $K\times\{(0,\dots,0)\}$ gives a cell decomposition of $K$ adapted to $X$, which we denote by $\psi$. The family of centers of $\psi$ is an $A\cup\RV$-definable subset of $K$ indexed by $\RV$, so by Lemma \ref{lem_cond_geo1_RV}, there exists $P$ an $A\cup\RV$-definable pyramid containing this family. So $P$ $1$-prepares $X$. Using the first part of the lemma, we are actually able to take $P$ to be $A$-definable, thus proving $0$-hd-minimality.
\end{proof}

\begin{lem}\label{lem_cond_geo_rec}
Assume that $\cT$ satisfies \condTellD. Then $\cT$ is $\ell$-hd-minimal.
\end{lem}
\begin{proof}
We show the lemma by induction on $\ell$. We already know that $\cT$ is $0$-hd-minimal, by Lemma \ref{lem_cond_geo1_0}.

Let $K\models\cT, A\subset K, \lambda\in(\Gamma_K^\times)_{\leq 1}, \xi_1,\dots,\xi_\ell\in\RV_\lambda$, write $A'=\{\xi_1,\dots,\xi_\ell\}$ and let $X\subset K$ be an $(A\cup\RV\cup A')$-definable set. We want to find an $A$-definable pyramid $P$ which $\lambda$-prepares $X$. We see $X$ as a member of an $(A\cup\RV)$-definable family $(X_y)_{y\in K^\ell}$ of subsets of $K$, with $X_y=X$ for every $y\in Y\coloneqq\rv_\lambda^{-1}(\xi_1,\dots,\xi_\ell)$. For each $y\in K^\ell$, let $P_y$ be an $(A\cup\RV\cup\{y\})$-definable pyramid which $1$-prepares $X_y$. By compactness, we may assume that the family $(P_y)_{y\in K^\ell}$ itself is $(A\cup\RV)$-definable.

Let $(g_\eta:Y_\eta\to K)_{\eta\in\RV^k}$ be the $(A\cup\RV)$-definable family given by Lemma \ref{lem_cond_geo_fam}, and fixe $\eta\in\RV^k$. Let $Z_\eta\subset Y_\eta$ be the set of $y$ such that $g_\eta(y)\in X_y$. By property \condTell, there is a cell decomposition $\chi_\eta:K^\ell\to \RV^m$ of $K^\ell$ with the property that $Z_\eta$ is a union of twisted boxes of $\chi_\eta$, that $\rv:K^\ell\to\RV^\ell$ is constant on twisted boxes of $\chi_\eta$ and that $g_\eta$ has property \condTell\, relative to $\chi_\eta$. Let $Q_\eta$ be a pyramid that $1$-prepares $g_\eta(\chi_\eta^{-1}(\zeta))$ for every $\zeta\in \RV^m$. By compactness, we may assume that the family $(Q_\eta)_{\eta\in\RV^k}$ is $(A\cup\RV)$-definable. By $0$-hd-minimality, there is an $A$-definable pyramid $Q$ which enlarges each of the $Q_\eta,\eta\in\RV^k$. Then $Q$ $1$-prepares $g_\eta(\chi_\eta^{-1}(\zeta))$ for every $\eta\in\RV^k, \zeta\in \RV^m$.

Let us show that $Q$ $\lambda$-prepares $X$. So let $x\in X, x'\notin X$ be two points in $K$, and we show that there is $q\in Q$ such that $|x-x'|\geq\lambda\cdot |x-q|$. Let $B_1=B_\leq(x, |x-x'|)$, which is a closed ball containing both $x$ and $x'$, and fix a point $y_0\in Y$. The pyramid $P_{y_0}$ $1$-prepares $X=X_{y_0}$, so there exists $p\in P_{y_0}$ such that $|x-x'|\geq |x-p|$, in particular $p\in B_1$. Let $\eta\in\RV^k$ be such that $y_0\in Y_\eta$ and $p=g_\eta(y_0)$. Let $F$ be the twisted box of $\chi_\eta$ containing $y_0$, and let $F'\subset F$ be the $\lambda$-twisted box of $\chi_\eta$ containing $y_0$. Let $Y'=Y\cap F$. Note that $\rv$ is constant on $F$ by our assumptions, so is constant on $F'$, hence $F'\subset Y$. Now let us focus on the image $g_\eta(F')$; we know that it is either a single point or an open ball. If it is a single point, then $g_\eta(F')=\{g_\eta(y_0)\}=\{p\}$, and also $g_\eta(F)=g_\eta(F')$. We know that $Q$ $1$-prepares $g_\eta(F)$, so $p\in Q$ and this gives the result.

Now we assume that $g_\eta(F')$ is an open ball. Since $p\in B_1\cap g_\eta(F')$, this intersection is nonempty, so we have $B_1\subset g_\eta(F')$ or $g_\eta(F')\subset B_1$. Suppose by contradiction that $B_1\subset g_\eta(F')$, and let $y_1,y_2\in F'$ be such that $g_\eta(y_1)=x, g_\eta(y_2)=x'$. We saw that $y_1,y_2\in Y$; moreover, $x\in X$ so $y_1\in Z_\eta$, and $x'\notin X$ so $y_2\notin Z_\eta$. But this is a contradiction, since the twisted boxes of $\chi_\eta$ partition $Z_\eta$. So $g_\eta(F')\subsetneq B_1$. By property \condTell, we know that $g_\eta(F)\subsetneq B_\leq(x, \lambda^{-1}\cdot |x-x'|)$, which implies that $\mathrm{rad}_{\mathrm{op}}(g_\eta(F))\leq \lambda^{-1}\cdot |x-x'|$. The open ball $g_\eta(F)$ is $1$-prepared by $Q$, so there exists $q\in Q$ such that $|q-p|\leq \lambda^{-1}\cdot |x-x'|$, whence the result.
\end{proof}

\subsection{Uniform preparation and cell decomposition}\label{ssec_ell_dec_cell}
We give strengthened versions of preparation and cell decomposition results under $\ell$-hd-minimality.

\begin{prop}\label{prop_ell_prepa_unif}
Let $L,\ell\geq 0$ be two integers, and assume that $\Th(K)$ is $(L+\ell)$-hd-minimal. Let $W\subset K^{L+1}\times\RV^k\times\RV_\bullet^\ell$ be an $\emptyset$-definable set, then there exists $\chi:K^{L+1}\to\RV^m$ an $\emptyset$-definable cell decomposition such that for every $\lambda\in(\Gamma_K^\times)_{\leq 1}$ the fibre $W_{x,\lambda}\coloneqq \{(\xi,\zeta)\in\RV^k\times\RV_\lambda^\ell:(x,\xi,\zeta)\in W\}$ is constant on $\lambda$-twisted boxes of $\chi$. In other words, for every $\lambda$-twisted box $F$ of $\chi$, for every $x,x'\in F$, we have $W_{x,\lambda}=W_{x',\lambda}$.

In that case, we say that $\chi$ uniformly prepares $W$.
\end{prop}
\begin{proof}
We prove the result by induction on $L$, with arguments taken from \cite{vermeulen_hensel_2024}, Proposition 4.1.1, and Theorem \ref{thm_dec_cell}. Case $L=0$ follows from Theorem \ref{thm_dec_cell}, combined with Proposition \ref{prop_prepa_unif}. So let us assume that $L>0$ and that we have proved case $L-1$. We see $W$ as a family $(W_y)_{y\in K^L}$, with $W_y\subset K\times\RV^k\times\RV_\bullet^\ell$. By case $L=0$ and compactness, there is an $\emptyset$-definable family $(\chi_y)_{y\in K}$ of cell decompositions such that $\chi_y:K\to\RV^m$ uniformly prepares $W_y$. Then, for $\lambda\in(\Gamma_K^\times)_{\leq 1}$, define
\[V_\lambda=\{(y,\psi,\eta)\in K^L\times (\RV^k\times\RV_\lambda^\ell)\times(\RV^m\times\RV_\lambda):\chi_{y,\lambda}^{-1}(\eta)\subset W_{y,\psi}\}\,,\]
where $W_{y,\psi} = \{x\in K:(x,y,\psi)\in W\}$, and we wrote $\chi_{y,\lambda}:K\to\RV^m\times\RV_\lambda$ the map parameterizing $\lambda$-twisted boxes of $\chi_y$. The set $V=\bigcup_{\lambda\in(\Gamma_K^\times)_{\leq 1}}V_\lambda \subset K^L\times\RV^{k+m}\times\RV_\bullet^{\ell+1}$ is $\emptyset$-definable, so by induction there is $\omega:K^L\to\RV^r$ an $\emptyset$-definable cell decomposition that uniformly prepares $V$. Let us show that $\sigma:(y,x)\in K^{L+1}\mapsto (\omega(y),\chi_y(x))$ has the required properties. It is a cell decomposition, and if we let $\omega_\lambda:K^L\to\RV^r\times\RV_\lambda^L$ be the map parameterizing the $\lambda$-twisted boxes of $\omega$, then we have $\sigma_\lambda(y,x)=(\omega_\lambda(y),\chi_{y,\lambda}(x))$. We conclude as in \cite[Proposition 4.1.1]{vermeulen_hensel_2024}.
\end{proof}

\begin{prop}\label{prop_dec_cell_raff_lambda}
Suppose that $\Th(K)$ is $\ell$-hd-minimal. Let $(f_\theta)_{\theta\in\RV^k}$ be an $\emptyset$-definable family of maps $K^\ell\to K$. Then there is an $\emptyset$-definable cell decomposition $\chi$ such that $\rv_\lambda(f_\theta)$ is constant on the $\lambda$-twisted boxes of $\chi$, for every $\theta\in\RV^k$ and $\lambda\in(\Gamma_K^\times)_{\leq 1}$.

In particular, if $\chi_1,\chi_2:K^\ell\to \RV^k$ are two $\emptyset$-definable cell decompositions, then there exists $\chi:K^\ell\to\RV^m$ an $\emptyset$-definable cell decomposition such that, for every $\lambda\in(\Gamma_K^\times)_{\leq 1}$, the $\lambda$-twisted boxes of $\chi_1,\chi_2$ are unions of $\lambda$-twisted boxes of $\chi$. In that case, we say that $\chi$ \emph{strongly refines} $\chi_1$ and $\chi_2$.
\end{prop}
\begin{proof}
Let $g_\theta:K^\ell\to\{0,1\}$ be the characteristic function of $f_\theta^{-1}(0)$, for $\theta\in\RV^k$. By Lemma \ref{lem_cond_geo_direct}, there is $\chi:K^\ell\to\RV^m$ an $\emptyset$-definable cell decomposition such that, for every $\theta\in\RV^k$, the functions $g_\theta$ and $f_\theta$ have property \condTell\, relative to $\chi$. The fact that $g_\theta$ has property \condTell\, relative to $\chi$ just means that $\chi$ prepares $f_\theta^{-1}(0)$. As a consequence, if $F$ is a twisted box of $\chi$, then $f_\theta(F)=\{0\}$ or $0\notin f_\theta(F)$. So $\rv(f_\theta)$ is constant on $F$. Then property \condTell\, implies that $\rv_\lambda(f_\theta)$ is constant on $\lambda$-twisted boxes of $\chi$, for every $\theta\in\RV^k$ and $\lambda\in(\Gamma_K^\times)_{\leq 1}$.

For the second part of the lemma, just apply the first part to the family consisting of characteristic functions of the fibres of $\chi_j$ and maps $x\in K^\ell\mapsto x_i-c^{(j)}_{\chi_j(x),i}(\pi_{<i}(x))$, where $(c^{(j)}_{\eta,i})_{1\leq i\leq\ell}$ is the family of centers of $\chi_j$, for $j=1,2$.
\end{proof}
\begin{rmk}
More generally, if $(\chi_\theta)_{\theta\in\RV^k}$ is an $\emptyset$-definable family of cell decompositions of $K^n$, there exists an $\emptyset$-definable cell decomposition which strongly refines $\chi_\theta$ for every $\theta\in\RV^k$. This is shown by the same arguments.
\end{rmk}

\subsection{Jacobian property in many variables}\label{ssec_sup-jac}
We prove here the supremum-Jacobian property, see \cite[Definitions 5.4.2 and 5.4.5]{cluckers_hensel_2022}, as well as the stronger version due to Vermeulen, see \cite[Definitions 4.3.1 and 4.3.2]{vermeulen_hensel_2024}. Let us recall these definitions:

\begin{dfn}
For $\gamma,\delta\in\Gamma_K$, we write $\gamma\infz\delta$ if $\gamma<\delta$ or $\gamma=\delta=0$.

For $\lambda\in(\Gamma_K^\times)_{\leq 1}$ and $n\in\bN$, denote by $\sim_\lambda$ the equivalence relation on $K^n$ given by
\[x\sim_\lambda y \iff |x-y| \infz \lambda\cdot |x|\,,\]
and let $\rv_\lambda^{(n)}:K^n\to\RV_\lambda^{(n)}$ be the quotient by $\sim_\lambda$.
\end{dfn}
\begin{rmk}
The map $\rv_\lambda^{(n)}$ factors through $\rv_\lambda:K^n\to\RV_\lambda^n$. It has the advantage of being invariant under the action of $\GL_n(\cO)$, as explained in \cite[Remark 5.4.4]{cluckers_hensel_2022}.
\end{rmk}

\begin{dfn}
Let $n\in\bN, X\subset K^n, \lambda\in(\Gamma_K^\times)_{\leq 1}$ and $f:X\to K$. We say that $f$ has the $\lambda$-supremum-Jacobian property on $X$ (or, for short, the $\lambda$-sup-Jac-prop) if $X$ is open, $f$ is of class $\cC^1$ on $X$, $\rv_\lambda^{(n)}(\nabla f)$ is constant on $X$ and, for every $x,y\in X$,
\begin{equation}\label{eq_sup-jac}
|f(x)-f(y)-\nabla f(y)\cdot (x-y)|\infz \lambda\cdot|\nabla f(y)|\cdot |x-y|\,.
\end{equation}
If $\chi:K^n\to\RV^m$ is a cell decomposition, we say that $\chi$ sup-prepares $f$ (resp. that $\chi$ weakly sup-prepares $f$) if, for every $\lambda\in(\Gamma_K^\times)$ and every $n$-dimensional $\lambda$-twisted box $F$ of $\chi$ (resp. for every $n$-dimensional twisted box $F$ of $\chi$), the restriction of $f$ to $F$ has the $\lambda$-supremum-Jacobian property (resp. the $1$-supremum-Jacobian property).
\end{dfn}
\begin{rmk}\label{rmk_sup_jac}
As explained in \cite[Remark 5.4.6]{cluckers_hensel_2022} and in \cite{vermeulen_hensel_2024} after Theorem 4.3.2, the validity of equation \ref{eq_sup-jac} only depends on $\rv_\lambda^{(n)}(\nabla f(y))$.
\end{rmk}

\begin{thm}\label{thm_sup_jac_prop}
Let us assume that $\Th(K)$ is $\ell$-hd-minimal (resp. $1$-hd-minimal). For every $\emptyset$-definable map $f:K^n\to K$, there is an $\emptyset$-definable $\chi:K^n\to \RV^m$ cell decomposition that sup-prepares $f$ (resp. that weakly sup-prepares $f$).
\end{thm}

In parallel to this theorem, we also show the following proposition, using simultaneous induction:
\begin{prop}\label{prop_dec_cell_1-lip}
Suppose that $\Th(K)$ is $1$-hd-minimal. Then, for every $\emptyset$-definable map $\eta:K^n\to\RV^k$, there is an $\emptyset$-definable map $\chi:K^n\to\RV^k$ such that the fibres of $\eta$ are unions of fibres of $\chi$ and that, for every $\xi\in\chi(K^n)$, after permutation of the coordinates, $\chi^{-1}(\xi)$ is a twisted box of type $(1,\dots,1,0,\dots,0)$ whose center tuple is $1$-Lipschitz. As usual, we also ask for the centers to be uniformly definable.

In addition, if $\Th(K)$ is $\ell$-hd-minimal and if $\eta$ itself is a cell decomposition, then we may choose $\chi$ to strongly refine $\eta$.
\end{prop}

Before we start the proof, we give a useful lemma:
\begin{lem}\label{lem_sup_jac_chang_var}
Let $X\subset K^m, Y\subset K^n$ be two open subsets, and let $f:Y\to K, \alpha:X\to Y$ be two functions. Let $\lambda\in(\Gamma_K^\times)_{\leq 1}$. We assume that $\alpha$ and $f$ are of class $\cC^1$, that $\rv^{n\times m}_\lambda(\Jac\alpha)$ is constant on $X$, that $f\circ\alpha$ satisfies equation \ref{eq_sup-jac} for every $x_1,x_2\in X$ and that, for every $x_1,x_2\in X$, we have
\[|\alpha(x_1)-\alpha(x_2)| = |\Jac\alpha|\cdot|x_1-x_2|\]
and
\[\rv_\lambda^{(n)}(\alpha(x_1)-\alpha(x_2)) = \rv_\lambda^{(n)}(\Jac\alpha(x_2)\cdot(x_1-x_2))\,.\]
Then $f$ satisfies equation \ref{eq_sup-jac} for every $y_1,y_2\in\alpha(X)$.
\end{lem}
\begin{proof}
This is \cite[Lemma 5.4.9]{cluckers_hensel_2022} when $\lambda=1$ and \cite[Lemma 4.3.5]{vermeulen_hensel_2024} in general.
\end{proof}

\begin{lem}\label{lem_sup_jac_ind}
Suppose that $\Th(K)$ is $\ell$-hd-minimal for some $\ell\geq n$ (resp. $1$-hd-minimal). Let $Z\subset K^n$ be an $\emptyset$-definable set of dimension $n-1$, and let $f:X\to K$ be an $\emptyset$-definable map of class $\cC^1$, defined on an neighbourhood $X$ of $Z$. Let $\lambda\in(\Gamma_K^\times)_{\leq 1}$ (resp. $\lambda=1$).

Then there exists an $\emptyset$-definable cell decomposition $\chi$ of $Z$ such that, for every $x,y$ in the same $(n-1)$-dimensional $\lambda$-twisted box of $\chi$, we have
\[|f(x)-f(y)-\nabla f(y)\cdot (x-y)| \infz \lambda\cdot|\nabla f(y)|\cdot |x-y|\,.\]
\end{lem}
\begin{proof}
Suppose that Theorem \ref{thm_sup_jac_prop} is known at rank $n-1$ as well as Proposition \ref{prop_dec_cell_1-lip} at rank $n$. In particular, up to taking a cell decomposition and permuting coordinates, we may assume $Z$ to be the graph of a $1$-Lipschitz map $c:Y\to K$, with $Y\subset K^{n-1}$. Let $\alpha:y\in Y\mapsto (y,c(y))\in Z$; we apply Theorem \ref{thm_sup_jac_prop} to $c$ and $f\circ\alpha$ to get a cell decomposition $\chi$ of $Y$ such that these maps have the $\lambda$-supremum-Jacobian property on every $(n-1)$-dimensional $\lambda$-twisted box of $\chi$ contained in $Y$. The fact that $c$ is $1$-Lipschitz yields that $\alpha$ satisfies the assumptions of Lemma \ref{lem_sup_jac_chang_var} on each of the $\lambda$-twisted boxes of the cell decomposition, so $f$ satisfies inequality \ref{eq_sup-jac} on $Z$.
\end{proof}

\begin{lem}\label{lem_boite_perm}
Here we only assume that $K$ is a valued fields in a language containing $\cL_\val$. Suppose that
\[X=\{(x,y)\in K^2:\rv(x-c_1)=\xi_1,\rv(y-c_2(x))=\xi_2\}\]
is an $A$-definable twisted box, for some $A\subset K$, and that $c_2$ has the Jacobian property (Corollary \ref{cor_jac}). Then either $X$ either a genuine box, that is a twisted box of the form $X=X_1\times X_2$ with $X_1,X_2$ open balls, or we can write $X=\{(x,y)\in K\times Y:\rv(x-c_2^{-1}(y))=\xi_3\}$ for some $\xi_3\in\RV$, with $Y$ the projection of $X$ to the second coordinate.

Moreover, if $\Th(K)$ is $1$-hd-minimal, then:
\begin{enumerate}
\item if $X$ is a genuine box, then there is $c'_2\in K$ an $A\cup\RV$-definable point, as well as $R\subset \RV$, such that $X=\{(x,y)\in K^2:\rv(x-c_1)=\xi_1,\rv(y-c_2)\in R\}$, and that this cell decomposition strongly refines the original one;
\item if $X=\{(x,y)\in K\times Y:\rv(x-c_2^{-1}(y))=\xi_3\}$, then the $\lambda$-twisted boxes of $X$ are the same in both decompositions.
\end{enumerate}
\end{lem}
\begin{proof}
The first part is \cite[Lemma 5.4.12]{cluckers_hensel_2022}, so we show the second part. First assume that $X$ is a genuine box. The set $B=c_2(c_1+\rv^{-1}(\xi_1))$ is an $\RV$-definable open ball, so by $1$-hd-minimality there is a point $c'_2\in K$ which is $A\cup\RV$-definable such that $c'_2\in B$ or that $B$ is $1$-close to $c'_2$. Then $B\cap Y=\emptyset$, so $c'_2\in Y$ or $Y$ is $1$-close to $c'_2$, which proves the proposed definition of $X$. That this cell decomposition strongly refines the original one simply comes from the fact that $c_2$ has the Jacobian property.

In the second case, let $\rho=(\rho_1,\rho_2)\in\RV_\lambda^2$ lift $(\xi_1,\xi_2)$, and let $X'=\rtimes(c,\rho)$. The projection of $X'$ to the second coordinate equals $\rv_\lambda^{-1}(\rho_2) + c_2(c_1+\rv_\lambda^{-1}(\rho_1))$, which is an open ball of radius $\lambda\cdot\mathrm{rad}_{\mathrm{op}}(Y)$ by the Jacobian property for $c_2$. Let us denote by $Y'$ this projection. By the Jacobian property again, for $(x,y)\in X$, we have $\rv_\lambda(y-c_2(x))=\rho_2\iff \rv_\lambda(x-c_2^{-1}(y))=-\rv_\lambda(\frac{dc_2}{dx}(x))^{-1}\cdot\rho_2$, so the $\lambda$-twisted boxes are the same in both decompositions.
\end{proof}

\begin{proof}[Proof of Proposition \ref{prop_dec_cell_1-lip}]
The first part of the proposition is shown exactly as \cite[Proposition 5.4.11]{cluckers_hensel_2022}. We give a detailed proof of the second part.

If $n=0$, there is nothing to do, and if $n=1$, then $\chi=\eta$ works fine, or more generally any cell decomposition that strongly refines $\eta$. Let $n\geq 2$. We suppose that Theorem \ref{thm_sup_jac_prop} and Proposition \ref{prop_dec_cell_1-lip} are known at rank $n-1$, and we show the proposition at rank $n$. Note that, if we are given an $\emptyset$-definable map $\sigma:K^n\to\RV^k$, it is enough to show the proposition separately on each fibre of $\sigma$, and then we glue by compactness; such partitions are called $\RV$-partitions. In particular, we may restrict ourselves to a single twisted box $F$ of $\eta$, whose center we denote by $(c_i)_{1\leq i\leq n}$, and then let $f_i(x) = x_i-c_i(\pi_{<i}(x))$. Now we want to find a cell decomposition with $1$-Lipschitz centers of $F$ such that moreover the maps $\rv_\lambda(f_i), 1\leq i\leq n, \lambda\in(\Gamma_K^\times)_{\leq 1}$, are constant on every $\lambda$-twisted box. By compactness and Proposition \ref{prop_dec_cell_raff_lambda}, we may work with a fixed $\lambda$. We say that a set $X\subset K^n$ is a $\lambda$-thick graph of a map $c:Y\subset K^{n-1}\to K$ if there is $\xi\in\RV_\lambda$ such that $X=\{(y,x)\in K^{n-1}\times K:\rv_\lambda(x-c(y))=\xi\}$.

Let $Y$ be the projection of $F$ to the $n-1$ first coordinates, so that every $\lambda$-twisted box contained in $F$ writes as a $\lambda$-thick graph of $c_n:Y\to K$. If $\dim Y<n-1$, then by applying induction to $Y$ we reduce to the case where $Y$ is a twisted box with $1$-Lipschitz centers, of type $(1,\dots,1,0,\dots,0)$. We translate away by the last component of the center, which is an isometry, and by doing so we are reduced to the case where $F$ is contained in the subset of $K^n$ where the $(n-1)$th coordinate cancels. By induction again, applied to $F$ itself, we get the result.

So assume that $Y$ is $(n-1)$-dimensional. Up to strongly refining the cell decomposition of $Y$ (and applying the same argument to deal with cells of dimension less than $n-1$), we assume that $c$ is of class $\cC^1$ on $Y$, that $\rv(\nabla f)$ is constant on $Y$ and that $\rv_\lambda(\nabla c)$ is constant on the $\lambda$-twisted boxes of $Y$, by Proposition \ref{prop_dec_cell_raff_lambda}. If $|\nabla c|\leq 1$, then by applying case $n-1$ of Theorem \ref{thm_sup_jac_prop} we may strongly refine the cell decomposition of $Y$ so that it $\lambda$-sup-prepares $c$. This implies that $c$ is $1$-Lipschitz.

Hence we assume that $|\nabla c|>1$, and we reason by induction on the number of partial derivatives such that $|\partial_i c|>1$. Without loss (and up to permuting the coordinates), assume that $|\partial_{n-1} c|=|\nabla c|$. Let $Z$ be the projection of $Y$ to the first $n-2$ coordinates. Up to strongly refining again, we may assume that, for every $a\in Z$, the map $c(a,\cdot)$ has the Jacobian property (Corollary \ref{cor_jac}) and that its domain is an open ball. Then, for every $a\in Z$, the fibre $X_a=\{(x,y):c(a,x)=y\}\subset K^2$ is a twisted box with center $c$. By compactness, up to strongly refining $Z$, either all these twisted boxes are genuine boxes or none of them is. If they all are, the by Lemma \ref{lem_boite_perm}, up to strongly refining, we may replace $c$ by a map $c'$ which does not depend on the $x_{n-1}$ variable. Then, by induction, we may assume that the projection $\widetilde X$ of $X$ to the coordinates $1,\dots, n-2,n$ is a thick graph of a $1$-Lipschitz $\emptyset$-definable map $\widetilde c$. Then $X$ is a thick graph of $\widehat c(z,x_{n-1})\coloneqq \widetilde c(z)$, as we wanted.

So let us assume that none of these boxes is a genuine box. By Lemma \ref{lem_boite_perm}, if we let $\sigma:K^n\to K^n$ be the map permuting coordinates $x_n$ and $x_{n-1}$, then $\sigma(X)$ is the thick graph of some map $\widetilde c$ sending $(x_1,\dots,x_{n-2},c(x_1,\dots,x_{n-1}))$ to $x_{n-1}$, and this preserves $\lambda$-twisted boxes. Then $|\partial_i\widetilde c| \leq |\partial_i c|$ for $i\leq n-2$ and $|\partial_{n-1}\widetilde c| = |\partial_{n-1} c|^{-1} < 1$, so $\widetilde c$ has strictly less partial derivatives of valuation higher than $1$ that $c$. We conclude the proof by induction.
\end{proof}

\begin{proof}[Proof of Theorem \ref{thm_sup_jac_prop}]
For $n=0$, there is nothing to do. For $n=1$, this follows from Corollary \ref{cor_taylor1} for $r=1$ (or, in the weak case, from Corollary \ref{cor_taylor2}). So let $n\geq 2$. Assume that Theorem \ref{thm_sup_jac_prop} holds for $n-1$, together with Proposition \ref{prop_dec_cell_1-lip} and Lemma \ref{lem_sup_jac_ind} for $n$, and let us prove the theorem for $n$. Actually, if for every $\lambda\in(\Gamma_K^\times)_{\leq 1}$ we obtain an $\emptyset$-definable cell decomposition $\chi_\lambda$ such that $f$ has the $\lambda$-sup-Jac-prop on every $\lambda$-twisted box of, then by compactness and Proposition \ref{prop_dec_cell_raff_lambda} we can find the desired cell decomposition. So from now on we use a fixed $\lambda$ ($\lambda=1$ in the weak case).

Note that, if we are given an $\emptyset$-definable map $\chi:K^n\to\RV^k$, we may restrict ourselves to the $n$-dimensional fibres of $\chi$ and then glue by compactness. As a consequence, we may assume that $f$ is of class $\cC^1$, defined on a twisted box $X$  of dimension $n$. Moreover, by Proposition \ref{prop_dec_cell_raff_lambda}, we suppose that, on every $\lambda$-twisted box of $X$, the map $\rv_\lambda^{(n)}(\nabla f)$ is constant, and by Proposition \ref{prop_dec_cell_1-lip} we may also assume, up to permuting the coordinates, that $X$ has $1$-Lipschitz centers. Let $\widehat X\subset K^{n-1}$ be the projection of $X$ to the $n-1$ first coordinates, $c$ the last component of the center of $X$ and $\rho\in\RV^\times$ such that $X=\{(x,y)\in \widehat X\times K:\rv(y-c(x))=\xi\}$. By induction, up to strongly refining $\widehat X$, we may assume that $c$ has the $\lambda$-sup-Jac-prop on the $\lambda$-twisted boxes of $\widehat X$. Let $\beta:(x,y)\in X\mapsto (x,y-c(x))\in \widehat X\times\rv^{-1}(\xi)$, so that $\beta^{-1}$ satisfies the assumptions of Lemma \ref{lem_sup_jac_chang_var} on every $\lambda$-twisted box contained in $X$. So we may assume $X=\widehat X\times\rv^{-1}(\xi)$, and $c=0$. In that way, the $\lambda$-twisted boxes contained in $X$ are the sets $F=\overline X\times\rv_\lambda^{-1}(\rho)$, with $\overline X\subset\widehat X$ a $\lambda$-twisted box and $\rho\in\RV_\lambda$ lifting $\xi$.

By induction and compactness, we find an $\emptyset$-definable map $\chi:X\to\RV^k\times\RV_\lambda^{n-1}$ such that, for every $y\in \rv^{-1}(\xi)$, the map $f(\cdot,y):\widehat X\to K$ has the $\lambda$-sup-Jac-prop on the fibres of $\chi(\cdot,y)$. Let $\psi:X\to\RV^p$ be an $\emptyset$-definable cell decomposition of $X$ with continuous centers such that $\chi$ is constant on the $\lambda$-twisted boxes of $\psi$; such a cell decomposition exists by Proposition \ref{prop_dec_cell_raff_lambda}, applied to the family of centers of $\chi(\cdot,y)$, since we may suppose that $\chi(\cdot,y)$ parameterizes the $\lambda$-twisted boxes of a cell decomposition. For $\theta\in\RV^p$, let $A_\theta=\psi^{-1}(\theta)$, and denote by $\widehat A_\theta$ the projection of $A_\theta$ to the $n-1$ first coordinates, as well as $c_\theta$ the last component of the center.

Let $Z_\theta$ be the intersection of the graph of $c_\theta$ with $X$, which is of course $(n-1)$-dimensional. By Lemma \ref{lem_sup_jac_ind}, there exists a $\theta$-definable cell decomposition $\chi'_\theta$ of $Z_\theta$ such that $f$ satisfies equation \ref{eq_sup-jac} on every $(n-1)$-dimensional fibre of $\chi'_\theta$. We extend $\chi'_\theta$ to a cell decomposition of $X$, then by compactness and Proposition \ref{prop_dec_cell_raff_lambda} there exists an $\emptyset$-definable cell decomposition $\chi$ of $X$ strongly refining all the $\chi'_\theta$ as well as $\chi_2$. In addition, we may assume that, if $F_1,F_2\subset X$ are two $\lambda$-twisted boxes such that $\pi_{<n}(F_1)$ intersects $\pi_{<n}(F_2)$, then $\pi_{<n}(F_1)=\pi_{<n}(F_2)$ (by taking a cell decomposition of $\widehat X$ which strongly refines this). By doing so, for $(x_1,y_1),(x_2,y_2)$ in the same $n$-dimensional $\lambda$-twisted box of $\chi$, if $(x_1,c_\theta(x_1)),(x_2,c_\theta(x_2))\in X$ for some $\theta$, then $(x_1,c_\theta(x_1))$ and $(x_2,c_\theta(x_2))$ are in the same $(n-1)$-dimensional $\lambda$-twisted box of $\chi$, so equation \ref{eq_sup-jac} holds between $(x_1,c_\theta(x_1))$ and $(x_2,c_\theta(x_2))$.

Let $F$ be an $n$-dimensional $\lambda$-twisted box of $\chi$, and let $(x_1,y_1),(x_2,y_2)\in F$. Let $\widehat F$ be the projection of $F$ to the $n-1$ first coordinates. Since $X=\widehat X\times\rv^{-1}(\xi)$, we have $\rv_\lambda(y_1)=\rv_\lambda(y_2)$. Moreover, $F$ is contained in a $\lambda$-twisted box of $\chi_2$, so there exist $\theta\in\RV^p$ and $\rho\in\RV_\lambda$ such that $F\subset \widetilde F\{(x,y)\in\widehat F\times K:\rv_\lambda(y-c_\theta(x))=\rho\}$.

Let $(x_3,y_3)\in\widehat F\times K$ be such that $\rv_\lambda(y_3)=\rv_\lambda(y_1)$ and $|(x_1,y_1)-(x_3,y_3)|\leq |(x_1,y_1)-(x_2,y_2)|$. We assume that equation \ref{eq_sup-jac} holds between $(x_1,y_1)$ and $(x_3,y_3)$ as well as between $(x_2,y_2)$ and $(x_3,y_3)$. Let $w_i=(x_i,y_i),1\leq i\leq 3$, as well as $R^1_f(w_i,w_j) = f(w_i)-f(w_j)-\nabla f(w_j)\cdot (w_i-w_j)$. Then:
\[\begin{array}{rcl}
\delta&\coloneqq&|f(w_1)-f(w_2)-\nabla f(w_3)\cdot (w_1-w_2)|\\
&=&|R_f^1(w_1,w_3)-R_f^1(w_2,w_3)|\\
&\leq& \max(|R_f^1(w_1,w_3)|,|R_f^1(w_2,w_3)|) \\
&\infz& |\nabla f|\cdot \max (|w_1-w_3|,|w_2-w_3|) \\
&=& |\nabla f|\cdot |w_1-w_2|\,.
\end{array}\]
Hence, since $\rv_\lambda^{(n)}(\nabla f)$ is constant on $\widehat F\times\rv_\lambda^{-1}(\rv_\lambda(y_1))$ and thanks to Remark \ref{rmk_sup_jac}, the $\lambda$-supremum Jacobian property holds between $(x_1,y_1)$ and $(x_2,y_2)$. In other words, we can jump through intermediate points. Then we reason as follows:
\begin{enumerate}
\item if $|c_\theta(x_1)-y_1|>|y_2-y_1|$, then $(x_1,y_2)\in\widetilde F$. The map $f(x_1,\cdot)$ is $\lambda$-sup-prepared by $\rv_\lambda$ by construction, so equation \ref{eq_sup-jac} holds between $(x_1,y_1)$ and $(x_2,y_2)$. On the other hand, $f(\cdot,y_2)$ is $\lambda$-sup-prepared by $\chi_2$, so equation \ref{eq_sup-jac} holds between $(x_1,y_2)$ and $(x_2,y_2)$, which concludes this case;
\item if $|c_\theta(x_2)-y_2|>|y_2-y_1|$, we follow the symmetric arguments;
\item so let us assume that $|c_\theta(x_i)-y_i|\leq |y_2-y_1|, i=1,2$. Since $\rv_\lambda(y_1)=\rv_\lambda(y_2)$, we have $\rv_\lambda(c_\theta(x_i))=\rv_\lambda(y_1), i=1,2$. Moreover, for $i=1,2$ we have the inequality
\[|(x_i,y_i)-(x_i,c_\theta(y_i))| = |y_i-c_\theta(y_i)|\leq |y_2-y_1| \leq |(x_1,y_1)-(x_2,y_2)|\,.\]
Equation \ref{eq_sup-jac} holds between $(x_1,y_1)$ and $(x_1,c_\theta(x_1))$, between $(x_1,c_\theta(x_1))$ and $(x_2,c_\theta(x_2))$, and between $(x_2,c_\theta(x_2))$ and $(x_2,y_2)$, so this shows that it also holds between $(x_1,y_1)$ and $(x_2,y_2)$.
\end{enumerate}
\end{proof}

\section{Resplendance}\label{sec_resp}
\subsection{Case of a fixed ideal}\label{ssec_resp_fixe}
Let $I\subset\cO_K$ be a fixed proper nontrivial $\emptyset$-definable ideal. We use the definitions of \cite[§4.1]{cluckers_hensel_2022} for the notions of $I$-preparing a set or for a theory to have (resplendant) $I$-preparation, while adapting them in a natural way to our context where preparation by a finite set is replaced by preparation by a pyramid. More precisely:

\begin{dfn}
Let $I\subset \cO_K$ be a definable ideal (with parameters). Let $\RV_I=K/(1+I)$ and $\rv_I:K\to\RV_I$ be the quotient map. We say that a ball $B\subset K$ is $I$-close to $c\in K$ if there exists $\xi\in\RV_I^\times$ such that $B=c+\rv_I^{-1}(\xi)$. We also say that a ball $B\subset K$ is $I$-close to a pyramid $P\in K$ if $B\cap P=\emptyset$ and the ball is $I$-close to $p$, with $p\in P$ realising the minimal distance to $B$.

We say that a pyramid $P$ $I$-prepares a set $X\subset K$ if $X$ is a union of points of $P$ and balls $I$-close to $P$.

We say that a theory $\cT$ of valued fields with residue characteristic zero and dense value group has $I$-preparation if, for every model $K\models\cT$, each $A\subset K$ and any $(A\cup\RV_I)$-definable subset $X\subset K$, there exists an $A$-definable pyramid $P$ which $I$-prepares the set $X$.

An $\RV_I$-expansion of $K$ is obtained by adding arbitrary definable relations on (possibly imaginary) Cartesian powers of $\RV_I$.

We say that $\cT$ has resplendant $I$-preparation if, for every $K\models\cT$ and every $\RV_I$-expansion of $K$, the resulting theory has $I$-preparation.
\end{dfn}

Then the following result holds:

\begin{prop}\label{prop_prep_resp}
Let $K$ be a residue characteristic zero valued field with dense value group. The following are equivalent:
\begin{enumerate}
\item $\Th(K)$ has $I$-preparation;
\item $\Th(K)$ has resplendant $I$-preparation.
\end{enumerate}
\end{prop}
The converse direction holds by definition. The proof of the direct sense follows the same structure as that of \cite[Proposition 4.1.7]{cluckers_hensel_2022}, with several intermediate lemmas. Throughout the proof, we work in a $\kappa$-saturated and $\kappa$-homogeneous model $K$, for a cardinal $\kappa > |\Th(K)|$, and we assume that the language $\cL$ of the theory is two-sorted: one sort for $K$, and another for $\RV_I$. A subset $A\subset K\cup\RV_I$ is small if $|A|<\kappa$, else it is large.

\begin{dfn}
Let $A\subset K$. We define the language $\cL_{\bQ,I,A}$ as containing the following functions:
\begin{enumerate}
\item $+,-$ and $s\cdot$ on $K$ (for $s\in\bQ$);
\item $\rv_I:K\to\RV_I$;
\item a symbol for every $\cL(A)$-definable map $g:\RV_I^m\to K$, for $m\in\bN$ a natural number.
\end{enumerate}
\end{dfn}
In particular, the $A$-definable functions $g:\RV_I^0\to K$ are just equivalent to naming by constants all the points in $\dcl_K(A)$.

\begin{lem}\label{lem_I-fibres}
Let $A\subset K$. For every $\cL(A)$-definable pyramid $P$, there is a map $f:K\to\RV_I^m$ (for some $m\in\bN$) such that:
\begin{enumerate}
\item $f$ is given by $\cL_{\bQ,I,A}$-terms;
\item the fibres of $f$ are the balls $I$-close to $P$ and the single points in $P$.
\end{enumerate}
\end{lem}
\begin{proof}
We show the lemma by induction on the height of $P$. First, if $P$ has height $0$, then $P=\{p\}$, and $p$ is $A$-definable. So the point $p$ can be seen as a constant of the language, and the map is given by the term $\rv_I(x-p)$.

So let us assume that we have proved the result for pyramids of height strictly less than $n$, and that $P$ has height $n$. Let $f_{n-1}:K\to\RV_I^n$ be given by the induction hypothesis applied to $P^{(n-1)}$. The map $\widetilde g:x\in K\mapsto x_n$ defined in Lemma \ref{lem_pyr_boules} is $A$-definable, constant on balls $1$-close to $P^{(n-1)}$, hence \emph{a fortiori} on balls $I$-close to $P^{(n-1)}$, that is on the fibres of $f_{n-1}$. So $\widetilde g$ factors as $g\circ f_{n-1}$, where $g:\RV_I^n\to K$ is defined uniquely on $f_{n-1}(K)$ (and we extend it by $0$ to all $\RV_I^n$). In that way, $g$ is $\cL(A)$-definable, thus corresponds to a function symbol in $\cL_{\bQ,I,A}$. Then let $f(x) = (f_{n-1}(x), \rv_I(x-g\circ f_{n-1}(x))$.
\end{proof}

\begin{lem}\label{lem_cond_I-prep}
Let $A\subset K$ and $X\subset K$. Assume that $\Th(K)$ has $I$-preparation. The following are equivalent:
\begin{enumerate}
\item there is an $\cL(A)$-definable pyramid $P$ such that $X$ is $I$-prepared by $P$;
\item there is an $\RV_I$-expansion $\cL'_{\bQ,I,A}\supset\cL_{\bQ,I,A}$ of $K$ such that $X$ is defined by a quantifier-free $\cL'_{\bQ,I,A}$-formula.
\end{enumerate}
\end{lem}
\begin{proof}
Let us assume that the first condition holds. Let $f:K\to\RV_I^m$ be given by Lemma \ref{lem_I-fibres}. We add $Y=f(X)$ to the language; then $X$ is defined by $f(x)\in Y$.

Conversely, let us assume that the second condition holds. Any quantifier-free $\cL'_{\bQ,I,A}$-formula is equivalent to a formula of the form
\[\phi(f_1(x), \dots, f_n(x))\,,\]
where $n\in\bN$ is a natural number, $f_1,\dots, f_n:K\to\RV_I$ are $\cL_{\bQ,I,A}$-terms and $\phi$ is an $\cL'_{\bQ,I,A}$-formula with variables in $\RV_I$. Then let $P$ be a pyramid which $I$-prepares each of the maps $f_i,i=1,\dots, n$, meaning that for every $i$, $f_i$ is constant on balls $I$-close to $P$. Clearly $P$ is as we want.
\end{proof}

\begin{lem}\label{lem_cond_I-prep_langage}
Let $A\subset K$ be a small set of parameters and let $\cL'\supset\cL$ be an arbitrary expansion. Assume that $\Th_\cL(K)$ has $I$-preparation. The following are equivalent:
\begin{enumerate}
\item every $\cL'(A\cup\RV_I)$-definable set $X\subset K$ can be $I$-prepared by an $\cL(A)$-definable pyramid;
\item for every $c_1,c_2\in K$ and $B_1,B_2\subset \RV_I$ (possibly large), with $B_1$ containing the evaluation of the $\cL_{\bQ,I,A}$-terms at $c_1$, if $f:B_1\cup\{c_1\}\to B_2\cup\{c_2\}$ is a partial $\cL_{\bQ,I,A}$-isomorphism whose restriction $f_{|B_1}$ is $\cL'(A)$-elementary, then $f$ is a partial elementary $\cL'(A)$-isomorphism;
\item for every $c_1,c_2\in K$ and $B\subset\RV_I$ (possibly large) containing the evaluation of the $\cL_{\bQ,I,A}$-terms at $c_1$, any partial $\cL_{\bQ,I,A}(B)$-isomorphism $f:\{c_1\}\to\{c_2\}$ is a partial elementary $\cL'(A\cup B)$-isomorphism.
\end{enumerate}
\end{lem}
\begin{proof}
Let us start with $1\implies 3$. Let $X\subset K$ be an $\cL'(A\cup B)$-definable set and $P$ an $\cL(A)$-definable pyramid which $I$-prepares $X$. Let $g:K\to\RV_I^m$ be an $\cL_{\bQ,I,A}$-term whose fibres are the points of $P$ and the balls $I$-close to $P$, as given by Lemma \ref{lem_I-fibres}. By assumption, $g(c_1)\in B$, so $g(f(c_1)) = g(c_1)$, \emph{i.e.} $g(c_2)=g(c_1)$. In other words, $c_1$ and $c_2$ are in the same ball $I$-close to $P$ (or are equal, if they lie in the support of $P$). In particular, $c_1\in X \iff c_2\in X$.

Now we show $3\implies 2$. Let $f$ be as in item $2$, we may assume that $B_i$ is small. By assumption, $f_{|B_1}$ is $\cL'(A)$-elementary, so by saturation $f_{|B_1}$ extends to a partial elementary $\cL'(A)$-isomorphism $g$ defined at $c_2$; let $c_1'=g(c_2)$. Then $g\cdot f^{-1}:\{c_1\}\to \{c_1'\}$ satisfies the assumptions of item $3$, so it is a partial elementary $\cL'(A\cup B_1)$-isomorphism, in other words $g\cdot f^{-1}:\{c_1\}\cup B_1\to\{c_1'\}\cup B_1$ is $\cL'(A)$-elementary. Since $g$ also is, this is still the case of $f$.

Finally, we prove$2\implies 1$. Let $X$ be as in item $1$, and let $B\subset\RV_I$ finite be such that $X$ is $\cL'(A\cup B)$-definable. Let $c_1,c_2\in K$ have the same quantifier free $\cL'_{\bQ,I,A}$-type over $B$, where $\cL'_{\bQ,I,A}\supset\cL_{\bQ,I,A}$ is the	 $\RV_I$-expansion given by adding the structure induced by $\cL'(A)$ on $\RV_I$. Then $f:\{c_1\}\to\{c_2\}$ is a partial $\cL'_{\bQ,I,A}(B)$-isomorphism. It extends to $f:B_1\cup\{c_1\}\to B_2\cup\{c_2\}$, with $B_i$ being the union of $B$ with the set of the evaluations of the $\cL_{\bQ,I,A}$-terms at $c_i, i=1,2$. Moreover, by definition of $\cL'_{\bQ,I,A}$, the restriction $f_{|B_1}$ est $\cL'(A)$-elementary, so by item $2$ the map $f$ is $\cL'(A)$-elementary. Since $f$ is the identity on $B$, $c_1$ and $c_2$ have the same $\cL'$-type over $A\cup B$.

By compactness, any $\cL'(A\cup B)$-formula is therefore equivalent to a quantifier-free $\cL'_{\bQ,I,A}(B)$-formula. In particular, the set $X$ is quantifier-free $\cL'_{\bQ,I,A}(B)$-definable. Adding the parameters $B$ then defines an $\RV_I$-expansion, which we denote by $\cL''_{\bQ,I,A}\supset\cL'_{\bQ,I,A}$, such that $X$ is quantifier free $\cL''_{\bQ,I,A}$-definable. Since $\cL''_{\bQ,I,A}\supset\cL_{\bQ,I,A}$ is again an $\RV_I$-expansion, Lemma \ref{lem_cond_I-prep} gives the result.
\end{proof}

\begin{lem}\label{lem_va-et-vient}
Suppose that $K$ has $I$-preparation in the language $\cL$. Then the set of partial elementary $\cL$-isomorphisms $f:\RV_I\cup A_1\to\RV_I\cup A_2$ $(A_1,A_2\subset K$ small$)$ has the back-and-forth.
\end{lem}
\begin{proof}
Let $f:\RV_I\cup A_1\to\RV_I\cup A_2$ be such a partial elementary $\cL$-isomorphism, and let $c_1\in K$. We wish to extend $f$ to $c_1$. The restriction $f_{|A_1}$ extends to an elementary $\cL$-isomorphism $\sigma:K\to K$, by $\kappa$-homogeneity. Up to replacing $f$ by $\sigma^{-1}\circ f$, we may therefore assume that $A_1=A_2$ and that $f$ is the identity on this set, which we denote by $A$.

By $I$-preparation, item $1$ from Lemma \ref{lem_cond_I-prep_langage} holds for $A$ and $\cL=\cL'$. So we let $B_1$ be the set of the evaluations of the $\cL_{\bQ,I,A}$-terms at $c_1$ and choose $c_2$ to realise the pushforward by $f$ of the quantifier-free $\cL_{\bQ,I,A}$-type of $c_1$ over $B_1$ (such a $c_2$ exists by $\kappa$-saturation of $K$). Let $g$ extend $f$ by sending $c_1$ to $c_2$. Then $g_{|B_1\cup\{c_1\}}$ is a partial $\cL_{\bQ,I,A}$-isomorphism, let us show that the entire $g$ as well is such a partial isomorphism.

Let $\varphi(b,c_1)$ be a quantifier-free $\cL_{\bQ,I,A}$-formula, with $b\in \RV_I$ (at some Cartesian power). Then $\varphi$ is equivalent to a formula of the form
\[\phi(h_1(b,c_1),\dots, h_n(b,c_1))\,,\]
with the $h_i$'s being $\cL_{\bQ,I,A}$-terms and $\phi$ a quantifier-free formula in the sort $\RV_I$. We use the shorthand notation $\phi(h(b,c_1))$. Let $P$ be an $\cL(A)$-definable pyramid which $I$-prepares the graph of $h$, and let $\zeta = h(b,c_1)$. Then
\[K\models\phi(\zeta)\iff K\models\phi(g(\zeta))\,,\]
as $g(\zeta) = f(\zeta)$, $\phi$ is a quantifier-free $\cL_{\bQ,I,A}$-formula and $f$ is $\cL_{\bQ,I,A}$-elementary.

Then, if $\pi:K\to\RV_I^m$ is the $\cL_{\bQ,I,A}$-term given by Lemma \ref{lem_I-fibres} applied to the pyramid $P$, the relation $z=h(y,x)$ descends along $x\mapsto\pi(x)$, which defines an $\cL(A)$-definable relation $R$ on $\RV_I$ such that
\[K\models (z=h(y,x))\leftrightarrow R(\pi(x),y,z)\,.\]
So $K\models R(\pi(c_1),b,\zeta)$. The map $f$ being $\cL$-elementary, we also have
\[K\models R(f(\pi(c_1)), f(b), f(\zeta))\,.\] Since $g$ extends $f$, obviously $K\models R(g(\pi(c_1)), g(b), g(\zeta))$. But $g$ is a partial $\cL_{\bQ,I,A}$-isomorphism defined at $c_1$, and $\pi$ is an $\cL_{\bQ,I,A}$-term, so $g(\pi(c_1))=\pi(g(c_1))$ and we have $K\models R(\pi(g(c_1)), g(b), g(\zeta))$. Hence $h(g(b), g(c_1)) = g(\zeta)$; but $K\models \phi(\zeta)\iff K\models\phi(g(\zeta))$, so actually \[K\models\varphi(b, c_1) \iff K\models \varphi(g(b), c_2)\,.\]
In other words, $g$ is a partial $\cL_{\bQ,I,A}$-isomorphism. Moreover, $g_{|\RV_I}=f$ is $\cL$-elementary; by item $2$ of Lemma \ref{lem_cond_I-prep_langage}, the morphism $g$ is itself $\cL$-elementary.
\end{proof}

\begin{proof}[Proof of Proposition \ref{prop_prep_resp}]
Let $\cL'$ be an $\RV_I$-expansion of $\cL$ and let $X$ be an $\cL'(A)$-definable set, for some $A\subset K$.

By Lemma \ref{lem_cond_I-prep_langage} applied to $\cL'$, it suffices to show that if $f:\{c_1\}\to\{c_2\}$ is a partial elementary $\cL_{\bQ,I,A}(\RV_I)$-isomorphism then actually $f$ is also $\cL'(A\cup\RV_I)$-elementary. By assumption, $\Th_\cL(K)$ has $I$-preparation, so $f$ is already $\cL(A\cup\RV_I)$-elementary by Lemma \ref{lem_cond_I-prep_langage} applied to $\cL$.

Let $\cF$ be the class of partial elementary $\cL(\RV_I)$-isomorphisms with small domain $A'\subset K$. By Lemma \ref{lem_va-et-vient}, the class $\cF$ has back-and-forth. Moreover, any element $g$ in $\cF$ fixes $\RV_I$, thus is a partial $\cL'$-isomorphism. By back-and-forth, it is automatically $\cL'$-elementary. In particular, $f$ is $\cL'(A\cup\RV_I)$-elementary.
\end{proof}

\begin{cor}\label{cor_acl_RV_exp}
Suppose that $\Th(K)$ has $I$-preparation for a proper $\emptyset$-definable ideal $I\subset\cO_K$. Then, for every $\RV_I$-expansion $\cL'$ of $K$ and every $A\subset K$, we have $\acl_{\cL',K}(A\cup\RV) = \acl_{\cL, K}(A\cup\RV)$. In particular:
\begin{enumerate}
\item if $\Th(K)$ is $0$-hd-minimal, then for every $\RV$-expansion of $K$ to a language $\cL'$ and every $A\subset K$, we have $\acl_{\cL', K}(A\cup\RV) = \acl_{\cL, K}(A\cup\RV)$;
\item if $\Th(K)$ is $\omega$-hd-minimal, then for every $\lambda\in(\Gamma_K^\times)_{\leq 1}$, every $\RV_\lambda$-expansion of $K$ to a language $\cL'$ and every $A\subset K$, we have $\acl_{\cL', K}(A\cup\RV) = \acl_{\cL, K}(A\cup\RV)$.
\item in general, for every $\cL'(A)$-definable pyramid $P$, there exists an $\cL(A)$-definable pyramid $Q$ such that $P\subset Q$.
\end{enumerate}
\end{cor}
\begin{proof}
Let $b\in\acl_{\cL', K}(A\cup\RV)$. Then $b$ lies in the support of an $\cL'(A)$-definable pyramid $P$, by Lemma \ref{lem_acl_dcl}. By Proposition \ref{prop_prep_resp}, $\Th(K)$ has resplendant $I$-preparation, so $P$ is $I$-prepared by an $\cL(A)$-definable pyramid $Q$. This implies that $P\subset Q$, in particular $b\in Q$, so $b\in\acl_{\cL, K}(A\cup\RV)$ by Lemma \ref{lem_acl_dcl}.

As for the $0$-hd-minimal and $\omega$-hd-minimal cases, note that by definition $0$-hd-minimality is equivalent to $\fm$-preparation, while $\omega$-hd-minimality is equivalent to $B_<(0,\lambda)$-preparation for every $\lambda\in(\Gamma_K^\times)_{\leq 1}$.
\end{proof}

\begin{lem}\label{lem_defaire_exp}
Suppose that $\Th_\cL(K)$ is $0$-hd-minimal. Let $\cL'$ be an $\RV$-expansion of $K$ and let $A\subset K\cup\RV$. Then, for every $\cL'(A)$-definable map $\chi':K^n\to\RV^{k'}$ (for integers $n,k'\geq 0$), there is an $\cL(A)$-definable map $\chi:K^n\to\RV^k$ (for an integer $k\geq 0$) such that $\chi'$ factors through $\chi$, meaning that there exists a map $g:\RV^k\to\RV^{k'}$ such that $\chi'=g\circ\chi$.
\end{lem}
\begin{proof}
We prove this by induction on $n$, the case $n=0$ being trivial.

Let $a\in K$ be a point, and let $\chi'_a:\widetilde a\in K^{n-1}\mapsto \chi'(a,\widetilde a)\in\RV^{k'}$. By induction, there is an $\cL(Aa)$-definable map $\chi_a:K^{n-1}\to\RV^{k_a}$ through which $\chi'_a$ factors, say $\chi'_a=g_a\circ\chi_a$ with $g_a$ which is automatically $\cL'(Aa)$-definable. By compactness, we may assume that $(\chi_a)_{a\in K}$ is $\cL(A)$-definable (and that $k_a=k$ does not depend on $a$) -- in which case $(g_a)_{a\in K}$ is $\cL'(A)$-definable. Let $W=\{(a,\zeta,g_a(\zeta)):a\in K,\zeta\in\RV^k\}$, which is $\cL'(A)$-definable. By $0$-hd-minimality of $\Th_{\cL'}(K)$, there exists an $\cL'(A)$-definable pyramid $P$ $1$-preparing $W$, and by Corollary \ref{cor_acl_RV_exp} we may even assume $P$ to be $\cL(A)$-definable.

Let $\pi_P:K\to\RV^h$ be the map from Lemma \ref{lem_pyr_boules}. Then let $\chi(a,\widetilde a) = (\pi_P(a),\chi_a(\widetilde a))$ for $a\in K,\widetilde a\in K^{n-1}$, so that $\chi$ is $\cL(A)$-definable. Moreover, if $(a,\widetilde a),(b,\widetilde b)\in K\times K^{n-1}$ are such that $\chi(a,\widetilde a) = \chi(b,\widetilde b)$, then $a$ and $b$ are in the same fibre of $\pi_P$ and $\chi_a(\widetilde a)=\chi_b(\widetilde b)$. The fact that $a$ and $b$ are in the same fibre of $\pi_P$ implies that $\chi'(a) = g_a(\chi_a(\widetilde a)) = g_b(\chi_a(\widetilde a))=g_b(\chi_b(\widetilde b))=\chi'(b)$, as we wanted.
\end{proof}

Now we show that $\RV$-expansions preserve $\ell$-hd-minimality.

\begin{thm}\label{thm_resp_ell}
Let $K$ be a valued field with residue characteristic zero and dense value group in a language $\cL$ containing $\cL_{val}$. Let $\ell\in\bN\cup\{\omega\}$, and suppose that $\Th_{\cL}(K)$ is $\ell$-hd-minimal. Take an $\RV$-expansion of $K$ to a language $\cL'\supset\cL$. Then $\Th_{\cL'}(K)$ is $\ell$-hd-minimal.
\end{thm}
\begin{proof}
The case $\ell=0$ is a straightforward consequence of Proposition \ref{prop_prep_resp} for $I=\mathfrak m_K$.

The case $\ell=\omega$ also follows from Proposition \ref{prop_prep_resp} by a similar argument, identical to that of \cite[Theorem 4.1.19]{cluckers_hensel_2022}; we may also deduce it from the conjunction of all cases $\ell\in\bN$.

Now let $\ell\in\bN^*$. We already know, by case $\ell=0$, that $\Th_{\cL'}(K)$ is $0$-hd-minimal. In order to prove $\ell$-hd-minimality, we use the criterion of Theorem \ref{thm_cond_geo}.

Let $f:K^\ell\to K$ and $\psi:K^\ell\to\RV^m$ be two $\cL'(A)$-definable maps, for some $A\subset K\cup\RV$. By applying Corollary \ref{cor_acl_RV_exp} to $I=\mathfrak m_K$, for every $x\in K$, we have $f(x)\in\acl_\cL(A\cup\{x\}\cup\RV)$. Let $(P_x)_{x\in K^\ell}$ be an $\cL(A)$-definable family of pyramids such that $f(x)\in P_x$ for every $x\in K^\ell$. Lemma \ref{lem_pyr_boules} gives an $\cL(A)$-definable family of injective maps $\iota_x:P_x\to\RV^n$. In that way, we obtain an $\cL'(A)$-definable map $h:K\to\RV^n$ such that $\iota_x(f(x)) = h(x)$. Also denote by $\widetilde f:K^\ell\times\RV^n\to K$ the $\cL(A)$-definable map given by $\widetilde f(x, \iota_x(y)) = y$ for $x\in K^\ell, y\in P_x$, and by $\widetilde f(x,\xi) = 0$ if $\xi\notin\iota_x(P_x)$.

We apply Theorem \ref{thm_dec_cell} to the graph of $h$ in the language $\cL'$, which provides us with an $\cL'(A)$-definable map $\sigma:K^\ell\to \RV^k$ such that $h$ is constant on the fibres of $\sigma$. By Lemma \ref{lem_defaire_exp}, we may assume that $\sigma$ and $\psi$ are $\cL(A)$-definable. By Lemma \ref{lem_cond_geo_direct} applied to the families $(\widetilde f(\cdot,\theta))_{\theta\in\RV^n}$ and the characteristic functions of the fibres $\sigma^{-1}(\xi),\xi\in\RV^k$, and $\psi^{-1}(\zeta),\zeta\in\RV^m$, we find a cell decomposition $\tau$ of $K^\ell$. Clearly $f$ satisfies property \condTell\, relative to $\tau$.

To prove condition \condD, let $f:K\to K$ be an $\cL'(A)$-definable map, and use the same notations as above. For every $\xi\in\RV^n$, the set of $y\in K$ such that $\{x\in K:\widetilde f(x,\xi)=y\}$ contains a ball is contained in the support of an $\cL(A)$-definable pyramid $R$ (by Theorem \ref{thm_cond_geo} applied to $\cL$), which we may choose to be independent of $\xi$ by $0$-hd-minimality. Preparation of the map $h$ as above shows that, if $y\in K$ is such that $f^{-1}(y)$ contains a ball, then there is $\xi\in\RV^n$ such that $\{x\in K:\widetilde f(x,\xi)=y\}$ contains a ball, thus $y\in R$ as we wanted.
\end{proof}

\subsection{Many ideals and coarsening}\label{ssec_gross}
\begin{dfn}
Let $f:K\to K$ be a map, $I\subset\cO$ a proper nontrivial ideal and $P$ a pyramid. We say that $f$ has the $I$-Jacobian property relative to $P$ if, whenever $B$ is a ball $I$-close to $P$, there exists $\nu_B\in\Gamma_K$ such that:
\begin{enumerate}
\item for all $x,y\in B$, we have $|f(x)-f(y)|=\nu_B\cdot |x-y|$;
\item if $\nu_B\neq 0$, for every ball $B'\subset B$, the image $f(B')$ is a ball and $\rad f(B') = \nu_B\cdot\rad B'$.
\end{enumerate}
\end{dfn}
\begin{rmk}
If $I=\fm$, $\Th(K)$ is $1$-hd-minimal and $f$ is $\emptyset$-definable, then by Proposition \ref{prop_jac_val_faible} there exists an $\emptyset$-definable pyramid $P$ such that $f$ has the $I$-valuative Jacobian property relative to $P$. Indeed, the first property is given by the proposition, as well as the second property for open balls, and the same proof actually works for general balls, as mentioned in the proof of Lemma \ref{lem_cond_geo_direct}.
\end{rmk}

\begin{thm}\label{thm_prep_ell_avance}
Let $\ell\in\bN^*$. Let $\cT$ be an $\ell$-hd-minimal theory, with dense value group and residue characteristic zero,  and let $K\models\cT, r\geq\ell$. Let $0\subsetneq I_1\subset I_2\dots\subset I_r\subsetneq\cO_K$ be proper nontrivial $\emptyset$-definable ideals, and let $\xi\in\RV_{I_i}, 1\leq i\leq r$. Write $A=\{\xi_1,\dots,\xi_r\}$, and let $f:K\to K$ be an $A$-definable map. Then there exists $P$ an $\emptyset$-definable pyramid such that $f$ has the $I_1\cdot I_{\ell+1}\cdot \dots \cdot I_r$-valuative Jacobian property relative to $P$.
\end{thm}
\begin{proof}
\textbf{Step 1.} Without loss, assume $I_1=\dots=I_\ell$ and let $I$ be this ideal. We prove the result by induction on $r$, starting with $r=\ell$. In the same way as in the proof of Lemma \ref{lem_cond_geo_rec}, we see $f$ as a member of an $\emptyset$-definable family $(f_y)_{y\in K^\ell}$ of maps $K\to K$, such that for every $y\in Y\coloneqq\prod_{i=1}^\ell \rv_I^{-1}(\xi_i)$, we have $f_y=f$.

By compactness, $1$-hd-minimality and the remark above, there exists an $\emptyset$-definable family $(P_y)_{y\in K^\ell}$ of pyramids such that, for every $y\in K^\ell$, the map $f_y$ has the $\fm$-valuative Jacobian property relative to $P_y$. Let $(g_\eta:Y_\eta\to K)_{\eta\in\RV^k}$ be the $\emptyset$-definable family given by Lemma \ref{lem_cond_geo_fam}, with $Y_\eta\subset K^\ell$, so that
\[\bigcup_{y\in K^\ell}\{y\}\times P_y = \bigcup_{\eta\in\RV^k}\{(y,g_\eta(y)):y\in Y_\eta\}\,.\]
Now let $\chi:K^\ell\to\RV^m$ be an $\emptyset$-definable cell decomposition with the following properties:
\begin{enumerate}
\item the map $\rv:K^\ell\to\RV^\ell$ is constant on twisted boxes of $\chi$;
\item for every $\eta\in\RV^k$, $Y_\eta$ is a union of twisted boxes of $\chi$;
\item for every $\eta\in\RV^k$, $g_\eta$ has property \condTtell\, relative to $\chi$;
\item for every $\eta\in\RV^k$, the map \[\widetilde f_\eta:y\in Y_\eta\mapsto f_y(g_\eta(y))\in K\]
has property \condTtell\, relative to $\chi$.
\end{enumerate}
This is possible by Lemma \ref{lem_cond_geo_direct}. Finally, we let $Q$ be an $\emptyset$-definable pyramid which $1$-prepares the sets $g_\eta(\chi^{-1}(\zeta))$ for every $\eta\in\RV^k, \zeta\in\RV^m$.
\medskip

\textbf{Step 2a.} Suppose that $f$ is the characteristic function of some $A$-definable set $X\subset K$. We show that $f$ has the $I$-valuative Jacobian property relative to $Q$, \emph{i.e.} that $Q$ $I$-prepares $X$. To do so, we use the same arguments as in the proof of Lemma \ref{lem_cond_geo_rec}. Let $x\in X, x'\in K\setminus X$, and we show that there is $q\in Q$ such that $|x-x'|\notin |x-q|\cdot |I|$. Fix $y_0\in Y$, since $P_y$ $1$-prepares $X=X_{y_0}$ there exists $p\in P_{y_0}$ such that $|x-x'|\geq |x-p|$. Let $B_1=B_\leq(x, |x-x'|)$ be the smallest ball containing both $x$ and $x'$, it also contains $p$. Let $\eta\in \RV^k$ be such that $y_0\in Y_\eta$ and $g_\eta(y_0)=p$, and let also $F$ be the twisted box of $\chi$ containing $y_0$, $F'$ the $I$-twisted box of $\chi$ containing $y_0$. The map $\rv$ is constant on $F$, so $\rv_I$ is constant on $F'$, in particular $F'\subset Y$. Let us look at the image $g_\eta(F')$; we know that it is either a single point or a ball. If it is a single point, then $g_\eta(F)=g_\eta(F')=\{p\}$, and from the fact that $Q$ $1$-prepares this set we deduce that $p\in Q$, thus giving the result. So let us assume that this is a ball, which must then satisfy $\rad g_\eta(F') = \rad g_\eta(F)\cdot |I|$. We have $p\in B_1\cap g_\eta(F')$, so this intersection is nonempty, hence $B_1\subset g_\eta(F')$ or $g_\eta(F')\subset B_1$. Suppose by contradiction that $B_1\subset g_\eta(F')$; in that case, there are $y_1,y_2\in F'$ such that $g_\eta(y_1)=x, g_\eta(y_2)=x'$. In other words, $\widetilde f_\eta(y_1)=1, \widetilde f_\eta(y_2)=0$, contradicting the fact that $\widetilde f_\eta$ has property \condTtell\, on $F$ (since $\widetilde f_\eta$ only takes the values $0$ and $1$). So $g_\eta(F')\subsetneq B_1$ and $\rad g_\eta(F') < \rad B_1$. As a consequence, $\rad B_1 > \rad g_\eta(F) \cdot |I|$. If we let $\gamma=\mathrm{rad}_{\mathrm{op}}(g_\eta(F))$, this means $|x-x'|\notin \gamma\cdot |I|$. But, since $Q$ $1$-prepares $g_\eta(F)$, there exists $q\in Q$ such that $|x-q|\leq\gamma$, so indeed $|x-x'|\notin |x-q|\cdot |I|$.

Actually, we have established the following fact:

\begin{lem}
Let $\ell\in\bN^*$, and let $\cT$ be an $\ell$-hd-minimal theory. Let $K\models\cT$ and $I\subset\cO_K$ be a proper nontrivial $\emptyset$-definable ideal, and let $A\subset\RV_I$ with $\#A\leq\ell$. Then, for every $A$-definable subset $X\subset K$, there exists an $\emptyset$-definable pyramid $Q$ which $I$-prepares $X$.
\end{lem}
This lemma has a corollary:
\begin{cor}\label{cor_prep_ell}
Let $\ell\in\bN^*$, and let $\cT$ be an $\ell$-hd-minimal theory. Let $K\models\cT$ and $I\subset\cO_K$ be a proper nontrivial $\emptyset$-definable ideal. Let
\[W\subset K\times\RV^m\times\RV_I^\ell\]
be an $\emptyset$-definable set. Then there exists an $\emptyset$-definable pyramid $Q$ which $I$-prepares $W$.
\end{cor}
\begin{proof}
Clear by compactness.
\end{proof}
\medskip

\textbf{Step 2b.} We go back to the case where $f$ is any $A$-definable map, as well as to the notations of Step $1$. We take inspiration on Lemma \ref{lem_const_inj} to enlarge $Q$ into a pyramid with the property that $f$ is constant or injective on balls $I$-close to $Q$. First, the set $W_1\subset K$ of points $z$ such that $\dim f^{-1}(z)=1$ is $A$-definable and $0$-dimensional, by Theorem \ref{thm_dim}, so it $A$-definably maps into $\RV^m$ for some $m$. By Corollary \ref{cor_prep_ell}, there exists an $\emptyset$-definable pyramid $Q_1$ which $I$-prepares $f^{-1}(w)$ for all $w\in W_1$.

For $w\in W_0\coloneqq K\setminus W_1$, the fibre $f^{-1}(w)$ has dimension $0$ (or is empty), so it is contained in the support of an $(A\cup\{w\})$-definable pyramid. By Lemma \ref{lem_pyr_boules} and compactness, there exists an $A$-definable family of injective maps $(\pi_w:f^{-1}(w)\to\RV^m)_{w\in W_0}$, whence an $A$-definable injection $\iota:x\in X\mapsto (f(x),\pi_{f(x)}(x))\in K\times\RV^m$, where $X=f^{-1}(W_0)$. Let $Q_0$ be an $\emptyset$-definable pyramid which $I$-prepares the graph of $\iota$ (this exists, by Corollary \ref{cor_prep_ell}). For $x,x'\in X$ in the same ball $I$-close to $Q$, we have $\pi_{f(x)}(x) = \pi_{f(x')}(x')$. So, if $f(x)=f(x')$, we actually have $\iota(x)=\iota(x')$, thus $x=x'$. We just proved that $f$ is injective on the balls $I$-close to $Q_0$ contained in $X$ (and of course $Q_0$ $I$-prepares $X$).

Finally, if we enlarge $Q$ in such a way that it enlarges both $Q_0$ and $Q_1$, then $f$ is constant or injective on balls $I$-close to $Q$.
\medskip

\textbf{Step 3a.} Now, we show that $f$ has the $I$-valuative Jacobian property relative to $Q$. We start with the first item. So let $B$ be a ball $I$-close to $Q$. If $f$ is constant on $B$, there is nothing to do, so we assume that $f$ is injective on $B$. Let $x,x',x''\in B$ be pairwise distinct points, and let $\mu_1,\mu_2\in\Gamma_K^\times$ be such that
\[\begin{array}{rcl}
|f(x)-f(x')| &=& \mu_1\cdot |x-x'| \\
|f(x)-f(x'')| &=& \mu_2\cdot |x-x''|\,.
\end{array}\]
It is enough to check that $\mu_1=\mu_2$. So suppose by contradiction that $|x-x'|\geq |x-x''|$ and $\mu_1\neq\mu_2$. Let $B_1=B_\leq(x,|x-x'|)$ be the smallest ball containing $x$ and $x'$, and fix a point $y_0\in Y$. Since $f=f_{y_0}$ has the $1$-valuative Jacobian property relative to $P_{y_0}$ and this property does not hold on $B_1$, there exists $p\in P_{y_0}$ such that $p\in B_1$. Let $\eta\in\RV^k$ be such that $y_0\in Y_\eta$ and $g_\eta(y_0)=p$, and let $F$ (resp. $F'$) be the twisted box of $\chi$ containing $y_0$ (resp. the $I$-twisted box of $\chi$ containing $y_0$). We have $F'\subset Y$. The intersection $g_\eta(F')\cap B_1$ is nonempty, so, as $g_\eta(F')$ is a single point or a ball by property \condTtell, we have $B_1\subset g_\eta(F')$ or $g_\eta(F')\subsetneq B_1$. Suppose by contradiction that $B_1\subset g_\eta(F')$, and let
\[\begin{array}{c}
Z = g_\eta^{-1}(x)\cap F'\,, Z'= g_\eta^{-1}(x')\cap F'\,,\\
\widetilde Z = \widetilde f_\eta^{-1}(f(x))\cap F'\,, \widetilde Z' = \widetilde f_\eta^{-1}(f(x'))\cap F'\,.
\end{array}\]
We have $Z\subset \widetilde Z, Z'\subset \widetilde Z'$ and none of these sets is empty. By property \condTtell, the sets $g_\eta(F)$ and $\widetilde f_\eta(F)$ are open balls with respective radius $\mu_0$ and $\widetilde \mu_0$. Let $\lambda_0 = |x-x'|\cdot\mu_0^{-1}$ and $\widetilde\lambda_0 = |f(x)-f(x')|\cdot\widetilde\mu_0^{-1}$, so that
\[\mu_1 = \frac{\lambda_0}{\widetilde\lambda_0}\cdot\frac{\mu_0}{\widetilde\mu_0}\,.\]
We show that $\lambda_0=\widetilde\lambda_0$. Let $z\in Z$, and let $G$ be the $\lambda_0$-twisted box of $\chi$ containing $z$. By property \condTtell\, for $g_\eta$, we know that $g_\eta(G)$ is an open ball with radius $\lambda_0\cdot\mu_0 = |x-x'|$ containing $x$; so this is the largest open ball containing $x$ and disjoint from $x'$. In particular, $\lambda_0$ is the largest element in $\Gamma_K^\times$ such that for some (and for every) $z\in Z$, we have $Z'\cap G = \emptyset$ with $G$ as above. Similarly, $\widetilde \lambda_0$ is the largest element in $\Gamma_K^\times$ such that for some (and for every) $z\in \widetilde Z$, we have $\widetilde Z'\cap \widetilde G = \emptyset$, where $\widetilde G$ is the $\widetilde\lambda_0$-twisted box of $\chi$ containing $z$.

By the inclusions $Z\subset\widetilde Z, Z'\subset\widetilde Z'$, clearly $\lambda_0\geq \widetilde\lambda_0$. For the converse inequality, take $z\in Z$ and let $G$ be the $\lambda_0$-twisted box of $\chi$ containing $z$. Then $g_\eta(G)\subset B_<(x,|x-x'|)\subset B_1\subset g_\eta(F')$, and moreover $G\cap F'\neq\emptyset$, so $G\subset F'$. Now let us assume that $G$ contains an element $\widetilde z\in \widetilde Z'$. Then $g_\eta(\widetilde z)\in B_<(x,|x-x'|)$, so $g_\eta(\widetilde z)\neq x'$. But $\widetilde f_\eta(\widetilde z) = f(x')$, contradicting the injectivity of $f$ on $B$. So $G\cap \widetilde Z' = \emptyset$, whence $\lambda_0=\widetilde\lambda_0$. Finally, $\mu_1 = \frac{\mu_0}{\widetilde\mu_0}$.

But we could have reasoned in the same way with $x''$ instead of $x'$, so we also have $\mu_2=\frac{\mu_0}{\widetilde\mu_0}$, thus $\mu_1=\mu_2$, which is a contradiction. So $g_\eta(F')\subsetneq B_1$. The pyramid $Q$ $I$-prepares the ball $g_\eta(F')$, and we conclude as in Step 2a.
\medskip

\textbf{Step 3b.} Now we show the second part of the $I$-valuative Jacobian property. Let $B$ be a ball $I$-close to $Q$. If $f$ is constant on $B$, there is nothing to do, so let us assume that $f$ is injective on $B$, in which case we have shown that there exists $\nu_B\in\Gamma_K^\times$ such that $|f(x)-f(y)| = \nu_B\cdot |x-y|$ for every $x,y\in B$. Let $B'\subset B$ be a ball. For $x,y\in B'$, we have $|f(x)-f(y)|=\nu_B\cdot |x-y|\in\nu_B\cdot\rad B'$, so $f(B')$ is contained in a ball $B_1$ with radius $\nu_B\cdot\rad B'$.

Conversely, let $z\in B_1$. Suppose towards a contradiction that $f(B')$ is not a ball, and fix $y_0\in Y$. Since $f=f_{y_0}$ has the $1$-Jacobian property on balls disjoint from $P_{y_0}$, necessarily the intersection $P_{y_0}\cap B'$ is nonempty; let $p$ be a point in this intersection, and let $\eta\in\RV^k$ be such that $p=g_\eta(y_0)$. Let $J\subset I$ be the ideal fo which $B'$ is $J$-close to $Q$, and let $G\subset K^\ell$ be the $J$-twisted box of $\chi$ containing $y_0$. By choice of $Q$, property \condTtell for $g_\eta$ implies that $g_\eta(G)=B'$. Moreover $G$ is contained in $Y$, because $J\subset I$ and $\rv$ is constant on the twisted boxes of $\chi$. So $\widetilde f_\eta=f\circ g_\eta$ on $G$, which in turn implies that $f(B') = f(g_\eta(G)) = \widetilde f_\eta(G)$, which is a ball by property \condTtell for $\widetilde f_\eta$.

This concludes the proof of the case $r=\ell$.
\medskip

\textbf{Step 4.} We assume $r>\ell$. Let us write $A=A'\cup\{\xi\}$ with $\#A'\leq r-1$ and $\xi=\xi_r$. Also let $I=I_r, J=I_1\cdot I_{\ell+1}\dots I_{r-1}$, and we build an $\emptyset$-definable pyramid $Q$ such that $f$ has the $IJ$-valuative Jacobian property relative to $Q$. We see $f$ as a member of an $A'$-definable family $(f_y)_{y\in K}$ of maps $K\to K$, with $f_y=f$ for every $y\in Y\coloneqq\rv_I^{-1}(\xi)$. By induction, for every $y\in K$, there exists a $y$-definable pyramid $P_y$ relative to which $f_y$ has the $J$-valuative Jacobian property. By compactness, we assume that the family $(P_y)_{y\in K}$ is $\emptyset$-definable, then we apply Lemma \ref{lem_cond_geo_fam} to get an $\emptyset$-definable family of maps $(g_\eta:Y_\eta\to K)_{\eta\in\RV^k}$, for some natural number $l$, with $Y_\eta\subset K$ and
\[\bigcup_{y\in K}\{y\}\times P_y = \bigcup_{\eta\in\RV^k}\{(y,g_\eta(y)):y\in Y_\eta\}\,.\]
Then we find an $\emptyset$-definable pyramid $P$ with the following properties, for every $\eta\in\RV^k$:
\begin{enumerate}
\item $P$ $1$-prepares $Y_\eta$;
\item $g_\eta$ satisfies the $1$-valuative Jacobian property relative to $P$;
\item $\widetilde f_\eta:y\in Y_\eta\mapsto f_y(g_\eta(y))\in K$ satisfies the $1$-valuative Jacobian property relative to $P$.
\end{enumerate}
In addition to that, we require that $0\in P$. If $Y\cap P\neq\emptyset$, then $f$ is $A'\cup\RV$-definable, say $A'\cup\{\zeta\}$-definable with $\zeta\in\RV^k$ by compactness. Adding $\xi$ to the parameters, we are brought back to the case $r-1$ and may later get rid of the parameter $\xi$ in the definition of the pyramid by using $0$-hd-minimality. So we assume that $Y\cap P=\emptyset$ and we denote by $F$ the ball $1$-close to $P$ containing $Y$. Let $Q$ be an $\emptyset$-definable pyramid which $\mathfrak I$-prepares the sets $g_\eta(B)$, for $\eta\in\RV^k$ and $B$ running over the balls $\mathfrak I$-close to $P$, for every $\mathfrak I\in\{\fm,I,IJ\}$ (or point of $P$) -- such a $Q$ exists by applying Corollary \ref{cor_prep_ell} to the case $\ell=1$, since the balls $\mathfrak I$-close to $Q$ are indexed by $\RV^m\times\RV_{\mathfrak I}$ for some $m\in\bN$, in the same way as in     Remark \ref{rmk_boule_lambda_proche}. Let us show that $Q$ is the pyramid we wanted.

Let $B$ be a ball $IJ$-close to $Q$. Suppose first that, for every $\eta\in\RV^k$, we have $B\cap g_\eta(Y)=\emptyset$. Let $\eta\in\RV^k, y_0\in Y, x,x'\in B$. By assumption, since $g_\eta(Y)$ is a ball or a single point,
\[\rad g_\eta(Y) < |x-g_\eta(y_0)|\,.\]
In other words,
\[|x-g_\eta(y_0)| \notin \rad g_\eta(Y) = \mathrm{rad}_{\mathrm{op}}(g_\eta(F))\cdot |I|\,,\]
by applying the $1$-valuative Jacobian property to $g_\eta$. By construction, $Q$ $1$-prepares $g_\eta(F)$, so there exists $q\in Q$ such that $|q-g_\eta(y_0)|\leq \mathrm{rad}_{\mathrm{op}}(g_\eta(F))$, whence $|x-g_\eta(y_0)|\notin |q-g_\eta(y_0)|\cdot |I|$.
By ultrametric triangle inequality, we have $|x-q|\leq \max\{|x-g_\eta(y_0)|, |q-g_\eta(y_0)|\}$, so for $\lambda\in |I|$ we deduce that $\lambda\cdot |x-q| \leq |x-g_\eta(y_0)|$. But $x$ and $x'$ are in the same ball $IJ$-close to $Q$, so $|x-x'|\in |x-q|\cdot |IJ|$. Let $\lambda\in |I|$ be such that $|x-x'|\in |x-q|\cdot\lambda\cdot |J|$, then we find that $|x-x'|\in |x-g_\eta(y_0)|\cdot |J|$, so actually $x$ and $x'$ are in the same ball $J$-close to $g_\eta(y_0)$. As this holds for every $\eta\in\RV^k$, we have actually shown that $x$ and $x'$ are in the same ball $J$-close to $P_{y_0}$, which implies that $B$ is contained in a ball $J$-close to $P_{y_0}$. By our choice of $P_{y_0}$, the map $f$ has the valuative Jacobian property on this ball.
\medskip

Now we assume that there is $\eta\in\RV^k$ such that $B\cap g_\eta(Y)\neq\emptyset$. Take $y_0\in Y$ such that $g_\eta(y_0)\in B$. Let $Y'\subset Y$ be the ball $IJ$-close to $P$ containing $y_0$. Since $g_\eta(Y')$ is $IJ$-prepared by $Q$, we have $B\subset g_\eta(Y')$. By our choice of $P$, the map $g_\eta$ satisfies the valuative Jacobian property on $F$, thus on $Y'$, and it must be injective of $Y'$ (as $g_\eta(Y')$ is not reduced to a single point). The map $\widetilde f_\eta$ also has the valuative Jacobian property on $Y'$. So let $\mu\in\Gamma_K^\times, \nu\in\Gamma_K$ be such that, for every $y_1,y_2\in Y'$, we have
\[\begin{array}{c}
|g_\eta(y_1)-g_\eta(y_2)| = \mu\cdot |y_1-y_2|\,,\\
|\widetilde f_\eta(y_1) - \widetilde f_\eta(y_2)| = \nu\cdot |y_1-y_2|\,.
\end{array}\]
For $x_1,x_2\in B$, there are $y_1,y_2\in Y'$ such that $g_\eta(y_1)=x_1,g_\eta(y_2)=x_2$. Then $\widetilde f_\eta(y_1)=f(x_1), \widetilde f_\eta(y_2)=f(x_2)$. As a consequence,
\[|f(x_1)-f(x_2)| = \nu\cdot\mu^{-1}\cdot |x_1-x_2|\,,\]
proving the first part of the valuative Jacobian property. From that we deduce the second exactly as in the case $r=\ell$.
\end{proof}

\begin{cor}\label{cor_val_gross}
Let $\cT$ be an $\ell$-hd-minimal theory, with dense value group and residue characteristic zero, in a language $\cL$. Let $K\models\cT$ and let $|\cdot|_c$ be a nontrivial valuation on $K$, which we assume to be a coarsening of $|\cdot|$. Denote by $\cO_{K,c}$ the valuation ring of $K$ for $|\cdot|$, and let $\cL_c=\cL\cup\{\cO_{K,c}\}$ be the expansion of $\cL$ by a predicate for $\cO_{K,c}$.

Then $\Th_{\cL_c}(K)$ is $\ell$-hd-minimal, in the sense that it satisfies Definition \ref{def_hd_min} (except possibly for the density assumption on the value group).
\end{cor}
\begin{proof}
Let $N\models\Th_{\cL_c}(K)$, $A\subset N, \lambda\in\Gamma_{N,c}^\times, A'\subset\RV_\lambda$ with $\#A'\leq\ell$ and $X\subset N$ an $\cL_c(A\cup\RV_c(N)\cup A')$-definable set. Up to adding parameters and taking an $\RV$-expansion (which preserves $\ell$-hd-minimality, by Lemma \ref{lem_ajout_cst} and Theorem \ref{thm_resp_ell}), we may assume that $A=\emptyset$ and $|\cdot|_c$ is $\cL(\emptyset)$-definable, and in particular that $\cL_c=\cL$.

Lt $I=B_<^c(0\lambda)=\{x\in N:|x|_c<\lambda\}$. We apply Theorem \ref{thm_prep_ell_avance} to $I_1=\dots=I_\ell=I$, and to $f$ the characteristic function of the set $X$, which shows that there exists an $\emptyset$-definable pyramid $P$ such that $f$ satisfies the $I$-valuative Jacobian property relative to $P$. Equivalently, $X$ is $I$-prepared by $P$. Moreover, $P$ is also a pyramid for the valuation $|\cdot|_c$, so $X$ is $\lambda$-prepared by the pyramid $P$ in the sense of $|\cdot|_c$.
\end{proof}

\section{Examples}\label{sec_exemples}
\subsection{A general criterion}\label{ssec_critere}
In this sections, we state a theorem which is our main method for proving that a given theory is$\ell$-hd-minimal.

\begin{thm}\label{thm_critere_hd}
Let $\cL$ be a two-sorted language with sorts $(K,\RV)$, containing the language of valued fields $\cL_{val}$, and let $\cT$ be an $\cL$-theory whose models are valued fields with residue characteristic zero and dense value group. We assume that $\cT$ is $\ell$-hd-minimal for some $\ell\in\bN^*\cup\{\omega\}$.

Let $\cL'=\cL\cup\{\sigma\}$ be an expansion of $\cL$ by a function symbol $\sigma:R\to K$, with $R\subset\RV$ an $\cL(\emptyset)$-definable set. Let $\cT'$ be a $\cL'$-theory extending $\cT$. We make the following assumptions:
\begin{enumerate}
\item $\cT'\models\rv\circ\sigma = \mathrm{id}_{R}$;
\item for every $M,N\models\cT'$ such that $N$ is $(|M|+|\cT'|)^+$-saturated, for every sub-$\cL'$-structure $A\subset M\cup\RV(M)$, if $f:A\to N\cup\RV(N)$ is a partial $\cL'$-embedding which is moreover $\cL$-elementary, then for every $\cL$-elementary embedding $g:A\cup\RV(M)\to N\cup\RV(N)$ extending $f$, we can extend $g$ to the entire $M$ as a $\cL'$-elementary embedding;
\item for every $\cL'$-definable set $X\subset K\times R^n$ such that, for every $y\in R^n$, the fibre $X_y=\{x\in K:(x,y)\in X\}$ is $\cL$-definable and zero-dimensional, the image of the projection $X\to K$ does not contain any ball.
\end{enumerate}
Then $\cT'$ is $\ell$-hd-minimal, and moreover the structure induced on $\RV$ by $\cT'$ is the same as the structure induced by $\cT$: whenever $K\models\cT'$ and $A\subset K$ are such that $\dcl_{K,\cL'}(A)=A$, the $cL'(A)$-definable subsets of $\RV^n$ are already $\cL(A)$-definable.
\end{thm}

\begin{rmk}\label{rmk_critere}
\begin{enumerate}
\item We asked for $\sigma$ to be a section; actually, what we are interested in is that there should exists an $\cL(\emptyset)$-definable map $f:K\to\RV$ such that $f\circ\sigma=\mathrm{id}$ (this is used in proving the existence of $R$-partitions, see Lemma \ref{lem_RV_part}).

\item In proving the theorem, we can make the assumption that $R$ has at least two $\cL(\emptyset)$-definable points. Indeed, this can easily be achieved by adding $0,1$ to $R$, and setting $\sigma(0)=0,\sigma(1)=1$ if they are not already defined.

\item A very similar statement will hold without any density or residue characteristic assumption. We shall apply this statement to Henselian valued fields with or without analytic structure to show that such a field enriched with a section of $\Gamma$, $\Kb$ or $\RV$ (with the natural compatibilities to sum and product) is $\omega$-hd-minimal. In order not to deal twice with the same examples, we postpone these to the sequel.

\item When $\cT$ is $\ell$-h-minimal, the third condition is superfluous. Actually, this holds whenever models of $\cT$ have immediate spherically complete elementary extensions, which holds as soon as $\cT$ is $0$-h-minimal by \cite{bradley-williams_spherically_2023}. Indeed, let $N\models\cT$ be a saturated model which is an $\cL$-elementary extension of the field $K$ from the theorem. By saturation, $N$ can be endowed with a map $\sigma:R(N)\to N$ in such a way that $K\prec_{\cL'} N$. Let $M$ be an immediate spherically complete elementary extension of $N$. Then, by relative quantifier elimination from Lemma \ref{lem_RV_part}, $N\prec_{\cL'}M$. Let $X\subset N\times R^n$ be $\cL'$-definable and such that, for every $y\in R^n$, the fibre $X_y$ is $\cL$-definable and $0$-dimensional. Then the same holds in $M$. Since $M$ is spherically complete, one has $\mathrm{Card}(\RV(M))<\mathrm{Card}(M)$; since every fibre $X_y$ embeds into $\RV(M)$, we deduce $\mathrm{Card}(X(M))<\mathrm{Card}(M)$, proving that the image of the projection $X\to M$ cannot contain a ball. Since this is an elementary statement, it also holds for the image $X\to N$, proving the third condition.
\end{enumerate}
\end{rmk}

The proof is quite long and involves several steps. First we recall the notion of $R$-partition from \cite{yin_integration_2013} and \cite{pige_kontsevich-zagier_2026}:

\begin{dfn}
Let $K\models\cT'$ and let $X\subset K^n\times \RV^ k$ be an $\cL'(A)$-definable set, with $A\subset K\cup\RV(K)$ a set of parameters. An $A$-definable $R$-partition of $X$ (relative to $\cT$) is the datum of an $\cL'(A)$-definable map $\chi:X\to Y, Y\subset K^d$, such that:
\begin{enumerate}
\item for every $y\in Y$, the fibre $\chi^{-1}(y)$ is $\cL(A\cup\{y\})$-definable;
\item there exists $k\in\bN$ and an injective $\cL'(A)$-definable map $\iota:Y\to R^k$.
\end{enumerate}
If such $R$-partitions exist for every model $K$, every set of parameters $A$ and every definable set $X$, we say that $\cT'$ \emph{has $R$-partitions} (relative to $\cT$).
\end{dfn}

\begin{lem}\label{lem_RV_part}
Under the hypotheses of Theorem \ref{thm_critere_hd}, the theory $\cT'$ enjoys the following properties:
\begin{enumerate}
\item (relative quantifier elimination) every $\cL'$-formula is equivalent modulo $\cT'$ to a boolean combination of $\cL$-formulas and quantifier-free $\cL'$-formulas;
\item ($\RV$-minimality) for every $K\models\cT'$ and $A\subset K$ such that $\dcl_{K,\cL'}(A)=A$, any $\cL'(A)$-definable subset of $\RV^n$ is already $\cL(A)$-definable;
\item ($R$-partitions) the theory $\cT'$ has $R$-partitions relative to $\cT$.
\end{enumerate}
\end{lem}
\begin{proof}
Let us start with $\RV$-minimality. Let $K\models\cT'$, $A\subset K$ be such that $\dcl_{K,\cL'}(A)=A$ and $X\subset\RV^n$ an $\cL'(A)$-definable set. Let $N$ be a saturated $\cL'$-elementary extension of $K$, and denote by $f:A\to N$ the $\cL'$-elementary embedding given by the inclusion. $N$ is saturated in the language $\cL'$, hence also in the language $\cL$, so it is also $\cL$-homogeneous. In particular, in order to show that $X$ is $\cL(A)$-definable, it is enough to check that, for every $\tau\in\Aut_{\cL(A)}(N)$, we have $\tau(X(N))=X(N)$. So let $\tau$ be an $\cL$-automorphism of $N$ fixing $A$ pointwise, and let $g$ be the composition of the inclusion $A\cup\RV(K)\to N\cup\RV(N)$ with $\tau$. This is a partial $\cL$-elementary embedding which extends to $\RV(K)$ the partial $\cL'$-embedding $f$, so by assumption $g$ is $\cL'$-elementary. So $g(X(K))\subset X(N)$, proving the result.

Now we show relative quantifier elimination; to do so, we adapt the semantic criterion of quantifier elimination. Let $X\subset K^n \times \RV^k$ be an $\cL'(\emptyset)$-definable set. Let $K\models\cT'$ be a model, and suppose by contradiction that there are $x\in X, y\in (K^n\times \RV^k)\setminus X$ with the same type over the Boolean algebra generated by $\cL$-formulas and quantifier-free $\cL'$-formulas. Let $K\prec_{\cL'} N$ be an elementary extension, with $N$ a $(|K|+|\cT'|)^+$-saturated model. Denote by $A$ the $\cL'$-substructure generated by $x$, and let $f:A\to N$ be the partial $\cL'$-embedding given by $f(x)=y$; by assumption this is $\cL$-elementary. By the assumptions of Theorem \ref{thm_critere_hd}, the map $f$ is actually $\cL'$-elementary, so $f$ preserves $X$, which is a contradiction. So belonging to $X$ only depends on the type over the Boolean algebra generated by $\cL$-formulas and quantifier-free $\cL'$-formulas. Furthermore, in this algebra, this is a closed and open condition, by using compactness and the restriction map from the space of $\cL'$-types. This is what we wanted.

Finally, let us show the existence of $R$-partitions; by relative quantifier elimination, we just have to do it for boolean combinations of $\cL(A)$-formulas and quantifier-free $\cL'(A)$-formulas. Moreover, givien $R$-partitions for two sets $X_1,X_2\subset K^n\times \RV^k$ as well as for their complements, we can immediately deduce $R$-partitions for $X_1\cap X_2, X_1\cup X_2$. Consequently, it is enough to deal with the case of a set defined by an $\cL(A)$-formula or by a quantifier-free $\cL'(A)$-formula. The first case is trivial: take $Y$ to be a single point. Now let us deal with the case where $X$ is a set defined by a quantifier-free $\cL'(A)$-formula. Let $\varphi(x)$ be this formula, and let $t_1,\dots,t_s:K^n\times \RV^k\to K$ be the terms occurring in $\varphi(x)$ and starting by $\sigma$; we write $t_i=\sigma(t'_i)$ with $t'_i$ an $\cL'(A)$-term. Let $\Gamma_i=\{(x,t'_i(x)):x\in K^n\times \RV^k\}$; by induction on the structure of formulas, we may assume that $\Gamma_i$ has an $A$-definable $R$-partition $\chi_i:\Gamma_i\to Z_i$. Considering the choice of $\cL'$, there exists an $\cL(A)$-formula $\varphi'(x,y_1,\dots,y_s)$ such that $\varphi(x)$ is equivalent to $\varphi'(x,t_1(x),\dots,t_s(x))$. Let $Y_0$ be the product of the images of $t_i, 1\leq i\leq s$, and let $\chi$ be the map
\[x\in X\mapsto (t_1(x),\dots,t_s(x), \chi_1(x,t'_1(x)), \dots, \chi_s(x,t'_s(x)))\in Y_0\times Z_1\times\dots\times Z_s\eqqcolon Y\,;\]
certainly $Y$ maps into some Cartesian power of $R$. Moreover, for $(y,z)\in Y$, we have \[\chi^{-1}(y,z) = \{x\in X:\cT\models\varphi'(x,y)\wedge \bigwedge_{i=1}^s [(t'_i(x) = \rv(y_i)\wedge (\chi_i(x,\rv(y_i))=z_i)]\}\,.\]
While the condition $t'_i(x) = \rv(y_i)$ is in general not $\cL(A\cup\{y,z\})$-definable, the condition $(t'_i(x) = \rv(y_i)\wedge (\chi_i(x,\rv(y_i))=z_i)$ can be written as $(x,\rv(y_i))\in\chi_i^{-1}(z_i)$, and that condition is $\cL(A\cup\{y,z\})$-definable. Hence the fibre $\chi^{-1}(y,z)$ is $\cL(A\cup\{y,z\})$-definable, as required.
\end{proof}
\begin{rmk}
We used nothing about the theory $\cT$.
\end{rmk}

\begin{lem}\label{lem_crit_dim}
There exists a dimension theory in the sense of van den Dries \cite{dries_dimension_1989} for $\cL'$-definable sets, defined by the following property: for every $\cL'$-definable set (with parameters) $X$, if $\chi:X\to Y$ is an $R$-partition of $X$, then
\[\dim X = \max_{y\in Y}\dim\chi^{-1}(y)\,.\]
\end{lem}
\begin{proof}
Recall from \cite[Definition 6.0.3]{pige_kontsevich-zagier_2026} that an $R$-covering of a definable set $X$ is an $\cL'$-definable family $(Z_y)_{y\in Y}$ such that $X=\bigcup_{y\in Y}Z_y$, that for every $y\in Y$ $Z_y$ is $\cL(y)$-definable and that $Y$ $\cL'$-definably maps into $R^m$ for some $m$. By \cite[Proposition 6.0.4]{pige_kontsevich-zagier_2026}, it is enough to check that, for every $\cL$-definable set $X$ and every $R$-covering $(Z_y)_{y\in Y}$ of $X$, we have $\dim X=\max_{y\in Y}\dim Z_y$. So fix such $X,(Z_y)_{y\in Y}$. Clearly for every $y\in Y$ we have $\dim Z_y\leq \dim X$; we show the converse inequality. To do so, we prove the following three facts:
\begin{enumerate}
\item the $\cL'$-algebraic closure in $K$ relative to $\RV$ has the exchange property, meaning that if $a,c\in K, b\in K^n$ are such that $c\in\acl_{\cL'}(\{a,b\}\cup\RV)\setminus\acl_{\cL'}(\{b\}\cup\RV)$, then $a\in\acl_{\cL'}(\{b,c\}\cup\RV)$;
\item if $K$ is saturated enough, then for every product of balls $B=B_1\times\dots \times B_n\subset K^n$ there exists $b\in B$ which is $\cL'$-algebraically independent over $\RV$;
\item the $\acl$-dimension deduced from this coincides with $\cT$-dimension for $\cL$-definable sets.
\end{enumerate}
We start with the first fact. Let $X\subset K\times K$ be an $\cL'(\{b\}\cup\RV)$-definable set such that $(a,c)\in X$ and that the projection to the first coordinate has finite fibres, with uniformly bounded cardinality. Let $\chi:X\to Y$ be a $\{b\}\cup\RV$-definable $R$-partition of $X$, and let $d=\chi(a,c)$. Since there is an $\cL'(\{b\}\cup\RV)$-definable injection of $Y$ into a Cartesian power of $\RV$, we have $d\in\acl_{\cL'}(\{b\}\cup\RV)$. Moreover, as the fibre $\chi^{-1}(d)$ is $\cL(\{b,d\}\cup\RV)$-definable, we actually have $c\in\acl_{\cL}(\{a,b,d\}\cup\RV)\setminus\acl_{\cL}(\{b,d\}\cup\RV)$, so by $1$-hd-minimal exchange property (Lemma \ref{lem_acl_echange}) we have $a\in\acl_{\cL}(\{b,c,d\}\cup\RV)$, hence $a\in\acl_{\cL'}(\{b,c\}\cup\RV)$.

Now let us prove the second one. By induction on $n$, and up to adding constants to the language, we may assume $n=1$. Suppose by contradiction that $B\subset\acl_{\cL'}(\RV)$. By compactness, there is a finite number of sets $X_i\subset K\times\RV^{n_i}$, $1\leq i\leq m$, such that each of the projections $X_i\to \RV^{n_i}$ has finite  fibres and that, if we let $Y_i$ be the image of the projections $X_i\to K$, then $B\subset\bigcup_{i=1}^m Y_i$. By compactness again, we may assume that the projections $X_i\to \RV^{n_i}$ have fibres with at most $N$ elements, for a natural number $N\in\bN$. By taking $X=\bigsqcup_{i=1}^n X_i$, we reduce to $m=1$. Let $\chi:X\to Y$ be an $R$-partition, and let $\iota:Y\to R^m$ be an $\cL'$-definable injection. For $y\in Y$, the fibre $\chi^{-1}(y)\subset K\times\RV^k$ is $\cL$-definable and projects to $\RV^k$ with finite fibres, so $\dim \chi^{-1}(y)=0$. Denote by $Z_y\subset K$ the image of $\chi^{-1}(y)$ in $K$ under the projection to the first coordinate; by $0$-hd-minimality, $Z_y$ is contained in the support of an $\cL(y)$-definable pyramid $P_y$. By compactness we may assume that the family $(P_y)_{y\in Y}$ is $\cL'(\emptyset)$-definable. Now let $P = \bigsqcup_{y\in Y}P_y\times\{y\}\subset K\times Y$, which is $\cL'(\emptyset)$-definable; every fibre is $\cL$-definable and $0$-dimensional. But the ball $B$ is contained in the image of its projection to $K$, which is a contradiction.

Let us deal with the third fact. Let $X$ be an $\cL(a)$-definable set, for some $a$, and let $d$ be the dimension of $X$ in the sense of $\cT$. Then there is a coordinate projection $X\to K^d$ whose image contains a product of balls $B$; let $b\in B$ be algebraically independent on $\{a\}\cup\RV$, and let $x\in X$ lifting $b$. Clearly $x$ has $\acl$-rank at least $d$ for $\cT'$, so $X$ has $\acl$-dimension at least $d$. Conversely, let $\delta$ be the $\acl$-dimension of $X$ (for $\cT'$) and let $x\in X$ have $\acl$-rank $\delta$ for $\cT'$. Since the $\cL$-algebraic closure relative to $\RV$ is contained in the $\cL'$-algebraic closure relative to $\RV$, certainly $x$ has $\acl$-rank at least $\delta$ for $\cT$, and $\delta\leq d$. This proves the equality.

Finally we show the result. Let $x\in X$ have maximal $\acl$-rank for $\cT'$, and let $y\in Y$ be such that $x\in Z_y$. Then $Z_y$ has dimension at least the $\acl$-rank of $x$ (since $y\in\acl_{\cL'}(\RV)$), so indeed $\dim Z_y\geq\dim X$.
\end{proof}

\begin{lem}\label{lem_crit_pyr}
Let $K\models\cT'$ and $A\subset K\cup\RV(K)$ be some set of parameters. Let $X\subset K$ be an $\cL'(A)$-definable set of dimension $0$. Then there exists an $\cL'(A)$-definable pyramid $P$ such that $X\subset P$.
\end{lem}
\begin{proof}
We prove the more general following result: for every $\cL'(A)$-definable set $X\subset K$, there exists an $\cL'(A)$-definable pyramid $P$ such that $P$ $1$-prepares $X$. To do so, let us notice that this property is stable under boolean combination; hence, by relative quantifier elimination from Lemma \ref{lem_RV_part}, it is enough to deal with the the cases in which $X$ is $\cL(A)$-definable or $X$ defined by a quantifier-free $\cL'(A)$-formula. The first case is obvious, by $\ell$-hd-minimality of $\cT$; so let $\varphi(x)$ be a quantifier-free $\cL'(A)$-formula. Let $t_1(x),\dots,t_n(x)$ be the terms starting with $\sigma$ appearing in $\varphi(x)$. Then there is an $\cL(A)$-formula $\varphi'(x,y_1,\dots,y_n)$ such that
\[\models \varphi(x) \leftrightarrow \varphi'(x,t_1(x),\dots, t_n(x))\,,\]
by our choice of $\cL'$. Let $Y\subset K^{n+1}$ be the $\cL(A)$-definable set defined by $\varphi'$; by $\ell$-hd-minimality, there is an $\cL(A)$-definable cell decomposition $\chi:K^{n+1}\to\RV^k$ of $Y$, so there is an $\cL(A)$-definable set $R\subset \RV^k$ such that
\[\cT\models\varphi'(x,y) \leftrightarrow \chi(x,y)\in R\,.\]

\begin{fact}
For every $\cL'(A)$-term $\tau:K\to \RV^k$ with $k$ a natural number, there is an $\cL'(A)$-definable pyramid $P$ such that $\tau$ is constant on every ball $1$-close to $P$.
\end{fact}
This concludes the proof by applying it to $x\in K\mapsto \chi(x,t_1(x),\dots, t_n(x))$: the pyramid $P$ given by the fact has the desired properties.

So let us prove this fact. We call \emph{width} of $\tau$ the number of occurrences of $\sigma$ in $\tau$; in particular, $\tau$ has width $0$ if and only if it is an $\cL(A)$-term. The proof goes by induction on the width. If $\tau$ has width zero, since it is an $\cL(A)$-term, this follows at once from $\ell$-hd-minimality. So let us assume that $\tau$ has width $n>0$ and that we already dealt with terms of width at most $n-1$ (with every set of parameters). Write $\tau(x) = \tau'(x,\sigma(t(x)))$ with $\tau':K\times K\to \RV^k$ an $\cL'(A)$-term of width $n-1$ and $t:K\to \RV$ an $\cL(A)$-term. By $\ell$-hd-minimality of $\cT$, there is an $A$-definable pyramid $P_0$ such that $t$ is constant on balls $1$-close to $P_0$. Then let $B$ be such a ball; by compactness, it suffices to show that there is a pyramid $Q_B$, definable in $\cL'$ with parameters $A$ and the canonical parameter for $B$, such that $\tau$ is constant on the balls disjoint from $Q_B$ and contained in $B$. Indeed, we can then apply item \ref{item_lem_constr_pyr_4} of Lemma \ref{lem_constr_pyr} to $P_0$ and the family $(Q_B\cap B)_B$, which will give $P$. Let $a_B$ be the value of $\sigma(t(x))$ on $B$, and apply the induction hypothesis to $\tau'(x,a_B)$, which is an $\cL'(A\cup\{a_B\})$-term of width $n-1$. Then we obtain the pyramid $Q_B$ we were looking for.
\end{proof}

\begin{proof}[Proof of Theorem \ref{thm_critere_hd}]
We use the geometric criterion of $\ell$-hd-minimality of Theorem \ref{thm_cond_geo}.

Let $K\models \cT'$ be a model and let $A\subset K\cup\RV(K)$ be a set of parameters. Let $f:K\to K$ be an $\cL'(A)$-definable map.

Let $Y\subset K$ be the set of $y\in K$ such that $f^{-1}(y)$ contains a ball. Let $\Gamma_f\subset K\times K$ be the graph of $f$, and let $\chi:\Gamma_f\to Z$ be an $A$-definable $R$-partition of $\Gamma_f$. It induces an $R$-partition $\chi\circ\iota:K\to Z$ of $K$, with $\iota:K\to\Gamma_f$ the canonical injection. For $z\in Z$, the restriction of $f$ to $(\chi\circ\iota)^{-1}(z)$ is an $\cL(A\cup\{z\})$-definable map which we denote by $f_z$; let also $Y_z$ be the set of $y\in Y$ such that $f_z^{-1}(y)$ contains a ball. Then for every $y\in K$, we have
\[\begin{array}{rcl}
y\in Y &\iff & f^{-1}(y)\text{ contains a ball} \\
&\iff& \dim f^{-1}(y) = 1 \\
&\iff& (\exists z\in Z)\dim f_z^{-1}(y)=1 \\
&\iff& (\exists z\in Z) y\in Y_z\,.
\end{array}\]
So $Y=\bigcup_{z\in Z}Y_z$. But by $1$-hd-minimality of $\cT$ we know that $\dim Y_z=0$ for every $z\in Z$, so $\dim Y=0$. By Lemma \ref{lem_crit_pyr}, the set $Y$ is contained in the support of an $\cL'(A)$-definable pyramid, proving condition \condD.

Now we show condition \condTell. Let $f:K^\ell\to K$ and $\psi:K^\ell\to\RV^m$ be $\cL'(A)$-definable maps. Let $W=\{(a,f(a),\psi(a)):a\in K^\ell\}$, which is an $\cL'(A)$-definable set, and let $\chi:W\to Y$ be an $A$-definable $R$-partition of $W$, as well as $\iota:Y\to\RV^k$ an $A$-definable injection. For $y\in Y$, the fibre $\chi^{-1}(y)$ is $\cL(A\cup\{y\})$-definable. Hence $\chi$ defines a partition $(X_y)_{y\in Y}$ of $K^\ell$, so that $f_y=f_{|X_y}, \psi_y=\psi_{|X_y}$ are $\cL(Ay)$-definable. By $\ell$-hd-minimality of $\Th_\cL(K)$, there exists $\tau_y:X_y\to \RV^h$ an $\cL(Ay)$-definable cell decomposition which satisfies condition \condTell. By compactness, we may assume that $(\tau_y)_{y\in Y}$ is $\cL(A)$-definable; by gluing, we get an $\cL'(A)$-definable cell decomposition of $K^\ell$ which satisfies condition \condTell\, relative to $f$ and $\psi$.
\end{proof}

\subsection{\texorpdfstring{$\cT_\omin$}{T}-convex valued fields}\label{ssec_Tconv}
\begin{prop}\label{prop_hd_conv}
Let $\cL_\omin$ be a one-sorted language containing the language of ordered fields, and let $\cT_\omin$ be a complete $\cL_\omin$-theory whose models are power bounded o-minimal real closed fields.

Let $\cL = \cL_\omin\cup\{\Kb,\st\}$, where $\Kb$ is a unary predicate and $\st$ a function symbol $K\to K$. Then let $\cT$ be the $\cL$-theory of tame pairs, defines by the following axioms \cite[§5]{van_den_dries_t-convexity_1995}:
\begin{enumerate}
\item $K\models\cT_\omin$;
\item $\Kb\models\cT_\omin$;
\item the convex hull of $\Kb$, defined as $\cO=\{x\in K:\exists y,z\in\Kb, x\in [y,z]\}$, is distinct from $K$;
\item for every $x\in\cO$, we have $\st(x)\in\Kb$ and $|x-\st(x)|<y$ for every $y\in\Kb_{>0}$;
\item for every $x\notin\cO$, we have $\st(x)=0$.
\end{enumerate}
Then $\cO$ is a valuation ring, and for this valuation the theory $\cT$ is $1$-hd-minimal.
\end{prop}
\begin{proof}
Up to expanding $\cL_\omin$, we assume that $\cT_\omin$ has quantifier elimination and is universally axiomatisable. Then by van den Dries and Lewenberg \cite[Theorem 5.9 and Corollary 5.10]{van_den_dries_t-convexity_1995} $\cT$ is complete and has quantifier elimination. To prove $1$-hd-minimality, we still have to extend this fact to the two-sorted theory $(K,\RV)$, analogously to Yin's work in the $\cT_\omin$-convex case \cite[§2.3]{yin_generalized_2017}.

To do so, let us introduce a new language $\cL_\RV$: this is the two-sorted language $(K,\RV)$ with symbols $\cL_\omin$ on $K$, $\{0,1,\mid,\leq,\times,\empty^{-1},\}$ on $\RV$, and two functions $\rv:K\to\RV,\sigma:\RV\to K$. We also introduce the theory $\cT_\RV$ given by the following axioms:
\begin{enumerate}
\item $K\models\cT_\omin$;
\item $(K,\RV)$ is a nontrivial valued field with valuation ring $\cO=\{y\in K:1\mid\rv(y)\}$, with the natural interpretation of the symbols $0,1,\times,\empty^{-1},\mid,\rv$;
\item for $x,y\in K$, we have $x\leq y \iff \rv(x)\leq \rv(y)$;
\item the map $\sigma:\RV\to K$ is a section of the residue field whose image is a model of $\cT_\omin$, and cancels outside of the residue field.
\end{enumerate}
We may let $\st=\sigma\circ\rv$ and denote by $\Kb$ the image of $\sigma$. By doing so, clearly $\cT$ and $\cT_\RV$ are biinterpretable: $\cT$ is the $\cL$-reduct of $\cT_\RV$, and every model of $\cT$ naturally gives rise to a model of $\cT_\RV$ by taking the associated two-sorted structure. Denote by $\cL_\RV^0 = \cL_\RV\setminus\{\sigma\}$ and let $\cT_\RV^0$ the $\cL_\RV^0$-reduct of $\cT_\RV$; by \cite[Theorem 6.3.4]{cluckers_hensel_2022} the theory $\cT_\RV^0$ is $1$-h-minimal, and by \cite[Theorem 2.16]{yin_generalized_2017} it has quantifier elimination -- this is where we use power boundedness of $\cT_\omin$.

We will adapt Yin's proof to our situation. Let $(K,\RV(K)), (N,\RV(N))\models\cT_\RV$ be models with $(N,\RV(N))$ $(|T|+|K|)^+$-saturated, and let $S\subset K\cup\RV(K)$ be a sub-$\cL_\RV$-structure and $f:S\to N\cup\RV(N)$ an $\cL_\RV$-embedding. We want to show that $f$ extends to an embedding $K\cup\RV(K)\to N\cup\RV(N)$. Let $S_* = \langle S\cap K\rangle$, where $\langle\cdot\rangle$ is shorthand for the generated $\cL_\RV$-substructure. If $S_*=S$, then the $\cL$-reduct of $S$ is a substructure of the $\cL$-reduct of $(N,\RV(N))$; by the quantifier elimination result of \cite[Theorem 5.9]{van_den_dries_t-convexity_1995}, the embedding $f$ is $\cL$-elementary, and extends by saturation to an elementary $\cL$-embedding $K\to N$. Finally, using the above equivalence between models of $\cT$ and models of $\cT_\RV$, this embedding induces an $\cL_\RV$-elementary embedding $K\to N$, which extends $f$ due to the assumption $S_*=S$.

Yin proved the following fact \cite[proof of Theorem 2.16]{yin_generalized_2017}:

\begin{fact}\label{fait_yin}
Let $t\in \RV(S)\setminus\RV(S_*)$, and let $a\in \rv^{-1}(t), b_in\rv^{-1}(f(t))$. There is $f':\langle S_*,a\rangle \to\langle f(S_*),b\rangle$ an $\cL_\RV^0$-embedding such that:
\begin{enumerate}
\item $f'$ is compatible to $f$;
\item $f'(a)=b$.
\end{enumerate}
\end{fact}
We prove the analogue we need for $\cT_\RV$:
\begin{fact}
Let $g:S\cup\RV(K)\to N$ be an $\cL_\RV^0$-embedding which extends $f$, and let $t\in \Kb\setminus\Kb(S)$. There exists $f':\langle S,t\rangle \to\langle f(S),g(t)\rangle$ an $\cL_\RV$-embedding compatible with $g$.
\end{fact}
\begin{proof}
We proceed similarly as in \cite{yin_generalized_2017}, Theorem 2.16. Let us start by notice that $S_*\models\cT^-$, where $\cT^-$ is the universal part of $\cT$, that is tame pairs $(K,\Kb)$ possibly degenerate (\emph{i.e.} $K=\Kb$). Moreover, the models of $\cT^-$ given by $\cR=\langle S_*,\sigma(t)\rangle_{\cT_\omin}$ and $\langle f(S_*),\sigma(g(t))\rangle_{\cT_\omin}$ are isomorphic, since they are isomorphic as $\cL_\RV^0$-structures by Fact \ref{fait_yin}. But by \cite[Corollary 5.5]{van_den_dries_t-convexity_1995} there is a unique model of $\cT^-$ extending $S_*$, with underlying $\cL_\omin$-structure $\cR$ and such that $\sigma(t)$ is in $\Kb$. That is, $\langle S_*,\sigma(t)\rangle_{\cT_\omin}$ and $\langle f(S_*),\sigma(g(t))\rangle_{\cT_\omin}$ naturally are $\cL$-structures, models of $\cT^-$, isomorphic as such. From that, by going back to $\cL_\RV$, we get an embedding $f'$ which extends $f$. Finally, compatibility of $f'$ to $g$ is a straightforward consequence of Fact \ref{fait_yin}.
\end{proof}
By iterating we deduce that actually $g$ is an $\cL_\RV$-embedding, and that in addition it is $\cL_\RV^0$-elementary by quantifier elimination in $\cT_\RV^0$.

This, together with Remark \ref{rmk_critere}, allows us to apply Theorem \ref{thm_critere_hd}, thus proving the result.
\end{proof}
\begin{rmk}
Considering the results of \cite{van_den_dries_t-convexity_1997} about the structure on $\Gamma$, it would certainly be possible to get good results as well for adding a section of $\Gamma$. That being said, such objects do not seem to arise naturally, whereas adding a section of the residue field is extremely natural in this situation.
\end{rmk}

\begin{cor}
Let $\cT$ be as in Proposition \ref{prop_hd_conv}. Then $\cT$ is d-minimal.
\end{cor}
\begin{proof}
Let $(K,\Kb,\st)\models\cT$ be a model and $X\subset K$ a definable set. By $1$-hd-minimality, there exists $P$ a definable pyramid $1$-preparing $X$. Then $X = (X\setminus P)\cup (X\cap P)$. The set $X\setminus P$ is open, by preparation, while $X\cap P$ has Cantor-Bendixson rank at most the height of $P$ plus one, thus writes as a finite union of discrete definable sets.
\end{proof}
\begin{rmk}
This is where the "d" in "hd-minimal" comes from. To our knowledge, although those theories have already been studied, their d-minimality was not known. This provides us with a vast and natural family of d-minimal theories.
\end{rmk}

\printbibliography

@article{bradley-williams_spherically_2023,
  title = {Spherically Complete Models of {{Hensel}} Minimal Valued Fields},
  author = {Bradley-Williams, David B. and Halupczok, Immanuel},
  date = {2023},
  journaltitle = {Mathematical Logic Quarterly},
  volume = {69},
  number = {2},
  pages = {138--146},
  issn = {1521-3870},
  langid = {english},
}

@article{cantoral_farfan_pilawilkie_2024,
  title = {A {{Pila}}–{{Wilkie}} Theorem for {{Hensel}} Minimal Curves},
  author = {Cantoral Farfán, Victoria and Nguyen, Kien Huu and Stout, Mathias and Vermeulen, Floris},
  date = {2024-04-30},
  journaltitle = {Model Theory},
  volume = {3},
  number = {1},
  pages = {119--145},
  publisher = {Mathematical Sciences Publishers},
  issn = {2832-9058},
  langid = {english},
}

@article{cluckers_hensel_2022,
  title = {Hensel Minimality {{I}}},
  author = {Cluckers, Raf and Halupczok, Immanuel and Rideau-Kikuchi, Silvain},
  date = {2022-01},
  journaltitle = {Forum of Mathematics, Pi},
  volume = {10},
  pages = {e11},
  issn = {2050-5086},
  langid = {english},
}

@article{cluckers_b-minimality_2007,
  title = {B-{{Minimality}}},
  author = {Cluckers, Raf and Loeser, François},
  date = {2007-12},
  journaltitle = {Journal of Mathematical Logic},
  shortjournal = {J. Math. Log.},
  volume = {07},
  number = {02},
  pages = {195--227},
  publisher = {World Scientific Publishing Co.},
  issn = {0219-0613},
}

@article{cluckers_fields_2011,
  title = {Fields with Analytic Structure},
  author = {Cluckers, Raf and Lipshitz, Leonard},
  date = {2011-05-13},
  journaltitle = {Journal of the European Mathematical Society},
  shortjournal = {J. Eur. Math. Soc.},
  volume = {13},
  number = {4},
  pages = {1147--1223},
  issn = {1435-9855, 1435-9863},
}

@article{cluckers_hensel_2023,
  title = {Hensel Minimality {{II}}: {{Mixed}} Characteristic and a Diophantine Application},
  shorttitle = {Hensel Minimality {{II}}},
  author = {Cluckers, Raf and Halupczok, Immanuel and Rideau-Kikuchi, Silvain and Vermeulen, Floris},
  date = {2023-01},
  journaltitle = {Forum of Mathematics, Sigma},
  volume = {11},
  pages = {e89},
  issn = {2050-5094},
  langid = {english},
}

@article{chatzidakis_definable_1992,
  title = {Definable Sets over Finite Fields},
  author = {Chatzidakis, Zoé and family=Dries, given=Lou, prefix=van den, useprefix=true and Macintyre, Angus},
  date = {1992},
  journaltitle = {Journal fur die Reine und Angewandte Mathematik},
  volume = {1992},
  number = {427},
  pages = {107--136},
  issn = {0075-4102},
}

@article{van_den_dries_t-convexity_1995,
  title = {T-{{Convexity}} and {{Tame Extensions}}},
  author = {family=Dries, given=Lou, prefix=van den, useprefix=false and Lewenberg, Adam H.},
  date = {1995},
  journaltitle = {The Journal of Symbolic Logic},
  volume = {60},
  number = {1},
  eprint = {2275510},
  eprinttype = {jstor},
  pages = {74--102},
  publisher = {Association for Symbolic Logic},
  issn = {0022-4812},
}

@article{van_den_dries_field_1985,
  title = {The Field of Reals with a Predicate for the Powers of Two},
  author = {family=Dries, given=Lou, prefix=van den, useprefix=false},
  date = {1985-03-01},
  journaltitle = {Manuscripta Mathematica},
  shortjournal = {Manuscripta Math},
  volume = {54},
  number = {1},
  pages = {187--195},
  issn = {1432-1785},
  langid = {english},
}

@article{dries_dimension_1989,
  title = {Dimension of definable sets, algebraic boundedness and {{Henselian}} fields},
  author = {family=Dries, given=Lou, prefix=van den, useprefix=false},
  date = {1989-12-12},
  journaltitle = {Annals of Pure and Applied Logic},
  shortjournal = {Annals of Pure and Applied Logic},
  volume = {45},
  pages = {189--209},
  issn = {0168-0072},
  issue = {2, Part 1},
}

@article{van_den_dries_t-convexity_1997,
  title = {T-{{Convexity}} and {{Tame Extensions II}}},
  author = {family=Dries, given=Lou, prefix=van den, useprefix=false},
  date = {1997},
  journaltitle = {The Journal of Symbolic Logic},
  volume = {62},
  number = {1},
  eprint = {2275729},
  eprinttype = {jstor},
  pages = {14--34},
  publisher = {Association for Symbolic Logic},
  issn = {0022-4812},
}

@online{farris_uniform_2026,
  title = {Uniform {{Bounds}} in {{D-Minimal Structures}}},
  author = {Farris, Madie and Hieronymi, Philipp},
  date = {2026-06-01},
  eprint = {2606.02316},
  eprinttype = {arXiv},
  eprintclass = {math.LO},
  langid = {english},
  pubstate = {prepublished},
}

@article{halupczok_non-archimedean_2014,
  title = {Non-{{Archimedean Whitney}} Stratifications},
  author = {Halupczok, Immanuel},
  date = {2014},
  journaltitle = {Proceedings of the London Mathematical Society},
  volume = {109},
  number = {5},
  pages = {1304--1362},
  issn = {1460-244X},
  langid = {english},
}

@incollection{ginzburg_integration_2006,
  title = {Integration in Valued Fields},
  booktitle = {Algebraic {{Geometry}} and {{Number Theory}}},
  author = {Hrushovski, Ehud and Kazhdan, David},
  editor = {Ginzburg, Victor},
  date = {2006},
  volume = {253},
  pages = {261--405},
  publisher = {Birkhäuser Boston},
  location = {Boston, MA},
  langid = {english},
}

@article{lipshitz_uniform_2005,
  title = {Uniform Properties of Rigid Subanalytic Sets},
  author = {Lipshitz, Leonard and Robinson, Zachary},
  date = {2005-06-21},
  journaltitle = {Transactions of the American Mathematical Society},
  shortjournal = {Trans. Amer. Math. Soc.},
  volume = {357},
  number = {11},
  pages = {4349--4377},
  issn = {1088-6850, 0002-9947},
  langid = {english},
}

@article{mariaule_field_2017,
  title = {The Field of P-Adic Numbers with a Predicate for the Powers of an Integer},
  author = {Mariaule, Nathana{\"e}l},
  year = 2017,
  journal = {The Journal of Symbolic Logic},
  volume = {82},
  number = {1},
  eprint = {26358442},
  eprinttype = {jstor},
  pages = {166--182},
  publisher = {[Association for Symbolic Logic, Cambridge University Press]},
  issn = {0022-4812},
}

@online{mariaule_model_2018,
  title = {Model Theory of the Field of p-Adic Numbers Expanded by a Multiplicative Subgroup},
  author = {Mariaule, Nathanaël},
  date = {2018-03-28},
  eprint = {1803.10564},
  eprinttype = {arXiv},
  eprintclass = {math.LO},
  pubstate = {prepublished},
}

@incollection{krajicek_tameness_2005,
  title = {Tameness in Expansions of the Real Field},
  booktitle = {Logic {{Colloquium}} '01},
  author = {Miller, Chris},
  editor = {Krajíček, Jan and Baaz, Matthias and Friedman, Sy-David},
  date = {2005},
  series = {Lecture {{Notes}} in {{Logic}}},
  pages = {281--316},
  publisher = {Cambridge University Press},
  location = {Cambridge},
}

@online{pige_kontsevich-zagier_2026,
  title = {Kontsevich-{{Zagier}} Conjecture for {{Hensel}}-Minimal Fields with Sections},
  author = {Pigé, Xavier},
  date = {2026-09-08},
  eprint = {2609.08417},
  eprinttype = {arXiv},
  eprintclass = {math.LO},
  pubstate = {prepublished},
}

@online{stout_integration_2025,
  title = {Integration in {{Hensel}} Minimal Fields},
  author = {Stout, Mathias and Vermeulen, Floris},
  date = {2025-10-22},
  eprint = {2510.19659},
  eprinttype = {arXiv},
  eprintclass = {math},
  pubstate = {prepublished},
}

@article{vermeulen_hensel_2024,
  title = {Hensel Minimality: {{Geometric}} Criteria for l-h-Minimality},
  shorttitle = {Hensel Minimality},
  author = {Vermeulen, Floris},
  date = {2024-12},
  journaltitle = {Journal of Mathematical Logic},
  shortjournal = {J. Math. Log.},
  volume = {24},
  number = {03},
  pages = {2450001},
  publisher = {World Scientific Publishing Co.},
  issn = {0219-0613},
}

@article{yin_integration_2013,
  title = {Integration in Algebraically Closed Valued Fields with Sections},
  author = {Yin, Yimu},
  date = {2013-01-01},
  journaltitle = {Annals of Pure and Applied Logic},
  shortjournal = {Annals of Pure and Applied Logic},
  volume = {164},
  number = {1},
  pages = {1--29},
  issn = {0168-0072},
}

@article{yin_generalized_2017,
  title = {Generalized {{Euler}} Characteristic in Power-Bounded {{T}}-Convex Valued Fields},
  author = {Yin, Yimu},
  date = {2017-12},
  journaltitle = {Compositio Mathematica},
  volume = {153},
  number = {12},
  pages = {2591--2642},
  issn = {0010-437X, 1570-5846},
  langid = {english},
}
\end{document}